\documentclass[11pt,a4paper]{article}

\usepackage[utf8]{inputenc}
\usepackage{amsmath}
\usepackage{amsfonts}
\usepackage[colorlinks,linkcolor=blue,anchorcolor=blue,citecolor=blue]{hyperref}
\usepackage{amssymb}
\usepackage{extarrows}
\usepackage{algpseudocode}  
\usepackage{algorithm}
\makeatletter
\newcommand{\algmargin}{\the\ALG@thistlm}
\makeatother
\algnewcommand{\parState}[1]{\State%
	\parbox[t]{\dimexpr\linewidth-\algmargin}{\strut #1\strut}}
\usepackage{caption}
\usepackage{amsthm}
\usepackage{comment}
\usepackage{bm}
\usepackage{tikz}
\usetikzlibrary{arrows.meta}       
\usetikzlibrary{positioning}       
\usetikzlibrary{calc}              
\usetikzlibrary{shapes}  
\usepackage{verbatim}
\usepackage{hyperref}
\usepackage{cite}
\usepackage[numbers]{natbib}
\usepackage{enumerate}
\PassOptionsToPackage{normalem}{ulem}
\usepackage{ulem}
\usepackage[margin=1in]{geometry} % to change the page dimensions
\usepackage{array}
\usepackage{cases}
\usepackage{mathrsfs}
\usepackage{longtable}
\allowdisplaybreaks[4]
\allowdisplaybreaks
\newcolumntype{L}[1]{>{\raggedright\let\newline\\\arraybackslash\hspace{0pt}}m{#1}}
\newcolumntype{C}[1]{>{\centering\let\newline\\\arraybackslash\hspace{0pt}}m{#1}}
\newcolumntype{R}[1]{>{\raggedleft\let\newline\\\arraybackslash\hspace{0pt}}m{#1}}

\usepackage{color}
\usepackage{dsfont}
\usepackage{marginnote}
\usepackage{enumitem}
\usepackage{graphicx}
\usepackage{comment}
\usepackage{float}
\usepackage{subfigure}

\theoremstyle{plain}
\newtheorem{theorem}{\protect Theorem}[section]
\newtheorem{prop}[theorem]{\protect Proposition}

\newtheorem{lemma}[theorem]{\protect Lemma}
\newtheorem{remark}[theorem]{\protect Remark}
\newtheorem{ass}{\protect Assumption}
\newtheorem{corollary}[theorem]{\protect Corollary}

\def\d{\mathrm{d}}
\def\ie{\mathrm{i.e.}}

\newcommand{\R}{\mathbb{R}}
\newcommand{\E}{\mathbb{E}}

\newcommand{\T}{\top}

\newcommand{\F}{\mathcal{F}}
\newcommand{\Fb}{\mathbb{F}}
\newcommand{\Pb}{\mathbb{P}}

\newcommand{\tr}{\mathrm{tr}}

\newcommand{\pa}{\partial}

\newcommand{\Lc}{\mathcal{L}}

\newcommand{\na}{\nabla}

\newcommand{\U}{\mathscr{U}}

\title{Data-Driven Policy Gradient Learning for Continuous-Time Stochastic Control under Recursive Utility}
\author{Lijun Bo\thanks{Email: lijunbo@ustc.edu.cn, School of Mathematics and Statistics, Xidian University, Xi'an, 710126, China.}
	\and
	Yijie Huang\thanks{Email: yijie.huang@polyu.edu.hk, Department of Applied Mathematics, The Hong Kong Polytechnic University, Kowloon, Hong Kong, China.}
	\and
	Jingfei Wang \thanks{Email: wjf2104296@mail.ustc.edu.cn, School of Mathematical Sciences, University of Science and Technology of China, Hefei, 230026, China.}
}
\date{}

\begin{document}
	\maketitle
	
	\begin{abstract}
		This paper develops a model-free reinforcement learning (RL) algorithm for continuous-time stochastic control with recursive utility objective. Unlike the classical additive setting, the objective is given by the initial value of a backward stochastic differential equation (BSDE) whose driver depends on unobservable utility processes. Using the stochastic maximum principle (SMP), we derive a policy-gradient formula that factorizes the Hamiltonian gradient into a marginal utility process and a Markovian normalized gradient. The former is learned by minimizing a penalized dual objective derived from the dual representation of recursive utility, while the latter is estimated through minimizing a weighted $L^2$ approximation error using an SMP-based perturbation target.  These two learning procedures form the inner loops of a policy-gradient algorithm, with an outer loop for policy optimization. We establish the convergence of the algorithm and derive quantitative error estimates that separately characterize the contributions from the two inner loops, numerical differentiation, and Monte Carlo samplings. We further develop a variant based on the unpenalized dual representation to accommodate settings in which the initial utility is unobservable. Finally, numerical experiments demonstrate the effectiveness of the proposed approach.\\
		
		
	\end{abstract}

	\section{Introduction}\label{sec:intro}
	Reinforcement learning (RL) uses data gathered through
	interaction with an environment to improve sequential decisions.
	In this paper, we study model-free RL for continuous-time stochastic control under recursive utility objective, with continuous state and action spaces. Recursive utility evaluates a consumption plan by combining current consumption with a risk-adjusted assessment of future utility. This formulation allows risk aversion and willingness
	to shift consumption across dates to vary independently. In the
	continuous-time formulation studied here, a backward stochastic
	differential equation (BSDE) represents this valuation, with preferences specified by its driver, the \emph{aggregator}. Our objective is to learn an optimal feedback policy from sampled
	trajectories when the coefficients of the state dynamics are
	unknown.
	
	\subsection{Literature Review}
	Formally, recursive utility evaluates a consumption plan through its continuation value. In the discrete-time formulation of Epstein and Zin~\cite{epsteinzin89}, the utility at time $t$ satisfies $Y_t=f(c_t,\mu_t(Y_{t+1}))$, where $\mu_t$ is a certainty-equivalent operator that maps the uncertain continuation utility $Y_{t+1}$ to a deterministic equivalent, and $f$ combines this equivalent with current consumption. This recursive structure, which builds on the preferences of Kreps and Porteus~\cite{krepsporteus78}, allows risk aversion and the elasticity of intertemporal substitution to be specified separately~\cite{epsteinzin91}. 
	
	The separate roles of risk aversion and intertemporal
	substitution matter for pricing securities whose payoffs are
	exposed to consumption risk. Duffie and
	Epstein~\cite{duffieepstein92b} derived asset-pricing
	implications of stochastic differential utility, and Duffie
	and Skiadas~\cite{duffieskiadas94} used utility gradients to
	relate marginal utility to state prices. Recursive formulations
	also accommodate ambiguity aversion and robust control criteria~\cite{chenepstein02,skiadas03}. Schroder and
	Skiadas~\cite{schroderskiadas99} derived analytical consumption
	and portfolio policies for particular specifications of
	recursive utility.
	
	BSDEs provide a way to define continuation utility in continuous time. The stochastic differential utility of Duffie and Epstein~\cite{duffieepstein92a} is described as the solution to the BSDE given by
	\begin{align*}
		\d Y_t^\alpha=-f(t,X_t^\alpha,\alpha_t,Y_t^\alpha,Z_t^\alpha)\d t+Z_t^\alpha\d W_t,\qquad Y_T^\alpha=g(X_T^\alpha),    
	\end{align*}
	where the driver $f$ is called the aggregator, $g$ is the terminal payoff, and $Y_t^\alpha$ is the utility at time $t$ following the continuation strategy $\alpha_s$ on $s\in[t,T]$. Pardoux and Peng~\cite{pardouxpeng90} established existence and
	uniqueness for BSDEs with Lipschitz drivers under suitable
	integrability conditions. Duffie and Lions~\cite{duffielions92} characterized stochastic differential utility (SDU) through a partial differential equation (PDE), and the four-step scheme of Ma et al.~\cite{maprotteryong94} used a PDE to decouple forward-backward systems under appropriate regularity conditions. In mathematical finance, El Karoui and Quenez~\cite{elkquenez95} used stochastic
	control to characterize price bounds for contingent claims in
	incomplete markets. El Karoui et al.~\cite{elkp97} provided dual pricing representations for BSDEs with convex generators. With specified dynamics and payoffs, deep BSDE schemes use neural approximations and penalize terminal-condition errors~\cite{ehanjentzen17,hanjenzene18}. Deep backward schemes use neural regression across time steps to approximate the solution and its martingale integrand~\cite{hurephamwarin20}.
	
	Recently, RL has attracted increasing attention in continuous-time stochastic control with additive objectives. In particular, continuous-time RL frameworks for regular stochastic control problems, including entropy-regularized exploration, policy-gradient methods, and $q$-learning, were developed in \cite{wzz20,jiazhou22,jiazhou23}; while a deterministic policy gradient (DPG) method for this class of continuous time problems was proposed in \cite{chengDPG26}. More recently, an SMP-based policy-gradient learning framework for additive objectives was introduced in \cite{bohuangwang26stop,bohuangwang26}, covering both regular stochastic control and optimal stopping problems.
	
	RL for stochastic control with recursive utility has also been studied extensively in discrete time. Dixon et al.~\cite{dixongvozdanovicokane25} formulated optimal consumption under Epstein-Zin preferences as a Markov decision process and develop a least-squares $Q$-learning method for a nonlinear monotone certainty equivalent. In the context of discrete-time portfolio choice, Chang~\cite{chang26recursive} approximated the continuation certainty equivalent using $K$-sample Monte Carlo estimates, which are then used to construct value targets and multistep advantage estimates for actor-critic algorithms, including PPO and A2C. In continuous time, Jia~\cite{jia26quadratic} developed a martingale $q$-learning method for an exponential risk-sensitive objective by incorporating a quadratic-variation penalty. To the best of our knowledge, our approach is the first work to develop a model-free RL framework for continuous-time stochastic control with a general nonlinear SDU.

	\subsection{Our Contributions}
	
	We first explain why existing RL methods based on  the Hamilton-Jacobi-Bellman (HJB) equation  cannot be directly extended to the SDU setting. In the classical additive reward setting, the continuous-time $q$-learning framework of Jia and Zhou~\cite{jiazhou22,jiazhou23}, exploits a martingale characterization that relies on running rewards directly observable along sampled trajectories. Under recursive utility, however, the running reward depends on the unobservable utility processes $(Y^{\alpha},Z^{\alpha})=(Y_t^{\alpha},Z_t^{\alpha})_{t\in[0,T]}$, and thus cannot be directly evaluated even when the aggregator $f$ is fully known. A similar obstruction arises when extending the HJB-based DPG method of Cheng et al.~\cite{chengDPG26} to recursive utility. The fundamental difficulty therefore lies not in the HJB formulation itself, but in the unavailability of the running rewards required by existing HJB-based RL algorithms.

This observation motivates a variational approach to policy improvement that bypasses the need to evaluate the running reward along trajectories.  Our starting point is the SMP (Peng \cite{peng90smp}), which characterizes the sensitivity of the recursive utility with respect to control perturbations. Unlike the additive setting considered in \cite{bohuangwang26}, the recursive nature of the utility introduces an additional challenge, as the policy gradient depends on an unobservable marginal-utility process. To overcome this difficulty, we develop a duality-based policy gradient learning framework that combines two inner learning loops with an outer policy optimization loop. The first inner loop learns the marginal-utility process through a dual representation of recursive utility; while the second learns the normalized Hamiltonian gradient using utility variations under perturbed controls. The two learned quantities are then combined to estimate the policy gradient and update the policy parameter. Our main contributions are fourfold.
		
The first contribution is a policy gradient representation for continuous time stochastic control under recursive utility objective. By exploiting the SMP and the Markovian structure of parameterized feedback policies, we establish a factorization of the Hamiltonian action gradient into a marginal-utility process and a deterministic function of time and state. This factorization separates the path-dependent component arising from recursive utility from the Markovian component needed for policy improvement, providing the mathematical foundation for the proposed learning framework.
		
The second contribution is the development of a model-free policy gradient learning algorithm based on this factorization. To learn the unobservable marginal-utility process, we exploit a dual representation of recursive utility and introduce a regularized dual objective with an explicit gradient formula. The resulting dual learning procedure uses only sampled trajectories, observed terminal payoffs and the known aggregator, together with Brownian increments when required. The normalized Hamiltonian gradient is subsequently learned through a weighted approximation problem, whose gradient can be estimated from differences in the observed initial utilities under baseline and perturbed controls. Combining these two learning procedures with a finite-difference approximation of the state sensitivity yields the proposed policy gradient algorithm.
		
The third contribution is a convergence and error analysis of the proposed algorithm. We quantify the learning errors in both inner loops, including the bias introduced by dual regularization and its propagation into the Hamiltonian gradient estimation. Under appropriate regularity, approximation and summability conditions, we establish the convergence of objective values and the vanishing of policy gradients. Furthermore, we derive a quantitative error estimate that separates the contributions of policy optimization, dual learning, function approximation and numerical discretization. Sharper error estimates are further obtained when the aggregator is independent of the utility volatility.
		
The fourth contribution is an extension of the proposed learning framework to the setting where the initial recursive utility is not directly observable. By exploiting the unpenalized dual representation, we estimate the utility variations required for policy improvement without relying on direct utility observations. This leads to an alternative algorithm with less demanding information requirements, at the expense of additional dual optimization. Although its theoretical convergence remains open, numerical experiments illustrate the effectiveness of the proposed methods and the trade-off between their information requirements and computational costs.

	The remainder of the paper is organized as follows. Section~\ref{sec:formulation} formulates the recursive-utility control problem and specifies the available observations. Section~\ref{sec:SMP-SDU} derives the stochastic maximum principle and the associated policy-gradient formula, while Section~\ref{sec:dual} develops the dual representation and the deflator learning procedure. Section~\ref{sec:algorithm} presents the normalized-gradient estimator, the policy update, its Monte Carlo implementation, and the variant for unobservable initial utility. Section~\ref{sec:convergence} establishes convergence results for the main algorithm. Section~\ref{sec:numerical} reports numerical experiments for both $z$-independent and $z$-dependent aggregators. Appendix~\ref{sec:appendix} collects the supporting proofs.
	\begin{comment}		
		\paragraph{BSDE theory.} The well-posedness of Lipschitz BSDEs is due to \cite{pardouxpeng90}; the nonlinear (g-)expectation is introduced in \cite{peng97}; the pricing/duality theory in
		\cite{elkp97,elkquenez95}. Quadratic BSDEs (relevant to entropic/robust drivers) are treated in
		\cite{koby2000,briandhu08}, and the FBSDE decoupling used in Section~\ref{sec:factorization} relies on \cite{maprotteryong94,yongzhou99}.
	\end{comment}

	{\bf Notations.}\quad We list below some notations that will be used frequently throughout the paper:
	\vspace{-0.6cm}
	\begin{center}
		\begin{longtable}{l l}
			$|\cdot|$ & Euclidean norm on Euclidean spaces\\
			%$a^{\top}b$ & Dot product of vectors $a,b\in\R^n$\\
			$\|h\|_{\infty}$ & The supremum of continuous function $h:[0,T]\times\R^d\times\R^l\to\R^d$\\
			$\|X\|_{L^p}$ & $\|X\|_{L^p}:=(\E[\int_0^T|X_s|^p\d s])^{1/p}$ for a $\R^d$-valued process $X=(X_t)_{t\in[0,T]}$\\
			$L^p(\F_t)$ & Set of real-valued $\F_t$-measurable r.v.s $\xi$ with $\E[|\xi|^p]<\infty$ for $t\in[0,T]$\\
			$I_d$ & Identity matrix with dimension $d\times d$\\
			${\tt m}$ & Lebesgue measure\\
			$B_R^d$ & The $d$-dimensional ball centered at the origin with radius $R>0$
		\end{longtable}
	\end{center} 
	
	\section{Problem Formulation}\label{sec:formulation}
	
	Let $T>0$ be a finite terminal horizon and $d,l,r\in\mathbb{N}$.  Consider a $r$-dimensional standard Brownian motion $W=(W_t)_{t\in[0,T]}$ on a complete filtered probability space $(\Omega,\F,\mathbb F,\mathbb P)$ with the reference filtration $\mathbb F=(\F_t)_{t\in[0,T]}$ satisfying the usual conditions. 
	Denote by $\mathscr{U}[0,T]$ the collection of $\R^l$-valued $\mathbb F$-progressively measurable processes $\alpha=(\alpha_t)_{t\in[0,T]}$ satisfying $\|\alpha\|_{L^2}<\infty$. For any $\alpha=(\alpha_t)_{t\in[0,T]}\in\U[0,T]$, the $\R^d$-valued state process $X_t^{\alpha}=(X_t^{\alpha})_{t\in[0,T]}$ under control $\alpha$ obeys the following stochastic differential equation (SDE):
	\begin{align}\label{eq:state}
		\d X_t^{\alpha}=b(t,X_t^{\alpha},\alpha_t)\d t+\sigma(t,X_t^{\alpha},\alpha_t)\d W_t,\quad X_0=\xi\in L^{p_0}(\F_0),
	\end{align}
	where $p_0>4$ and  the coefficients $(b,\sigma):[0,T]\times\R^d\times\R^l\to\R^d\times\R^{d\times r}$  are Borel measurable.
	
	We next introduce the stochastic recursive utility (also known as stochastic differential utility, SDU), which is  proposed in Duffie and Epstein \cite{duffieepstein92a}. Mathematically speaking, for a given admissible control $\alpha\in\U[0,T]$, the associated recursive utility process $Y^{\alpha}=(Y^{\alpha}_t)_{t\in[0,T]}$ is characterized by the $\R\times\R^r$-valued solution $(Y^{\alpha},Z^{\alpha})=(Y_t^{\alpha},Z_t^{\alpha})_{t\in[0,T]}$ to the following backward stochastic differential equation (BSDE):
	\begin{align}\label{eq:SDU}
		\d Y_t^{\alpha}=-f(t,X_t^{\alpha},\alpha_t,Y_t^{\alpha},Z_t^{\alpha})\d t+Z_t^{\alpha}\d W_t,\quad Y_T^{\alpha}=g(X_T^{\alpha}),
	\end{align}
	where, $f:[0,T]\times\R^d\times \R^l\times\R\times\R^r\to\R$ referred to as the \emph{aggregator}, depends on the time $t\in[0,T]$, the state $x\in\R^d$, the action $a\in \R^l$, the utility level $y\in\R$ and the utility volatility $z\in\R^r$; while $g:\R^d\to\R$ is the terminal payoff function. Throughout this paper, we assume that the driver $f$ of BSDE \eqref{eq:SDU} is fully known. This assumption is natural from an economic perspective, as the aggregator is a primitive  that specifies the agent's preferences, much like the utility function in the classical expected utility framework.  For instance,  specifying Epstein-Zin preferences means specifying the functional form of the aggregator $f$ together with its preference parameters. %{\color{purple}In particular, if the aggregator $f$ is independent of $z$-variable, the SDU \eqref{eq:SDU} reduces to the Epstein–Zin recursive utility as in Epstein and Zin \cite{epsteinzin89}.}
	
	Based on the SDU formulation \eqref{eq:SDU}, we define the 
	\emph{objective functional} as the expectation of initial utility, which is given by
	\begin{align}\label{eq:objective}
		J(\alpha):=\E\left[Y^\alpha_0\right],\quad \forall \alpha\in\U[0,T].
	\end{align}
	For any $t\in[0,T]$, $Y_t^{\alpha}$ represents the utility, evaluated at time $t$, of following the \emph{continuation} strategy $\alpha_s$ for $s\in[t,T]$, while $Z_t^{\alpha}$ is referred to as the volatility of the utility process. Our aim is to maximize the objective functional $J(\alpha)$ over $\alpha\in\U[0,T]$.
	
	However, in practice, the agent has {\it no access} to the terminal utility function $g$ or the coefficients $(b,\sigma)$ of the state dynamics. Instead, the agent interacts with the environment by exploring different policies and improving its policy based on the observed state-action pairs, Brownian increments, terminal utility and initial utility. More precisely, given a time discretization $0=t_0<t_1<\cdots<t_{N_T}=T$, the information available to the agent under a given policy consists of $N$ independent sample trajectories of the form $\{ (X_{t_j}^{\alpha},\alpha_{t_j},\Delta W_{t_j}:=W_{t_j}-W_{t_{j-1}},g(X_{T}^\alpha),Y_0^\alpha)\}_{j=1}^{N_T}$. Denote by these $N$ independent samples $\{(X_{t_j,i}^\alpha,\alpha_{t_j,i},\Delta W_{t_j,i},g(X_{T,i}^{\alpha}),Y_{0,i}^\alpha)\}_{j=1}^{N_T}$ for $i=1,\ldots,N$. Notably, the observation of Brownian increments
	$\Delta W_{t_j}$ for $j=1,\ldots,N_T$ is not required when the aggregator is independent of $z$-variable, as is the case for the Epstein-Zin aggregator; see Remark~\ref{rem:ez}. 
	
	Based on the observable data, our goal is to learn the optimal Markovian policy $\alpha_t=\alpha(t,X_t)$ for $t\in[0,T]$ under the SDU objective \eqref{eq:objective}. To this end, we use a family of parameterized functions $u^\psi:[0,T]\times\R^d\to \R^l$ with unknown parameter $\psi\in\R^p$ to learn $\alpha(t,x)$ under the objective function on $\R^p$ given by
	\begin{align}\label{eq:Jpsi}
		\mathcal{J}(\psi):=\E[Y_0^{\alpha^\psi}],\quad \forall \psi\in\R^p\longrightarrow \sup_{\psi\in\R^p}\mathcal{J}(\psi).
	\end{align}
	Here, the parameterized control $\alpha^{\psi}=(\alpha_t^{\psi})_{t\in [0,T]}$ is given by $\alpha_t^{\psi}=u^{\psi}(t,X_t^{\alpha^{\psi}})$ for $t\in [0,T]$. We next derive a gradient representation of $\mathcal{J}(\psi)$ with respect to the policy parameter $\psi$ that can be evaluated using the observable data. Such a representation enables us to employ a gradient ascent method to search for an optimal parameter $\psi^*\in\R^p$ satisfying $\mathcal{J}(\psi^*)=\sup_{\psi\in\R^p}\mathcal{J}(\psi)$.
	
	\begin{remark}\label{rem:runningwardonserve}
		We emphasize that, in the SDU case, even if the aggregator $f$ is fully known, the running reward $f_t:=f(t,X_t^{\alpha},\alpha_t,Y_t^{\alpha},Z_t^{\alpha})$ can not be directly observed, owing to its dependence on the unobservable solution $(Y^{\alpha},Z^{\alpha})=(Y_t^{\alpha},Z_t^{\alpha})_{t\in[0,T]}$ to the BSDE \eqref{eq:SDU}. This prevents the direct implementation of the HJB-based continuous-time RL algorithms, such as the $q$-learning methods in Jia and Zhou \cite{jiazhou22,jiazhou23} and the deterministic policy gradient (DPG) method in Cheng et al.~\cite{chengDPG26}. Moreover, although our algorithm  only requires the initial utility $Y_0^{\alpha^\psi}$ to be observed, in some practical situations even $Y_0^{\alpha^\psi}$ may be unavailable to the agent. In Subsection~\ref{sec:unobs}, we discuss a variant of the algorithm for this case by indirectly estimating $\E[Y_0^\alpha]$.
	\end{remark}
	
	We impose the following assumptions on model coefficients throughout the paper.
	\begin{ass}\label{ass1}
		\begin{itemize}
			\item[{\rm (A1)}] The functions $(b,\sigma):[0,T]\times\R^d\times\R^l\to \R^d\times\R^{d\times r}$ are jointly continuous in $(t,x,a)$ and are twice continuously differentiable in $(x,a)$. Moreover, there exists a constant $M>0$ such that $|\nabla_{(x,a)} (b,\sigma)(t,x,a)|+|\nabla_{(x,a)}^2 (b,\sigma)(t,x,a)|\leq M$ for all $(t,x,a)\in [0,T]\times\R^d\times\R^l$.
			
			\item[{\rm (A2)}] The functions $f:[0,T]\times\R^d\times \R^l\times\R\times\R^r\to\R$ and $g:\R^d\to\R$ are jointly continuous in $(t,x,a,y,z)$, concave in $(y,z)$ and are twice continuously differentiable in $(x,a,y,z)$. Moreover, there exists a constant $M>0$ such that $|\nabla_{(x,a,y,z)}^2f(t,x,a,y,z)|+|\nabla_{(y,z)}f(t,x,a,y,z)|+|\nabla_x^2g(x)|\leq M$ for all $(t,x,a,y,z)\in [0,T]\times\R^d\times \R^l\times\R\times\R^r$.
			
			%\item[{\rm (A3)}] The mapping $f:[0,T]\times\R^d\times\R^l\times\R\times\R^r\to\R$ is strictly concave in $(y,z)\in\R\times\R^r$. Introduce the following quantity given by
			%\begin{align}\label{eq:f_strictly_concave}
			%\gamma_f(R)&:=\inf_{\substack{(t,x,a)\in[0,T]\times\R^d\times\R^l\\ |y|^2+|z|^2\le R^2}}\inf_{\substack{e\in\R^{r+1}\\ |e|=1}}e^{\top}\big(-\nabla^2_{(y,z)}f(t,x,a,y,z)\big)e.
			%\end{align}
			%Then, $\gamma_f(R)>0$ for all $R>0$; or equivalently, $\gamma_f(R)I_{r+1}\preceq-\nabla^2_{(y,z)}f(t,x,a,y,z)$.
			
			\item [{\rm (A3)}]  For $\psi\in\R^p$, the parameterized function $u^{\psi}:[0,T]\times\R^d\to\R^l$ is jointly continuous in $(t,x)$ and is twice continuously differentiable in $x\in \R^d$. Moreover, there exists a mapping $M_1:[0,T]\to(0,\infty)$ satisfying $\int_0^T|M_1(t)|^4\d t<\infty$ such that $|u^{\psi}(t,0)|+|\nabla_x u^{\psi}(t,x)|+|\nabla_{x}^2u^{\psi}(t,x)|\leq M_1(t)$ for all $(\psi,t,x)\in\R^p\times [0,T]\times\R^d$. Furthermore, assume that $u^{\psi}(t,x)$ is also continuously differentiable in $\psi\in\R^p$ for every $(t,x)\in [0,T]\times\R^d$, and there exists a constant $M>0$ such that, for any $(t,x)\in [0,T]\times\R^d$ and $\psi^1,\psi^2\in\R^p$, 
			\begin{align*}
				\left|u^{\psi^1}(t,x)-u^{\psi^2}(t,x)\right|&+\left|\nabla_xu^{\psi^1}(t,x)-\nabla_xu^{\psi^2}(t,x)\right|\nonumber\\
				&\quad+\left|\nabla_{\psi}u^{\psi^1}(t,x)-\nabla_{\psi}u^{\psi^2}(t,x)\right|\leq M(1+|x|)\left|\psi^1-\psi^2\right|.
			\end{align*}
			In addition, assume that $|\na_\psi u^{\psi}(t,x)|\leq M(1+|x|)$ for all $(\psi,t,x)\in\R^p\times[0,T]\times\R^d$.
		\end{itemize}
	\end{ass}

	\begin{remark}
		In the theory of SDU, the aggregator $f$ is assumed to be non-increasing in $y$, i.e., $f(t,x,a,y,z)\leq f(t,x,a,y',z)$ for all $y\geq y'$ under an arbitrary fixed $(t,x,a,z)\in [0,T]\times\R^d\times\R^l\times\R^r$. This ensures that the utility functional is monotone w.r.t. the terminal payoff (see Duffie and Epstein \cite{duffieepstein92a} and EI Karoui et al. \cite{elkp97} for details). Since this condition is not used in the subsequent derivation, we do not incorperate it among our assumptions.
	\end{remark}
	
	For a parameterized function $u^{\psi}:[0,T]\times\R^d\to\R^l$ satisfying Assumption \ref{ass1}-(A3) above, the corresponding parameterized state-utility process is given by
	\begin{align}\label{eq:state-utility-parameter}
		\begin{cases}
			\displaystyle \d X_t^{\alpha^{\psi}}=b(t,X_t^{\alpha^{\psi}},\alpha_t^{\psi})\d t+\sigma(t,X_t^{\alpha^{\psi}},\alpha_t^{\psi})\d W_t,\quad X_0^{\alpha^{\psi}}=\xi,\\[0.4em]
			\displaystyle \d Y_t^{\alpha^{\psi}}=-f(t,X_t^{\alpha^{\psi}},\alpha_t^{\psi},Y_t^{\alpha^{\psi}},Z_t^{\alpha^{\psi}})\d t+Z_t^{\alpha^{\psi}}\d W_t,\quad Y_T^{\alpha^{\psi}}=g(X_T^{\alpha^{\psi}}).
		\end{cases}
	\end{align}
	Similar as Lemma 2.1 in Bo et al. \cite{bohuangwang26}, we provide the following priori moment estimates for $X^{\alpha^{\psi}}=(X^{\alpha^{\psi}}_t)_{t\in[0,T]}$, whose proof is omitted.
	\begin{lemma}\label{lem:X_moment_4}
		Let Assumption~\ref{ass1} hold. There exists a constant $C>0$ depending only on $T$ and $M$ introduced in Assumption~\ref{ass1} such that $\E[\sup_{t\in[0,T]}|X_t^{\alpha^{\psi}}|^{p_0}]\leq C\{1+\E\left[|\xi|^{p_0}\right]\}$ for all $\psi\in\R^p$. 
	\end{lemma}
	Based on Lemma~\ref{lem:X_moment_4}, we establish the well-posedness of the optimization problem \eqref{eq:Jpsi}, whose proof is delegated to Appendix~\ref{sec:appendix}.
	\begin{lemma}\label{lem:value_wellposed}
		Let Assumption~\ref{ass1} hold. Then, it holds that
		\begin{align}\label{eq:Y_Z_moment}
			\sup_{\psi\in\R^p}\E\left[\sup_{t\in [0,T]}\left|Y_t^{\alpha^{\psi}}\right|^{\frac {p_0}{2}}+\int_0^T\left|Z_t^{\alpha^{\psi}}\right|^{\frac {p_0}{2}}\d t\right]<\infty.
		\end{align}
		As a result, we have $\sup_{\psi\in\R^p}\mathcal{J}(\psi)=\sup_{\psi\in\R^p}\E[Y_0^{\alpha^{\psi}}]<\infty$.
	\end{lemma}
	
	Now, we show that, under any parameterized feedback policy $\alpha^{\psi}$, the utility process $Y^{\alpha^{\psi}}$ as well as  its associated volatility process $Z^{\alpha^{\psi}}$ defined in \eqref{eq:state-utility-parameter} admits a decoupling field, which will play a crucial role in our subsequent analysis. The proof is deferred to Appendix~\ref{sec:appendix}.
	\begin{lemma}[Decoupling Field of Utility Process]\label{lem:decoupling_YZ}
		Let Assumption~\ref{ass1} hold and $\psi\in\R^p$ be fixed.  Then, the FBSDE \eqref{eq:state-utility-parameter} admits a jointly continuous decoupling field $V^\psi:[0,T]\times\mathbb{R}^d\to\mathbb{R}$ that is continuously differentiable in $x\in\mathbb{R}^d$. More precisely, with $\alpha_t^\psi=u^\psi(t,X_t^{\alpha^\psi})$, it holds that,  $\mathrm{d}t\times\d\mathbb{P}$-a.s.
		\begin{align}\label{eq:decoupling-field}
			Y_t^{\alpha^\psi}=V^\psi(t,X_t^{\alpha^\psi}),\quad
			Z_t^{\alpha^\psi}=\sigma(t,X_t^{\alpha^\psi},u^\psi(t,X_t^{\alpha^\psi}))^{\top}\nabla_xV^\psi(t,X_t^{\alpha^\psi}).
		\end{align}
		Furthermore, there exists a constant $C>0$ depending only on $T$ and $M$ introduced in Assumption~\ref{ass1} such that, for any $(t,x)\in[0,T]\times\R^d$,
		\begin{align}\label{eq:dec-growthYZ}
			|V^\psi(t,x)|\leq C(1+|x|^2),\quad|\nabla_xV^\psi(t,x)|\leq C(1+|x|).
		\end{align}
	\end{lemma}
	
	\section{The SMP-based RL under SDU}\label{sec:SMP-SDU}
	
	In this section, we propose a stochastic maximum principle (SMP)-based reinforcement learning (RL) method for the continuous-time stochastic control problem \eqref{eq:objective} under SDU \eqref{eq:SDU}.

	\subsection{Derivation of SMP for SDU}
	
	To simplify the notation, we write $\eta_t^{\alpha}:=(t,X_t^{\alpha},\alpha_t)$ for $t\in [0,T]$. For any admissible controls $\alpha,\beta\in\U[0,T]$, define the perturbed policy $\alpha^\epsilon:=\alpha+\epsilon\beta$ with $\epsilon\in[0,1]$. Obviously, $\alpha^\epsilon\in\U[0,T]$. Let $(X^{\alpha^\epsilon},Y^{\alpha^\epsilon},Z^{\alpha^\epsilon})=(X_t^{\alpha^\epsilon}, Y_t^{\alpha^\epsilon},Z_t^{\alpha^\epsilon})_{t\in[0,T]}$ be the solution of FBSDE \eqref{eq:state}-\eqref{eq:SDU} under $\alpha^\epsilon$. We first introduce the first variation processes in the following lemma, whose proof is delegated to Appendix~\ref{sec:appendix}.
	\begin{lemma}[First Variation Processes]\label{lem:linearization}
		Let Assumption~\ref{ass1} hold. Then, the following linear system of FBSDE given by
		\begin{align}%\label{eq:linX}
			\d\Xi_t&=\big[(\na_x b(\eta_t^{\alpha}))^{\top}\Xi_t+(\na_a b(\eta_t^{\alpha}))^{\top}\beta_t\big]\d t
			+\big[(\na_x\sigma(\eta_t^{\alpha}))^{\top}\Xi_t+(\na_a\sigma(\eta_t^{\alpha}))^{\top}\beta_t\big]\d W_t,\quad \Xi_0=0,\nonumber\\
			\d\gamma_t&=-\big[\partial_y f(\eta_t^{\alpha},Y_t^{\alpha},Z_t^{\alpha})\,\gamma_t+\na_z f(\eta_t^{\alpha},Y_t^{\alpha},Z_t^{\alpha})^{\top}\zeta_t+\na_x f(\eta_t^{\alpha},Y_t^{\alpha},Z_t^{\alpha})^{\top}\Xi_t\label{eq:linY}\\
			&\quad+\na_a f(\eta_t^{\alpha},Y_t^{\alpha},Z_t^{\alpha})^{\top}\beta_t\big]\d t+\zeta_t^{\top}\d W_t,\quad\gamma_T=(\na_x g(X_T^{\alpha}))^{\top}\Xi_T\nonumber
		\end{align}
		admits a unique solution $(\Xi,\gamma,\zeta)=(\Xi_t,\gamma_t,\zeta_t)_{t\in [0,T]}$. Moreover, it holds that
		\begin{align}\label{eq:first_variation}
			\lim_{\epsilon\to 0}\E\left[\sup_{t\in [0,T]}\left(\left|\frac{X^{\alpha^{\epsilon}}_t-X^{\alpha}_t}{\epsilon}-\Xi_t\right|^2+\left|\frac{Y^{\alpha^{\epsilon}}_t-Y^{\alpha}_t}{\epsilon}-\gamma_t\right|^2\right)+\int_0^T\left|\frac{Z^{\alpha^{\epsilon}}_t-Z^{\alpha}_t}{\epsilon}-\zeta_t\right|^2\d t\right]=0.
		\end{align} 
		Consequently, $\lim\limits_{\epsilon\to0}\frac{J(\alpha^{\epsilon})-J(\alpha)}{\epsilon}=\E[\gamma_0]$.
	\end{lemma}
	
	We next state the following auxiliary result (cf. Proposition 6.2.1 in Pham~\cite{Pham}).
	\begin{lemma}[Linear BSDE Duality]
		\label{lem:duality}
		Let $\rho=(\rho_t)_{t\in[0,T]}$ be a bounded scalar adapted process, $\theta=(\theta_t)_{t\in[0,T]}$ a bounded $\R^r$-valued adapted process and $\delta=(\delta_t)_{t\in[0,T]}$ an adapted scalar process satisfying $\|\delta\|_{L^2}<\infty$. Consider the linear BSDE given by $\d Y_t=-[\rho_t Y_t+\theta_t^{\top}Z_t+\delta_t]\d t+Z_t^{\top}\d W_t$ with terminal data $Y_T=\xi\in L^2(\F_T)$. 
		Let the scalar adapted process $\Lambda=(\Lambda_t)_{t\in[0,T]}$ satisfy the forward linear SDE $\d\Lambda_t=\Lambda_t(\rho_t\d t+\theta_t^{\top}\d W_t)$ with initial data $\Lambda_0=1$. Then, it holds that
		\begin{align}\label{eq:duality}
			Y_0=\E\left[\Lambda_T\,\xi+\int_0^T\Lambda_t\,\delta_t\d t\right].
		\end{align}
	\end{lemma}
	
	\begin{comment}
		\begin{proof}
			Apply It\^o's formula to the product $\Lambda_t Y_t$. Since $\Lambda$ is a semimartingale with
			$\d\Lambda_t=\Lambda_t(\rho_t\d t+\theta_t^{\top}\d W_t)$ and $Y$ satisfies the linear BSDE,
			\begin{align*}
				\d(\Lambda_tY_t)
				&=\Lambda_t\d Y_t+Y_t\d\Lambda_t+\d\langle\Lambda,Y\rangle_t
				\\
				&=-\Lambda_t[\rho_tY_t+\theta_t^{\top}Z_t+\gamma_t]\d t+\Lambda_tZ_t^{\top}\d W_t
				+\Lambda_t\rho_tY_t\d t+\Lambda_tY_t\,\theta_t^{\top}\d W_t+\Lambda_t\theta_t^{\top}Z_t\d t
				\\
				&=-\Lambda_t\gamma_t\d t+\Lambda_t\big(Z_t+\theta_tY_t\big)^{\top}\d W_t,
			\end{align*}
			where in the third line the terms $\pm\Lambda_t\rho_tY_t$ and $\pm\Lambda_t\theta_t^{\top}Z_t$
			cancel. Integrating from $0$ to $T$ and taking expectations (the stochastic integral has zero mean
			under the stated integrability), and using $\Lambda_0=1$ and $Y_T=\xi$, gives
			$\E[\Lambda_T\xi]-Y_0=-\E[\int_0^T\Lambda_t\gamma_t\d t]$, which is \eqref{eq:duality}.
		\end{proof}
	\end{comment}
	
	\begin{remark}
		\label{rem:lambda-interp}
		The process $\Lambda=(\Lambda_t)_{t\in[0,T]}$ is termed as the so-called \emph{marginal value} (in units of $Y_0$) of a unit of the terminal
		payoff. In fact, we have from \eqref{eq:duality} that the Gateaux derivative of $Y_0$ w.r.t. $\xi$ is just $\Lambda_T$, and hence the marginal value at time $0$ of the utility level $Y_t$ is $\Lambda_t$ by time
		consistency.
	\end{remark}
	
	Apply Lemma~\ref{lem:duality} to the linearized BSDE \eqref{eq:linY} by taking
	$\rho_t=\partial_y f(\eta_t^{\alpha},Y_t^{\alpha},Z_t^{\alpha})$, $\theta_t=\na_z f(\eta_t^{\alpha},Y_t^{\alpha},Z_t^{\alpha})$, $\delta_t=(\na_x f(\eta_t^{\alpha},Y_t^{\alpha},Z_t^{\alpha}))^{\top}\Xi_t+(\na_a f(\eta_t^{\alpha},Y_t^{\alpha},Z_t^{\alpha}))^{\top}\beta_t$ for $t\in[0,T]$, and $\xi=(\na_x g(X_T^{\alpha}))^{\top}\Xi_T$. The resulting $\Lambda^{\alpha}=(\Lambda_t^{\alpha})_{t\in[0,T]}$ is the \emph{forward adjoint} (called \emph{the marginal-utility process}), which solves the following SDE using Lemma \ref{lem:duality}:
	\begin{align}\label{eq:lambda-sde}
		\d\Lambda_t^{\alpha}=\Lambda_t^{\alpha}\left[\partial_y f(\eta_t^{\alpha},Y_t^{\alpha},Z_t^{\alpha})\d t+\na_z f(\eta_t^{\alpha},Y_t^{\alpha},Z_t^{\alpha})^{\top}\d W_t\right],\quad\Lambda_0=1. 
	\end{align}
	This is equivalent to 
	\begin{align}\label{eq:lambda-exp}
		\Lambda_t^{\alpha}=\exp\left[\int_0^t(\partial_y f(\eta_s^{\alpha},Y_s^{\alpha},Z_s^{\alpha})-\tfrac12|\na_z f(\eta_s^{\alpha},Y_s^{\alpha},Z_s^{\alpha})|^2)\d s+\int_0^t\na_z f(\eta_s^{\alpha},Y_s^{\alpha},Z_s^{\alpha})^{\top}\d W_s\right].
	\end{align}
	Then, the representation \eqref{eq:duality} in Lemma~\ref{lem:duality} yields that
	{\small\begin{align}\label{eq:eta0}
			\gamma_0&=\E\left[\Lambda_T^{\alpha}\,(\na_x g(X_T))^{\top}\Xi_T+\int_0^T\Lambda_t^{\alpha}\left((\na_x f(\eta_t^{\alpha},Y_t^{\alpha},Z_t^{\alpha}))^{\top}\Xi_t+(\na_a f(\eta_t^{\alpha},Y_t^{\alpha},Z_t^{\alpha}))^{\top}\beta_t\right)\d t\right].
	\end{align}}
    We further introduce the adjoint processes  $(P^{\alpha},Q^{\alpha})=(P_t^{\alpha},Q_t^{\alpha})_{t\in[0,T]}$ which is the $\R^d\times\R^{d\times r}$-valued solution to the following BSDE:
		\begin{align}\label{eq:p-sde}
			\d P_t^{\alpha}&=-\left[\na_x b(\eta_t^{\alpha}) P_t^{\alpha}+\na_x\sigma(\eta_t^{\alpha})^\top Q_t^{\alpha}+\Lambda_t^{\alpha}\na_x f(\eta_t^{\alpha},Y_t^{\alpha},Z_t^{\alpha})\right]\d t+Q_t^{\alpha}\d W_t,\nonumber\\
			P_T^{\alpha}&=\Lambda_T^{\alpha}\na_x g(X_T^{\alpha}).
	\end{align}
    The next lemma establishes the stability of the processes $(X^{\alpha},Y^\alpha,Z^\alpha,\Lambda^\alpha,P^\alpha,Z^\alpha)$ with respect to control $\alpha\in\U[0,T]$, whose proof is delegated to Appendix~\ref{sec:appendix}.
	\begin{lemma}[Stability w.r.t. Control]\label{lem:control-stability}
		Let Assumption \ref{ass1}-\textup{(A1)} and \textup{(A2)} hold. Consider an arbitrary pair of controls $\alpha^{1},\alpha^{2}\in\U[0,T]$ with $\|\alpha^1-\alpha^2\|_{L^4}<\infty$. Denote by  $(X^{i},Y^{i},Z^{i},\Lambda^{i},P^{i},Q^{i})$ the state, utility, deflator and adjoint processes evaluated along control $\alpha^{i}$ ($i=1,2$). Set $\delta:=\alpha^1-\alpha^2$, $\Delta X:=X^{1}-X^{2}$, $
		\Delta Y:=Y^{1}-Y^{2}$, $\Delta Z:=Z^{1}-Z^{2}$, $\Delta\Lambda:=\Lambda^{1}-\Lambda^{2}$, $\Delta P:=P^{1}-P^{2}$ and $\Delta Q:=Q^{1}-Q^{2}$. Then, there exists a constant $C=C(T,M)>0$ such that
		\begin{align}\label{eq:control-stability}
			&\E\left[\sup_{t\in[0,T]}|\Delta X_t|^2\right]+\E\left[\sup_{t\in[0,T]}|\Delta Y_t|^2+\int_0^T|\Delta Z_t|^2\d t\right]\nonumber\\
			&\qquad+\E\left[\sup_{t\in[0,T]}|\Delta\Lambda_t|^2\right]+\E\left[\sup_{t\in[0,T]}|\Delta P_t|^2+\int_0^T|\Delta Q_t|^2\d t\right]
			\leq C\|\delta\|_{L^4}^2 .
		\end{align}
	\end{lemma}
	
	Next, we can present the variational identity and associated SMP based on the SDU, which is described as the following theorem:
	\begin{theorem}[Variational Identity and SMP]\label{thm:smp}
		Let Assumption~\ref{ass1} hold. Then, for any admissible controls direction $\alpha,\beta\in\U[0,T]$, as $\epsilon\to0$,
		\begin{align}\label{eq:variational}
			\frac{J(\alpha^\epsilon)-J(\alpha)}{\epsilon}=
			\E\left[\int_0^T\nabla_a H(t,X_t^{\alpha},\alpha_t,Y_t^{\alpha},Z_t^{\alpha},P_t^{\alpha},Q_t^{\alpha},\Lambda_t^{\alpha})^{\top}\beta_t\d t\right]+O(\epsilon\|\beta\|_{L^4}^2),
		\end{align}
		where, the term $O(\epsilon\|\beta\|_{L^4}^2)$ denotes a remainder whose absolute value is bounded by $C\epsilon\|\beta\|_{L^4}^2$ for some constant $C>0$ independent of $(\epsilon,\beta)$. The Hamiltonian $H:[0,T]\times\R^d\times\R^l\times\R\times\R^r\times\R^d\times\R^{d\times r}\times\R\to\R$ is defined by
		\begin{align}\label{eq:hamiltonian}
			H(t,x,a,y,z,p,q,\lambda):=p^{\top}b(t,x,a)+\operatorname{tr}(q^{\top}\sigma(t,x,a))+\lambda f(t,x,a,y,z).
		\end{align}
		The function $\na_aH(t,x,a,y,z,p,q,\lambda)$ is the gradient of the Hamiltonian in the action variable $a$, which is given by
		\begin{align}\label{eq:nabla-a-H}
			\na_aH(t,x,a,y,z,p,q,\lambda)=\na_a b(t,x,a)\,p+\na_a\sigma(t,x,a)^\top q+\lambda\,\na_a f(t,x,a,y,z).
		\end{align}
		Furthermore, if $\alpha^*\in\U[0,T]$ is optimal with the corresponding state-utility process $(X^{\alpha^*},Y^{\alpha^*},Z^{\alpha^*})=(X_t^{\alpha^*},Y_t^{\alpha^*},Z_t^{\alpha^*})_{t\in[0,T]}$ and the adjoint process $(\Lambda^{\alpha^*},P^{\alpha^*},Q^{\alpha^*})=(\Lambda^{\alpha^*}_t,P^{\alpha^*}_t,Q^{\alpha^*}_T)_{t\in[0,T]}$ evaluated along $\alpha^*$, then, $\d t\times\d\mathbb{P}$-a.s.
		\begin{align}\label{eq:smp}
			\nabla_a H(t,X^{\alpha^*}_t,\alpha_t^*,Y^{\alpha^*}_t,Z^{\alpha^*}_t,P^{\alpha^*}_t,Q^{\alpha^*}_t,\Lambda_t^{\alpha^*})=0.
		\end{align}
	\end{theorem}
	
	\begin{proof}
		We first establish the variational identity \eqref{eq:variational}. To this end, applying the integration-by-parts formula to the state variation $\Xi=(\Xi_t)_{t\in[0,T]}$ and its adjoint process $P^\alpha=(P^\alpha_t)_{t\in[0,T]}$, we obtain
		\begin{align}\label{eq:dPtXit}
			\d((P_t^{\alpha})^{\top}\Xi_t)
			&=\left(P_t^{\alpha\top}(\na_ab(\eta_t^{\alpha}))^{\top}\beta_t
			+\operatorname{tr}\big(Q_t^{\alpha\top}(\na_a\sigma(\eta_t^{\alpha}))^{\top}\beta_t\big)
			-\Lambda_t^{\alpha}(\na_xf(\eta_t^{\alpha},Y_t^{\alpha},Z_t^{\alpha}))^{\top}\Xi_t\right)\d t\nonumber\\
			&\quad+\left[(Q_t^{\alpha})^{\top}\Xi_t
			+((\na_x\sigma(\eta_t^{\alpha}))^{\top}\Xi_t)^{\top}P_t^{\alpha}
			+((\na_a\sigma(\eta_t^{\alpha}))^{\top}\beta_t)^{\top}P_t^{\alpha}\right]\d W_t.
		\end{align}
		Recalling that $P_T^{\alpha}=\Lambda_T^{\alpha}\na_x g(X_T^{\alpha})$ and $\Xi_0=0$, and integrating \eqref{eq:dPtXit} over $[0,T]$, we obtain
		\begin{align}\label{eq:ibp}
			&\E\left[\Lambda_T^{\alpha}(\na_x g(X_T^{\alpha}))^{\top}\Xi_T\right]\\
			&\quad
			=\E\left[\int_0^T\left((P_t^{\alpha})^{\top}(\na_a b(\eta_t^{\alpha}))^{\top}\beta_t
			+\operatorname{tr}\left((Q_t^{\alpha})^{\top}(\na_a\sigma(\eta_t^{\alpha}))^{\top}\beta_t\right)
			-\Lambda_t^{\alpha}(\na_x f(\eta_t^{\alpha},Y_t^{\alpha},Z_t^{\alpha}))^{\top}\Xi_t\right)\d t\right].\nonumber
		\end{align}
		Combining \eqref{eq:eta0} and \eqref{eq:ibp}, we further deduce that
		\begin{align}\label{eq:eta0-final}
			\gamma_0
			&=\E\left[\Lambda_T^{\alpha}\,(\na_x g(X_T^{\alpha}))^{\top}\Xi_T\right]
			+\E\left[\int_0^T\Lambda_t\left((\na_x f(\eta_t^{\alpha},Y_t^{\alpha},Z_t^{\alpha}))^{\top}\Xi_t
			+(\na_a f(\eta_t^{\alpha},Y_t^{\alpha},Z_t^{\alpha}))^{\top}\beta_t\right)\d t\right]\nonumber\\
			&=\E\left[\int_0^T\left(\na_a b(\eta_t^{\alpha})P_t^{\alpha}
			+\na_a\sigma(\eta_t^{\alpha})^{\top}Q^{\alpha}_{t}
			+\Lambda_t^{\alpha}\na_a f(\eta_t^{\alpha},Y_t^{\alpha},Z_t^{\alpha})\right)^{\top}\beta_t\d t\right].
		\end{align}
		By using \eqref{eq:nabla-a-H}, the equality \eqref{eq:eta0-final} yields $\gamma_0=\E[\int_0^T\na_aH(\eta_t^{\alpha},Y_t^{\alpha},Z_t^{\alpha},P_t^{\alpha},Q_t^{\alpha},\Lambda_t^{\alpha})^{\top}\beta_t\d t]$. 
		
		We next establish the order of the remainder. Let $\beta\in\U[0,T]$ satisfy
		$\mathbb{E}\int_0^T|\beta_t|^4\d t<\infty$, and suppose that $\alpha^{s}:=\alpha+s\beta\in\U[0,T]$ for every $s\in[0,1]$. Applying the variational identity \eqref{eq:variational} with $\alpha^{s}$ as the reference control and $\beta$ as the perturbation direction, with all processes evaluated along $\alpha^{s}$, gives
		\begin{align}\label{eq:variational-s}
			\frac{\d}{\d s}J(\alpha^{s})
			=\E\left[\int_0^T\na_aH(t,X_t^{\alpha^{s}},\alpha^{s}_t,Y_t^{\alpha^{s}},Z_t^{\alpha^{s}},P_t^{\alpha^{s}},Q_t^{\alpha^{s}},\Lambda_t^{\alpha^{s}})^{\top}\beta_t\d t\right].
		\end{align}
		Consequently, by the fundamental theorem of calculus, $J(\alpha+\epsilon\beta)-J(\alpha)=\int_0^{\epsilon}\frac{\d}{\d s}J(\alpha^{s})\d s$, and hence
		\begin{align}\label{eq:remainder}
			&\frac{J(\alpha+\epsilon\beta)-J(\alpha)}{\epsilon}
			-\E\left[\int_0^T\na_aH(t,\alpha_t)^{\top}\beta_t\d t\right]\nonumber\\
			&\qquad=\frac1\epsilon\int_0^{\epsilon}\E\left[\int_0^T(\na_aH(t,\alpha_t^{s})-\na_aH(t,\alpha_t))^{\top}\beta_t\d t\right]\d s
		\end{align}
		with notations defined by $\na_aH(t,\alpha_t^{s}):=\na_aH(t,X_t^{\alpha^{s}},\alpha^{s}_t,Y_t^{\alpha^{s}},Z_t^{\alpha^{s}},P_t^{\alpha^{s}},Q_t^{\alpha^{s}},\Lambda_t^{\alpha^{s}})$ and $\na_aH(t,\alpha_t):=\na_aH(t,X_t^{\alpha},\alpha_t,Y_t^{\alpha},Z_t^{\alpha},P_t^{\alpha},Q_t^{\alpha},\Lambda_t^{\alpha})$.
		
		By Lemma~\ref{lem:control-stability} and the Lipschitz continuity of $\na_a(b,\sigma,f)$ in $(x,a,y,z)$, which follows from (A1)--(A2) of Assumption~\ref{ass1}, there exists a constant $C>0$ (depending only on $T,M$)  such that, for all $s\in[0,1]$,
		\begin{align}\label{eq:nablaH-lip}
			\E\left[\int_0^T|\na_aH(t,\alpha_t^{s})-\na_aH(t,\alpha_t)|^2\d t\right]
			\leq C s^2\,\|\beta\|_{L^4}^2.
		\end{align}
		Substituting \eqref{eq:nablaH-lip} into \eqref{eq:remainder} and applying the Cauchy-Schwarz inequality, we obtain, as $\epsilon\to 0$,
		\begin{align}\label{eq:remainder-bound}
			\left|\frac{J(\alpha+\epsilon\beta)-J(\alpha)}{\epsilon}
			-\E\left[\int_0^T\na_aH(t,\alpha_t)^{\top}\beta_t\d t\right]\right|
			\leq C\epsilon\,\|\beta\|_{L^4}^2,
		\end{align}
		which establishes the required $O(\epsilon)$ remainder estimate for the perturbation formula \eqref{eq:perturbation-target}.
		
		Finally, we prove the necessary optimality condition. Fix an arbitrary admissible perturbation direction $\beta\in\U[0,T]$. Since $\alpha^*$ is optimal, we have
		$J(\alpha^*+\epsilon\beta)\leq J(\alpha^*)$ for every
		$\epsilon\in[0,1]$ such that
		$\alpha^*+\epsilon\beta\in\U[0,T]$.
		It follows that the right derivative at $\epsilon=0$
		is nonpositive. In view of the variational identity
		\eqref{eq:variational}, we therefore obtain
		$\E[\int_0^T\na_aH(\eta_t^{\alpha^*},Y^{\alpha^*}_t,Z^{\alpha^*}_t,P_t^{\alpha^*},Q_t^{\alpha^*},\Lambda_t^{\alpha^*})^{\top}\beta_t\d t]\leq0$
		for every admissible perturbation direction $\beta$.
		This yields the first-order necessary condition \eqref{eq:smp},
		and completes the proof.
	\end{proof}
	
	\begin{remark}[Sufficient Conditions]\label{rem:sucond}
		Let $\alpha^*\in\U[0,T]$ and the corresponding state-utility process $(X^{\alpha^*},Y^{\alpha^*},Z^{\alpha^*})=(X_t^{\alpha^*},Y_t^{\alpha^*},Z_t^{\alpha^*})_{t\in[0,T]}$ satisfy \eqref{eq:state}-\eqref{eq:SDU} under this control $\alpha^*$. Consider the triple process $(\Lambda^{\alpha^*},P^{\alpha^*},Q^{\alpha^*})=(\Lambda_t^{\alpha^*},P_t^{\alpha^*},Q_t^{\alpha^*})_{t\in[0,T]}$ which solves \eqref{eq:lambda-sde} and \eqref{eq:p-sde}. Assume in addition that (i) $b,\sigma$ are affine in $(x,a)\in\R^d\times\R^l$; (ii) the aggregator $f$ is concave in $(x,a,y,z)\in\R^d\times\R^l\times\R^d\times\R^{d\times r}$ jointly, and the terminal reward function $g$ is concave in $x\in\R^d$.  If they satisfy the maximum condition \eqref{eq:smp} in Theorem \ref{thm:smp}, then $\alpha^*\in\U[0,T]$ is optimal. In fact, for any admissible $\beta\in\U[0,T]$,  we define $\phi(\epsilon):=J(\alpha^*+\epsilon (\beta-\alpha))$ for any $\epsilon\in[0,1]$. Then, under conditions (i) and (ii), the mapping $\phi$ is concave on $[0,1]$, and hence $J(\beta)-J(\alpha^*)=\phi(1)-\phi(0)\le\phi'(0)$. However, $\phi'(0)=\frac{\d}{\d\epsilon}J(\alpha^*+\epsilon(\beta-\alpha^*))|_{\epsilon=0}\le0$ by using \eqref{eq:variational} and the maximum condition \eqref{eq:smp}. Consequently, $J(\beta)\le J(\alpha^*)$ for all $\beta\in\U[0,T]$. Here, we used the fact that marginal-utility process $\Lambda^{\alpha}=(\Lambda_t^{\alpha})_{t\in[0,T]}$ is positive in terms of \eqref{eq:lambda-exp}.
	\end{remark}
	
	Note that the Hamiltonian gradient part in \eqref{eq:variational} depends not only on the time and state  $(t,X_t^\alpha)$, but also on the processes $(Y_t^\alpha,Z_t^\alpha,P_t^\alpha,Q_t^\alpha)$.  For the purpose of RL, we seek to represent the Hamiltonian gradient in terms of time and  state alone. Using the decoupling field for the utility BSDE, we show that the adjoint BSDE, after normalization by the marginal utility weight $\Lambda^{\alpha^\psi}$, admits a Markovian representation.
	\begin{lemma}[Decoupling Field of Adjoint Process]\label{lem:decoupling_PQ}
		Let Assumption~\ref{ass1} hold and fix $\psi\in\R^p$. Define the following $\R^d\times\R^{d\times r}$-valued processes $(\hat P^{\alpha^{\psi}},\hat Q^{\alpha^{\psi}})=(\hat P^{\alpha^{\psi}}_t,\hat Q^{\alpha^{\psi}}_t)_{t\in [0,T]}$ by
		\begin{align*}
			\hat P_t^{\alpha^{\psi}}:=\frac{P_t^{\alpha^{\psi}}}{\Lambda_t^{\alpha^{\psi}}},\quad\hat Q_t^{\alpha^{\psi}}:=\frac{Q_t^{\alpha^{\psi}}}{\Lambda_t^{\alpha^{\psi}}}-\hat P_t^{\alpha^{\psi}}\nabla_zf(\eta_t^{\alpha^{\psi}},Y_t^{\alpha^{\psi}},Z_t^{\alpha^{\psi}})^{\top},\quad \forall t\in [0,T].    
		\end{align*}
		Then, the pair of processes $(\hat P^{\alpha^{\psi}},\hat Q^{\alpha^{\psi}})=(\hat P_t^{\alpha^{\psi}},\hat Q_t^{\alpha^{\psi}})_{t\in[0,T]}$ satisfies the following normalized adjoint BSDE given by
		\begin{align}\label{eq:dec-PQ}
			\d\hat P_t^{\alpha^\psi}&=-\hat F^{\psi}(t,X_t^{\alpha^\psi},\alpha_t^{\psi},\hat P_t^{\alpha^\psi},\hat Q_t^{\alpha^\psi})\,\mathrm{d}t+\hat Q_t^{\alpha^\psi}\,\mathrm{d}W_t,\quad
			\hat P_T^{\alpha^\psi}=\nabla g(X_T^{\alpha^\psi}).
		\end{align}
		Here, the driver $\hat F^{\psi}:[0,T]\times\R^d\times\R^l\times\R^d\times\R^{d\times r}\to\R^d$ is defined by
		\begin{align}\label{eq:dec-F}
			\hat F^{\psi}(t,x,a,\hat p,\hat q)&:=\nabla_xb(t,x,a)\,\hat p
			+(\nabla_x\sigma(t,x,a))^{\top}\Big(\hat q+\hat p\,\nabla_z f(t,x,a,V^{\psi}(t,x),\hat z)^{\top}\Big)\nonumber\\
			&\quad+\nabla_yf(t,x,a,V^{\psi}(t,x),\hat z)\,\hat p+\hat q\,\nabla_z f(t,x,a,V^{\psi}(t,x),\hat z)\nonumber\\
			&\quad+\nabla_xf(t,x,a,V^{\psi}(t,x),\hat z),
		\end{align}
		where, $V^{\psi}(t,x)$ is the decoupling field given in Lemma~\ref{lem:decoupling_YZ} and $\hat z:=\sigma^{\top}(t,x,a)\nabla_xV^{\psi}(t,x)$. Consequently, there exists a jointly continuous decoupling field $v^\psi:[0,T]\times\R^d\to\R^d$ that is continuously differentiable in $x\in\R^d$ such that, $\d t\times\d\mathbb{P}$-a.s.
		\begin{align}\label{eq:decoupling-PQ}
			\hat P_t^{\alpha^{\psi}}=v^\psi(t,X_t^{\alpha^\psi}),\quad
			\hat Q_t^{\alpha^{\psi}}=(\nabla_xv^{\psi}(t,x))^{\top}\sigma(t,x,u^{\psi}(t,x)).
		\end{align}
		Furthermore, there exists a constant $C>0$ depending only on $T$ and $M$ introduced in Assumption~\ref{ass1} such that, for any $(t,x)\in[0,T]\times\R^d$,
		\begin{align}\label{eq:dec-PQ-bound}
			|v^\psi(t,x)|+|\nabla_xv^\psi(t,x)|\leq C(1+|x|).
		\end{align}
	\end{lemma}
	
	By applying Lemma~\ref{lem:decoupling_YZ} and Lemma~\ref{lem:decoupling_PQ}, we can finally interprete the Hamiltonian gradient $\nabla_aH$ as a deterministic function of $(t,X_t^{\alpha^{\psi}},\Lambda_t^{\alpha^{\psi}})$ for every parameter $\psi\in\R^p$.
	\begin{prop}[Hamiltonian Gradient Factorization]\label{prop:factorization}
		Let Assumption~\ref{ass1} hold. Then, for any $\psi\in\R^p$, 
		the Hamiltonian gradient admits the following factorization, $\d t\times\d\Pb$-a.s.
		\begin{align}\label{eq:factorization}	\na_aH(t,X_t^{\alpha^{\psi}},\alpha_t^\psi,Y_t^{\alpha^{\psi}},Z_t^{\alpha^{\psi}},P_t^{\alpha^{\psi}},Q_t^{\alpha^{\psi}},\Lambda_t^{\alpha^{\psi}})=\Lambda_t^{\alpha^{\psi}}\Phi^\psi(t,X_t^{\alpha^{\psi}}),
		\end{align}
		where the function $\Phi^{\psi}(t,x)$ is given by, for any $(t,x)\in [0,T]\times\R^d$,  
		{\small\begin{align*}
				\Phi^{\psi}(t,x)&=\nabla_aA\big(t,x,u^{\psi}(t,x),V^{\psi}(t,x),\sigma(t,x,u^{\psi}(t,x))^{\top}\nabla_xV^{\psi}(t,x),v^{\psi}(t,x),(\nabla_xv^{\psi}(t,x))^{\top}\sigma(t,x,u^{\psi}(t,x))\\
				&\quad+v^\psi(t,x)\nabla_z f(t,x,u^{\psi}(t,x),V^{\psi}(t,x),\sigma^{\top}(t,x,u^{\psi}(t,x))(\nabla_xV^{\psi}(t,x))^{\top}).
		\end{align*}}Here, $V^{\psi}$ and $v^{\psi}$ are the decoupling fields provided in Lemma~\ref{lem:decoupling_YZ} and Lemma~\ref{lem:decoupling_PQ}. The so-called the advantage rate function $A:[0,T]\times\R^d\times\R^l\times\R\times\R^r\times\R^d\times\R^{d\times r}\to\R$ is defined by $A(t,x,a,y,z,p,q):=b(t,x,a)^{\T}p+\tr(\sigma(t,x,a)^{\top}q)+f(t,x,a,y,z)$.
	\end{prop}
	
	\begin{proof}
		The desired result follows directly from Lemma~\ref{lem:decoupling_YZ}, Lemma~\ref{lem:decoupling_PQ} and the representation of Hamiltonian gradient \eqref{eq:nabla-a-H}.
	\end{proof}
	
	\subsection{The Policy Gradient Formula}\label{sec:pg}
	
	In this subsection, we derive the policy gradient formula based on the SMP. The following result provides an exact representation of the gradient of parameterized objective function.
	\begin{prop}\label{prop:gradient-J-psi}
		Let Assumption~\ref{ass1} hold. Then,  for any $\psi\in\R^p$,
		\begin{align}\label{eq:pg}
			\na_\psi \mathcal{J}(\psi)=\E\left[\int_0^T\Lambda_t^{\alpha^\psi}\big(\na_\psi u^\psi(t,X_t^{\alpha^\psi})+\na_\psi X_t^{\alpha^\psi}\na_x u^\psi(t,X_t^{\alpha^\psi})\big)\Phi^\psi(t,X_t)\d t\right].
		\end{align}
		Here, the gradient process $\na_{\psi}X^{u^{\psi}}=(\na_{\psi}X_t^{u^{\psi}})_{t\in[0,T]}$ solves the following linearized SDE that $\na_{\psi}X_0^{u^{\psi}}=0$ and 
		\begin{align}\label{eq:linX-parameter}
			&\d(\na_{\psi}X_t^{\alpha^\psi})=\big[\na_{\psi}X_t^{\alpha^\psi}(\na_x b(\eta_t^{\alpha^\psi})+\na_x u^\psi(t,X_t^{\alpha^\psi})\na_a b(\eta_t^{\alpha^\psi}))+\na_\psi u^\psi(t,X_t^{\alpha^\psi})\na_a b(\eta_t^{\alpha^\psi})\big]\d t\nonumber\\
			&\quad+\big[\na_{\psi}X_t^{\alpha^\psi}(\na_x\sigma(\eta_t^{\alpha^\psi})+\na_x u^\psi(t,X_t^{\alpha^\psi})\na_a \sigma(\eta_t^{\alpha^\psi}))+\na_\psi u^\psi(t,X_t^{\alpha^\psi})\na_a\sigma(\eta_t^{\alpha^\psi})\big]\d W_t.
		\end{align}
	\end{prop}
	
	\begin{proof}
		By the chain rule, the gradient of $\psi\to \mathcal{J}(\psi)$ is the gradient of $\alpha\to J(\alpha)$ in the direction of the total parameter sensitivity $\na_\psi u^\psi(t,X_t^{u^{\psi}})+\na_x u^\psi(t,X_t^{u^{\psi}})\na_\psi X_t^{u^{\psi}}$. Then, the desired gradient formula \eqref{eq:pg} follows from \eqref{eq:variational} and \eqref{eq:factorization}.
	\end{proof}
	
	\begin{remark}
		Compared with the additive case as in Bo et al. \cite{bohuangwang26}, two new difficulties arise from the SDU.
		\begin{itemize}
			\item {\bf Lack of a Markovian decoupling representation for $\Lambda^{\alpha}=(\Lambda_t^{\alpha})_{t\in[0,T]}$.} In the additive case, we have $\partial_y f\equiv\na_z f\equiv0$, $\Lambda_t^{\alpha}\equiv1$ by \eqref{eq:factorization}, and the adjoint process equals the value-function gradient, i.e., $P_t^{\alpha^{\psi}}=v^{\psi}(t,X_t)$ for $t\in[0,T]$. Consequently, $\na_aH$ itself is a deterministic function of $(t,x)$ and can be learned as a static function (cf. Lemma 3.2 and Eq.~(15) in \cite{bohuangwang26}). However, in the recursive utility case, $\Lambda^{\alpha}=(\Lambda_t^{\alpha})_{t\in[0,T]}$ is a stochastic exponential (a genuine path functional), and hence the gradient $\na_aH(t,X_t^{\alpha^\psi},\alpha^\psi_t,Y_t^{\alpha^\psi},Z_t^{\alpha^\psi},P_t^{\alpha^\psi},Q_t^{\alpha^\psi},\Lambda^{\alpha^\psi}_t)=\Lambda_t^{\alpha^\psi}\Phi^{\psi}(t,X_t^{\alpha^\psi})$ is \emph{not} a function of $(t,X_t^{\alpha^\psi})$ alone. Hence, the direct learning of the Hamiltonian gradient in the additive case is no longer applicable. This also explains why the unweighted deterministic policy gradient (without $\Lambda^{\alpha}$) cannot be directly extended to the recursive utility setting.
			
			\item {\bf Unobservability of the marginal utility process $\Lambda^{\alpha}=(\Lambda_t^{\alpha})_{t\in[0,T]}$.} The process $\Lambda^{\alpha}=(\Lambda_t^{\alpha})_{t\in[0,T]}$  represents the marginal utility (the utility gradient $\partial Y_0^{\alpha}/\partial Y_t^{\alpha}$), connected to the value process $(Y^{\alpha},Z^{\alpha})=(Y_t^{\alpha},Z_t^{\alpha})_{t\in[0,T]}$ through $\partial_y f$ and $\na_z f$. Although the aggregator $f$ is fully known, the pair $(Y^\alpha,Z^\alpha)$ is not directly observable at intermediate times. Consequently, $\Lambda^\alpha$ can not be computed directly from the available trajectory data and must instead be learned. Developing a data-driven method for learning this marginal utility process is the objective of Section~\ref{sec:dual}.
		\end{itemize}
	\end{remark}
	
	\section{The Dual Formulation and Learning $\Lambda^{\alpha}$}\label{sec:dual}
	
	As discussed in the preceding section, implementing the SMP-based policy gradient method requires the unobserved marginal utility process $\Lambda^\alpha$. In this section, we derive a dual representation of recursive utility and use it to construct a data-driven method for learning $\Lambda^\alpha$.
	
	\subsection{The Dual Representation}\label{sec:dual-repr}
	
	Let $(t,x,a)\in[0,T]\times\R^d\times\R^l$. Recall that
		$f(t,x,a,y,z)$ is concave in $(y,z)\in\R\times\R^{r}$ in Assumption \ref{ass1}, the sign associated with risk-averse recursive utility. For a dual slope $(\mu,\nu)\in\R\times\R^r$, define the \emph{concave conjugate} of $f$ in $(y,z)$ as follows:
	\begin{align}\label{eq:fenchel}
		f^\dagger(t,x,a,\mu,\nu):=\sup_{(y,z)\in\R\times\R^{r}}\{f(t,x,a,y,z)-\mu y-\nu^{\top}z\}.
	\end{align}
	The effective domain of $f^{\dagger}$ is
	$\mathrm{dom}(f^{\dagger}):=\{(t,x,a,\mu,\nu)\in[0,T]\times\R^d\times\R^l\times\R\times\R^r;-\infty<f^{\dagger}(t,x,a,\mu,\nu)<\infty\}$.
	The bound on the utility gradient in Assumption~\ref{ass1} implies
	$\mathrm{dom}(f^{\dagger})\subset [0,T]\times\R^d\times\R^l\times\{(\mu,\nu)\in\R\times\R^r;|\mu|^2+|\nu|^2\leq M^2\}$,
	where $M>0$ is the constant in that assumption. For
	$(t,x,a,\mu,\nu)\in[0,T]\times\R^d\times\R^l\times\R\times\R^r$,
	write the Fenchel maximizer, whenever it is well defined, by
	\begin{align}\label{eq:yz_minimizer}
		(y^*,z^*)(t,x,a,\mu,\nu):=\mathop{\arg\max}_{(y,z)\in\R\times\R^r}\{f(t,x,a,y,z)-\mu y-\nu^{\top}z\}.
	\end{align}
	
	The next lemma states when the Fenchel maximizer is well defined
	and continuous. Its proof is reported in Appendix~\ref{sec:appendix}.
	\begin{lemma}\label{lem:argmax}
		Let Assumption~\ref{ass1} hold. For any $(t,x,a)\in[0,T]\times\mathbb{R}^d\times\mathbb{R}^l$ and  $(\mu,\nu)\in\mathrm{int}\,\mathrm{dom}(f^\dagger)$, the function $(y,z)\to f(t,x,a,y,z)-\mu y-\nu^{\top}z$ attains its maximum at some point $(y^*,z^*)=(y^*,z^*)(t,x,a,\mu,\nu)$, which satisfies that
		\begin{align}\label{eq:munu_characterization}
			\nabla_{(y,z)}f(t,x,a,y^*,z^*)=(\mu,\nu),\quad f^\dagger(t,x,a,\mu,\nu)=f(t,x,a,y^*,z^*)-\mu y^*-\nu^{\top}z^*.
		\end{align}
		Furthermore, the argmax correspondence $(t,x,a,\mu,\nu)\mapsto\arg\max_{(y,z)}\{f(t,x,a,y,z)-\mu y-\nu^{\top}z\}$ is upper hemicontinuous.	
	\end{lemma}
	\begin{comment}
		Actually, it follows from the implicit function theorem that the map $(t,x,a,\mu,\nu)\mapsto(y^*,z^*)$ is continuously differentiable on
		$[0,T]\times\R^q\times\R^l\times\mathrm{int}(\mathrm{dom}\,f^{\dagger})$ and
		\begin{align}\label{eq:conv-y-deriv}
			&\partial_{(\mu,\nu)}(y^*,z^*)=-\Big(\nabla^2_{(y,z)}f\big(t,x,a,y^*,z^*\big)\Big)^{-1},\\
			&\partial_{(y,z)}(y^*,z^*)=-\left(\nabla^2_{(x,a)}f\big(t,x,a,y^*,z^*\big)\right)^{-1}\nabla_{(x,a)}\Big(\na_{(y,z)}f\big(t,x,a,y^*,z^*\big)\Big).
		\end{align}
		Consequently $f^{\dagger}$ is twice continuously differentiable  and it holds by the chain rule and simple calculations that
		\begin{align}\label{eq:dagger-gradinet-munu}
			\na_{(\mu,\nu)}f^{\dagger}(t,x,a,\mu,\nu)&=-(y^*,z^*)(t,x,a,\mu,\nu),\\\label{eq:dagger-gradinet-xa}
			\nabla_{(x,a)}f^{\dagger}(t,x,a,\mu,\nu)&=\nabla_{(x,a)}f\big(t,x,a,y^*(t,x,a,\mu,\nu),z^*(t,x,a,\mu,\nu)\big),\\\label{eq:dagger-Hessian}
			\nabla^2_{(\mu,\nu)}f^{\dagger}(t,x,a,\mu,\nu)&=-\Big(\nabla^2_{(y,z)}f\big(t,x,a,y^*(t,x,a,\mu,\nu),z^*(t,x,a,\mu,\nu)\big)\Big)^{-1}.
		\end{align}
	\end{comment}
	Assumption~\ref{ass1}-(A2) bounds the norm of $\nabla_{(y,z)}f$
	by $M$. In view of \eqref{eq:munu_characterization}, let $\Pi_M$
	be the set of $\R\times\R^r$-valued, $\Fb$-adapted processes
	$(K,L)=(K_t,L_t)_{t\in[0,T]}$ satisfying
	$\sup_{t\in[0,T]}|(K_t,L_t)|\leq M$, $\Pb$-a.s.
	The next lemma gives the concave counterpart of the variational
	price representation of El Karoui et al.~\cite[Proposition~3.6]{elkp97}.
	Their convex-generator result takes an essential supremum over
	feasible deflators. We omit the analogous proof here.
	\begin{lemma}[Dual Representation of Recursive Utility]\label{lem:dual}
		Let Assumption~\ref{ass1} hold. For a pair $(K,L)\in\Pi_M$,
		let $\Lambda^{K,L}=(\Lambda^{K,L}_t)_{t\in[0,T]}$ be the unique
		solution of linear SDE $\d\Lambda^{K,L}_t=\Lambda^{K,L}_t(K_t\d t+L_t^\top\d W_t)$ with $\Lambda^{K,L}_0=1$. Then, for any $\alpha\in\U[0,T]$, the dual representation is given by
		\begin{align}\label{eq:dual}
			\E[Y_0^\alpha]=\inf_{(K,L)\in\Pi_M}\E\left[\Lambda^{K,L}_T g(X_T^\alpha)+\int_0^T\Lambda_t^{K,L} f^\dagger(t,X_t^\alpha,\alpha_t,K_t,L_t)\d t\right],
		\end{align}
		where the infimum is attained at
		\begin{align}\label{eq:optimal-dual}
			K_t^*=\partial_y f(t,X_t^{\alpha},\alpha_t,Y_t^{\alpha},Z_t^{\alpha}),\quad
			L_t^*=\nabla_z f(t,X_t^{\alpha},\alpha_t,Y_t^{\alpha},Z_t^{\alpha}),\quad \forall t\in[0,T].
		\end{align}
	\end{lemma}
	
	\begin{remark}[The Supervision Signal]\label{rem:dual-useful}
		The supremum in \eqref{eq:fenchel} ranges over dummy variables
		$(y,z)$, independently of the utility processes
		$(Y^{\alpha},Z^{\alpha})=(Y^{\alpha}_t,Z^{\alpha}_t)_{t\in[0,T]}$.
		The right-hand side of \eqref{eq:dual} uses the trajectory, the
		driving noise increments needed to evaluate the deflator, and
		the known functions $f$ and $g$. It does not require
		$(Y^{\alpha},Z^{\alpha})$ or the state coefficients $(b,\sigma)$.
		For the unpenalized dual problem, the minimizing
		pair is $(K^*,L^*)=(K_t^*,L_t^*)_{t\in[0,T]}$ in
		\eqref{eq:optimal-dual}, provided that this pair is admissible.
		Minimizing the unpenalized objective in \eqref{eq:dual} therefore
		provides a supervision signal for the true gradients.
	\end{remark}
	
	The following lemma characterizes the objective function $J(\alpha)$ in \eqref{eq:objective} for any admissible dual pair. Its proof is provided in Appendix~\ref{sec:appendix}.
	\begin{lemma}\label{lem:Y0characterize}
		Let Assumption~\ref{ass1} hold. Consider an arbitrary control $\alpha\in\U[0,T]$. Then, for any dual pair $(K,L)\in\Pi_M$,
		\begin{align*}	\E\left[Y_0^{\alpha}\right]=\E\left[\Lambda_T^{K,L}g(X_T^{\alpha})+\int_0^T\Lambda_t^{K,L}\big(f(t,X_t^\alpha,\alpha_t,Y_t^\alpha,Z_t^\alpha)-K_tY_t^\alpha-L_t^{\top}Z_t^\alpha\big)\d t\right].
		\end{align*}
	\end{lemma}
	
	\subsection{Learning $\Lambda^{\alpha}$ by Penalized Dual Minimization}\label{sec:inner1}
	
	Fix the policy parameter $\psi\in\R^p$. We seek to learn
	$\Lambda^{\alpha}=(\Lambda^{\alpha}_t)_{t\in[0,T]}$. In light of
	Lemma \ref{lem:decoupling_YZ} and the density dynamics
	\eqref{eq:lambda-sde}, the coefficients determine $\ln\Lambda^{\alpha}$ by It\^o's formula. We parameterize them as
	$K_t:=h_1^{w_1}(t,X_t)$ and $L_t:=h_2^{w_2}(t,X_t)$ for
	$t\in[0,T]$. The maps $h_1^{w_1}:[0,T]\times\R^d\to\R$ and
	$h_2^{w_2}:[0,T]\times\R^d\to\R^r$ are parameterized functions
	satisfying Assumption \ref{ass_w} below, with
	parameters $w=(w_1,w_2)\in\R^{q_1}\times\R^{q_2}=\R^{q}$
	($q=q_1+q_2$).
	
	\begin{ass}\label{ass_w}
		Let $M>0$ be the constant given in Assumption~\ref{ass1}-{\rm(A2)}. For any $(t,x)\in [0,T]\times\R^d$, the parameterized mappings $w_1\to h_1^{w_1}(t,x)$ and $w_2\to h_2^{w_2}(t,x)$ are continuously  twice differentiable. Moreover, for any $(w,t,x)\in\R^q\times [0,T]\times\R^d$, the parameterized function $(h_1^{w_1},h_2^{w_2}):[0,T]\times\R^d\to\R\times\R^r$ satisfies that, for some constant $C>0$ depending on $(T,M)$ only,
		\begin{align*}
			|h_1^{w_1}(t,x)|+|h_2^{w_2}(t,x)|\leq M,\quad |\na_w(h_1^{w_1},h^{w_2}_2)(t,x)|+|\na_w^2(h_1^{w_1},h_2^{w_2})(t,x)|\leq C(1+|x|^2).
		\end{align*}
	\end{ass}
	
	\begin{remark}
		The constant $M$ in Assumption~\ref{ass1}-{\rm(A2)} is known since we have full information about the aggregator $f$.
	\end{remark}
	The corresponding candidate deflator has the following expression
	for $t\in[0,T]$.
	\begin{align}\label{eq:Lambda-w}
		\Lambda_t^w:=\Lambda_t^{K,L}=\exp\left(\int_0^t(h_1^{w_1}(s,X_s)-\tfrac12|h_2^{w_2}(s,X_s)|^2)\d s+\int_0^t h_2^{w_2}(s,X_s)^{\top}\d W_s\right).
	\end{align}
	Lemma~\ref{lem:dual} identifies the original utility value through unpenalized Fenchel dual minimization. When the true slope is admissible and represented by the learning class, the original objective  \eqref{eq:dual} and \eqref{eq:optimal-dual}  therefore serves as a perfect  criterion for learning the true gradients. However, gradient-based learning requires  uniformly Lipschitz continuous gradients for the parameterized objective. Since the aggregator $f$ only admits concavity in $(y,z)$ alone, the unpenalized conjugate $f^\dagger$ maybe not smooth, and its Fenchel maximizers $(y^*,z^*)$ need not to be unique. Even when uniqueness holds, these maximizers may not be integrable. Consequently, the parameterized loss need not have a uniformly Lipschitz gradient on the candidate class, and the constant required by the Taylor descent and summability argument may be infinite. This unboundedness issue can persist even under strict concavity without a uniform upper bound for the Hessian matrix $\na_{(y,z)}^2f$.
	
	To obtain explicit uniform bounds, we introduce a quadratic penalty in the primal maximization, with penalty parameter $\lambda>0$. The resulting conjugate is the Moreau envelope of the unpenalized conjugate, which is defined by, for $(t,x,a,\mu,\nu)\in{\cal C}_M:=[0,T]\times\R^d\times\R^l\times B_M^{1+r}$,
	\begin{align}\label{eq:f-dagger-lambda}
		f_\lambda^\dagger(t,x,a,\mu,\nu):=\sup_{(y,z)\in\mathbb R\times\R^r}\Big\{f(t,x,a,y,z)-\mu y-\nu^\top z-\frac{\lambda}{2}(|y|^2+|z|^2)\Big\}.
	\end{align}
	Since $\lVert\na_{(y,z)}f(\cdot)\rVert_{\infty}\leq M$ using Assumption~\ref{ass1}, the negative quadratic term dominates the at-most-linear growth of the remaining terms, ensuring that the supremum is attained. Moreover, the strict concavity induced by the penalty guarantees a unique maximizer given by
	\begin{align}\label{eq:lambda-maximizer}
		(y_\lambda^*,z_\lambda^*)(t,x,a,\mu,\nu):=\mathop{\arg\max}_{(y,z)\in\R\times\R^r} \left\{f(t,x,a,y,z)-\mu y-\nu^\top z-\frac{\lambda}{2}\big(|y|^2+|z|^2\big)\right\}.  
	\end{align}
	The first-order condition reads that
	\begin{align}\label{eq:FOC-lambda}
		\na_{(y,z)}f(t,x,a, (y_\lambda^*,z_\lambda^*)(t,x,a,\mu,\nu))=(\mu,\nu^{\top})^{\top}+\lambda  (y_\lambda^*,z_\lambda^*)(t,x,a,\mu,\nu).
	\end{align}
	This together with the bounds on $(\mu,\nu)$ and $\na_{(y,z)}f$  yields that
	\begin{align}\label{eq:maximizer-bound}
		|(y_\lambda^*,z_\lambda^*)(t,x,a,\mu,\nu)|\leq \frac{2M}{\lambda},\quad\forall (t,x,a,\mu,\nu)\in{\cal C}_M.
	\end{align}
	Then, the envelope identity and implicit differentiation give that, for $(t,x,a,\mu,\nu)\in{\cal C}_M$, 
	\begin{align}\label{eq:fdagger-gradient-munu}
		\na_{(\mu,\nu)}f^\dagger_\lambda(t,x,a,\mu,\nu)&=-(y^*_\lambda,z_\lambda^*)(t,x,a,\mu,\nu)),\\	\nabla_{(x,a)}f_\lambda^\dagger(t,x,a,\mu,\nu)&=\nabla_{(x,a)}f(t,x,a,(y^*_\lambda,z_{\lambda}^*)(t,x,a,\mu,\nu))\label{eq:fdagger-gradient-xa}\\
		\nabla_{(\mu,\nu)}(y_\lambda^*,z_\lambda^*)(t,x,a,\mu,\nu)&=\left(\na_{(y,z)}^2f(t,x,a,(y^*_\lambda,z_{\lambda}^*)(t,x,a,\mu,\nu))-\lambda I_{r+1}\right)^{-1}.\label{eq:yzstar-gradient}
	\end{align}
	Since $f$ is concave in $(y,z)$, its primal Hessian is negative semidefinite. Thus, the penalty ensures the invertibility and gives that
	\begin{align}\label{eq:Hessian-inverse-lower}
		\big(\na_{(y,z)}^2f-\lambda I_{1+r}\big)^{-1}\succeq -\lambda^{-1}I_{r+1},\quad\forall (t,x,a,\mu,\nu)\in{\cal C}_M.
	\end{align}
	Combining this bound with \eqref{eq:fdagger-gradient-munu} and \eqref{eq:yzstar-gradient}, we obtain
	\begin{align}\label{eq:f-dagger-hessian-convex}
		\na_{(\mu,\nu)}^2 f_{\lambda}^{\dagger}(t,x,a,\mu,\nu)\preceq \lambda^{-1}I_{r+1},\quad\forall (t,x,a,\mu,\nu)\in{\cal C}_M.
	\end{align}
	Hence, the conjugate gradient is uniformly Lipschitz with Lipschitz coefficient $\lambda^{-1}$.  This is the uniform smoothness estimate required in the Taylor descent argument. Inspired by Lemma~\ref{lem:dual} and Remark~\ref{rem:dual-useful}, we minimize the following parameterized objective over $w\in\R^q$,
	\begin{align}\label{eq:dual-loss}
		&\mathcal L_1^\lambda(w;\psi):=\E\left[\Lambda_T^w\,g(X_T^{\alpha^\psi})
		+\int_0^T\Lambda_t^w\,f^\dagger_\lambda(t,X_t^{\alpha^\psi},\alpha_t^{\psi},h_1^{w_1}(t,X_t^{\alpha^\psi}),h_2^{w_2}(t,X_t^{\alpha^\psi}))\d t\right].
	\end{align}
	One can easily verify that $\inf_{w\in\R^q}L_1^\lambda(w;\psi)>-\infty$. 
	Since the first-order condition \eqref{eq:FOC-lambda} identifies the gradient $\na_{(y,z)}f$ at the penalized maximizer as the candidate process $(K^w,L^w)=(K_t^w,L_t^w)_{t\in[0,T]}$ plus the penalty parameter times that maximizer, the true gradient given by $\nabla_{(y,z)}f(t,X_t^{\alpha^\psi},\alpha_t^\psi,Y_t^{\alpha^\psi},Z_t^{\alpha^\psi})$ needs not minimize the penalized objective $\Lc_1^\lambda(w;\psi)$, and the difference $\Lc_1^\lambda(w;\psi)-\E[Y_0^{\alpha^\psi}]$ may be negative because the penalty decreases the dual objective. Although the quadratic penalty introduces a bias into the learned parameterized functions, we will show in Section~\ref{sec:convergence} that the weighted error of the learned pair is bounded by $2M(\Lc_1^\lambda(w;\psi)-\inf_{w'\in\R^q}\Lc_1^\lambda(w';\psi))+O(\lambda)$, so that this bias is of order $O(\lambda)$ once the penalized objective is minimized. In return, the penalty ensures uniformly bounded maximizers and a smooth loss gradient. This leads to an inherent trade-off: a larger $\lambda$ yields a tighter upper bound on the dual Hessian, while a smaller $\lambda$ reduces the bias.  We will treat $\lambda$ as an algorithmic parameter and quantify in the outer-loop analysis how its decay balances the two inner-loop errors and outer-loop error.
	
	For fixed $\psi\in\R^p$ and the associated state process
	$X^{\alpha^\psi}=(X^{\alpha^\psi}_t)_{t\in[0,T]}$, the dependence on $w$ enters through $h_1^{w_1},h_2^{w_2}$ and $\Lambda^w$. The next lemma derives the gradient $\na_{w}\Lc_1^\lambda(w;\psi)$ using the product and chain rules. 	
	\begin{lemma}[Gradient of Dual Objective]\label{lem:grad-L1}
		Fix $\psi\in\R^p$. Then, $\Lc_1^\lambda(\cdot;\psi)\in C^1(\R^q)$. Furthermore, for any $w=(w_1,w_2)\in\R^q$, its gradient is given by
		\begin{align}\label{eq:gradL1}
			\na_w\Lc_1^\lambda(w;\psi)
			=\E\left[\na_w\Lambda_T^w\,g(X_T^{\alpha^\psi})\right]
			+\E\left[\int_0^T\left(f^\dagger_\lambda(t)\,\na_w\Lambda_t^w+\Lambda_t^w\,\na_w f^\dagger_\lambda(t)\right)\d t\right],
		\end{align}
		where, the process $f^\dagger_\lambda(t):=f^\dagger_\lambda(t,X_t^{\alpha^\psi},\alpha_t^\psi,K_t^w,L_t^w)$ with $K_t^w:=h_1^{w_1}(t,X_t^{\alpha^\psi})$ and $L_t^w:=h_2^{w_2}(t,X_t^{\alpha^\psi})$ for $t\in[0,T]$. The gradient $\na_w\Lambda_t^w=((\na_{w_1}\Lambda_t^w)^{\top},(\na_{w_2}\Lambda_t^w)^{\top})^{\top}$ solves the following linear SDE:
		\begin{align}\label{eq:gradLambdaSDE}
			\begin{cases}
				\displaystyle \na_{w_1}\Lambda_t^w=\int_0^t\left(K_s^w\na_{w_1}\Lambda_s^w+\Lambda_s^w\,\na_{w_1}K_s^w\right)\d s+\int_0^t\na_{w_1}\Lambda_s^w\,(L_s^w)^{\top}\d W_s,\\[0.6em]
				\displaystyle \na_{w_2}\Lambda_t^w=\int_0^tK_s^w\na_{w_2}\Lambda_s^w\d s+\int_0^t\left(\na_{w_2}\Lambda_s^w\,(L_s^w)^{\top}+\Lambda_s^w\na_{w_2}L_s^w\right)\d W_s.
			\end{cases}
		\end{align}
		The gradient of the Moreau envelope is defined by
		\begin{align}\label{eq:gradient-Moreau}
			\na_w f_\lambda^\dagger(t)=\begin{pmatrix}
				\na_{w_1}h_1^{w_1}(t,X_t^{\alpha^\psi})\pa_{\mu}f_\lambda^\dagger(t,X_t^{\alpha^\psi},\alpha_t^\psi,K_t^w,L_t^w)\\[0.2em]
				\na_{w_2}h_2^{w_2}(t,X_t^{\alpha^\psi})\na_\nu f_\lambda^\dagger(t,X_t^{\alpha^\psi},\alpha_t^\psi,K_t^w,L_t^w)
			\end{pmatrix}.
		\end{align}
	\end{lemma}
	
	The deflator $\Lambda^w$ in \eqref{eq:Lambda-w}, its gradient
	$\na_w\Lambda^w$ in \eqref{eq:gradLambdaSDE}, and the
	penalized conjugate $f^\dagger_\lambda$ in \eqref{eq:f-dagger-lambda} can be evaluated when the trajectory, the driving increments of $W=(W_t)_{t\in[0,T]}$ and the aggregator $f$ are available. We apply gradient descent to $\Lc_1^\lambda(w;\psi)$ with parameter $w=(w_1,w_2)\in\R^q$ using the following updates:
	\begin{align}\label{eq:w_update}
		w_1\leftarrow w_1-\kappa_{w_1}\nabla_{w_1}\Lc_1^\lambda(w;\psi),\quad w_2\leftarrow w_2-\kappa_{w_2}\nabla_{w_2}\Lc_1^\lambda(w;\psi)
	\end{align}
	with the corresponding learning rates given by $\kappa_{w_1},\kappa_{w_2}>0$.
	
	\begin{remark}[The Epstein-Zin Aggregator]\label{rem:ez}
		For the $z$-independent Epstein--Zin aggregator (Epstein and Zin \cite{epsteinzin89}), one can take $h_2^{w_2}\equiv0$. Consequently, $\Lambda_t^w=\exp(\int_0^t h_1^{w_1}(s,X_s)\d s)$ for $t\in[0,T]$ has no direct Brownian integral, and only $h_1^{w_1}$ is required to be learned. Moreover, $f^\dagger(c,\mu)=\sup_{y\in\R}\{f(c,y)-\mu y\}$ with $(c,\mu)\in\R_+\times\R$ reduces to the Legendre transform of $y\to f(c,y)$ with $c>0$ fixed. In particular, consider the normalized Epstein-Zin aggregator with elasticity of intertemporal substitution (EIS) $\psi\neq1$ (set $\rho=1/\psi$), relative risk aversion $\gamma\neq1$ and discount rate $\delta>0$, which is given by
		\begin{align}\label{eq:E-Z-aggregator}
			f(c,y)=\frac{\delta}{1-\rho}\left[c^{1-\rho}((1-\gamma)y)^{
				\frac{\rho-\gamma}{1-\gamma}}-(1-\gamma)y\right],\quad \forall (c,y)\in\R_+\times\R.    
		\end{align}
		In this case, we have $\nabla_z f\equiv0$ (and hence $\nu\equiv0$); while for $(c,y)\in\R_+\times\R$, one has
		\begin{align*}
			\partial_y f(c,y)=\frac{\delta}{1-\rho}\left[c^{1-\rho}(\rho-\gamma)((1-\gamma)y)^{-\frac{1-\rho}{1-\gamma}}-(1-\gamma)\right]. 
		\end{align*}
		The maximizer $y^*(\mu)$ in \eqref{eq:yz_minimizer} satisfies
		the first-order condition $\partial_y f(c,y^*(\mu))=\mu$.
		Substituting gives $f^\dagger(c,\mu)=f(c,y^*(\mu))-\mu y^*(\mu)$
		for $(c,\mu)\in\R_+\times\R$. In the additive CRRA case
		$\rho=\gamma$, the derivative is $\partial_y f\equiv-\delta$.
		Hence, $\mu=-\delta$ and $\Lambda_t=e^{-\delta t}$ are deterministic. The limiting cases $\rho=1$ and $\gamma=1$ are understood in the usual logarithmic sense.
	\end{remark}

	\section{The Algorithm}\label{sec:algorithm}
	
	\subsection{Learning $\Phi^{\psi}$ and Policy Parameter $\psi$}\label{sec:inner2}
	
	In this subsection, we complete the algorithm by describing how
	to learn the function $\Phi^\psi$ in \eqref{eq:pg} and update the optimal policy parameter $\psi\in\R^p$, following the methodology of Bo et al.~\cite{bohuangwang26}.
	
	Fix $\psi\in\R^p$ and suppose that the weight process $\Lambda^{w^*(\psi)}$ has been learned. We approximate $\Phi^\psi:[0,T]\times\R^d\to\R^l$ by a parametrized function $h^\theta:[0,T]\times\R^d\to\R^l$ satisfying Assumption \ref{ass_t} below with unknown $\theta\in\R^n$ and minimize the following $\Lambda^{\alpha^\psi}$-weighted $L^2$ loss given by
	\begin{align}\label{eq:weighted-L2}
		\mathcal L_2(\theta;\psi)=\frac12\E\left[\int_0^T\Lambda_t^{\alpha^\psi}
		\left|h^\theta(t,X_t^{\alpha^\psi})-\Phi^\psi(t,X_t^{\alpha^\psi})\right|^2\d t\right].	
	\end{align}
	
	\begin{ass}\label{ass_t}
		For any $(t,x)\in[0,T]\times\R^d$, the parameterized function $\theta\to h^{\theta}(t,x)$ is twice continuously differentiable. There exists a positive mapping $t\to M_1(t)$ satisfying $\int_0^TM_1(t)^4\d t\leq M$ with $M$ introduced in Assumption~\ref{ass1} such that, for any $(\theta,t,x)\in\R^n\times[0,T]\times\R^d$,
		\begin{align*}
			|h^{\theta}(t,x)|+|\nabla_{\theta}h^{\theta}(t,x)|+|\nabla_{\theta}^2h^{\theta}(t,x)|\leq M_1(t)(1+|x|^2).
		\end{align*}
	\end{ass}
	A direct calculation yields the following gradient formula, for $\theta\in\R^{n}$,
	{\small\begin{align*}%\label{eq:grad-L2}
			\nabla_\theta\mathcal L_2(\theta;\psi)&=\E\left[\int_0^T\Lambda_t^{\alpha^\psi}
			\nabla_\theta h^\theta(t,X_t^{\alpha^\psi})
			h^\theta(t,X_t^{\alpha^\psi})\d t\right]-\E\left[\int_0^T\Lambda_t^{\alpha^\psi}\nabla_\theta h^\theta(t,X_t^{\alpha^\psi})\Phi^\psi(t,X_t^{\alpha^\psi})\d t\right].
	\end{align*}}The 1st term in the above display can be evaluated by replacing the unknown weight $\Lambda^{\alpha^\psi}$ with its learned approximation $\Lambda^{w^*(\psi)}$. The 2nd term, however, involves the unknown function $\Phi^\psi$ and is estimated using the SMP perturbation formula \eqref{eq:variational}. More precisely, for each component $\theta_l$ ($l=1,\ldots,n$) of $\theta\in\R^n$, we take the perturbation direction $\beta_t=\nabla_{\theta_l}h^\theta(t,X_t^{\alpha^\psi})$ to obtain, for $l=1,\ldots,n$,
	\begin{align}\label{eq:perturbation-target}
		\E\left[\int_0^T\Lambda_t^{w^*(\psi)}\pa_{\theta_l}h(\cdot,X_{\cdot}^{\alpha^\psi})^\top\Phi^\psi(t,X_t^{\alpha^\psi})\d t\right]\approx
		\frac{\E\Big[Y_0^{\alpha^{\psi}+\epsilon\pa_{\theta_l}h(\cdot,X_{\cdot}^{\alpha^\psi})}\Big]-\E[Y_0^\alpha]}{\epsilon}.
	\end{align}
	Hence, the approximating partial derivatives are given by, for $l=1,\dots,n$,
	\begin{align}\label{eq:L2gradient_approx}
		\widehat{\pa_{\theta_l}\Lc_2}(\theta;\psi)=	\E\left[\int_0^T\Lambda_t^{w^*(\psi)}\pa_{\theta_l} h^\theta(t,X_t^{\alpha^\psi})^\top h^\theta(t,X_t^{\alpha^\psi})\d t\right]-\frac{\E\Big[Y_0^{\alpha^{\psi}+\epsilon\pa_{\theta_l}
				h^\theta(\cdot,X_\cdot)}\Big]-\E[Y_0^\alpha]}{\epsilon}.
	\end{align}
	Denote by $\widehat{\na_{\theta}\Lc_2}(\theta;\psi)=(\widehat{\pa_{\theta_1}\Lc_2}(\theta;\psi),\ldots,\widehat{\pa_{\theta_n}\Lc_2}(\theta;\psi))^{\top}$ and update the parameter $\theta$ by (inexact) gradient descent given by
	\begin{align}\label{eq:theta_update}
		\theta\leftarrow \theta-\kappa_\theta\widehat{\na_{\theta}\Lc_2}(\theta;\psi),
	\end{align} 
	where $\kappa_\theta>0$ is the learning rate. This is the recursive analogue of the inner loop in \cite{bohuangwang26}. It follows from Lemma \ref{lem:control-stability} that the approximation error of \eqref{eq:perturbation-target} is $O(\epsilon\|\na_\theta h^{\theta}(\cdot,X_\cdot^{\alpha^\psi})\|_{L^4}^2)$. 
	
	With both $\Lambda^{w^*(\psi)}=(\Lambda^{w^*(\psi)}_t)_{t\in[0,T]}$ and $h^{\theta^*(\psi)}:[0,T]\times\R^d\to\R^l$ being learned, we approximate the gradient $\nabla_{\psi}{\cal J}(\psi)$ in Proposition \ref{prop:gradient-J-psi} by
	\begin{align}\label{eq:pg-approx}
		\widehat{\na_\psi \mathcal{J}}(\psi)=\E\left[\int_0^T\Lambda_t^{w^*(\psi)}\,\big(\na_\psi u^\psi(t,X_t^{\alpha^{\psi}})+\Delta^{\psi,\delta}_t\na_x u^\psi(t,X_t^{\alpha^{\psi}})\big)h^{\theta^*(\psi)}(t,X_t^{\alpha^{\psi}})\d t\right],
	\end{align}
	{\sloppy where $\Delta_t^{\psi,\delta}:=(\Delta_t^{\psi,\delta,1},\dots,\Delta_t^{\psi,\delta,p})\in\R^{p\times d}$ with ${\Delta_t^{\psi,\delta,m}=\frac{X^{\alpha^{\psi+e_m\delta}}_t-X_t^{\alpha^{\psi}}}{\delta}}$ being the finite difference approximation to $\nabla_{\psi}X_t^{\alpha^\psi}$ along the vector $m$-th standard basis vector $e_m=(0,\dots,0,1,0,\dots,0)^{\top}$. Thanks to Lemma 3.4 in \cite{bohuangwang26}, the squared error caused by replacing the state sensitivity $\nabla_{\psi}X_t^{\alpha^\psi}$ by $\Delta_t^{\psi,\delta}$ is of order $\delta^2$. We then 
		update the policy parameter $\psi\in\R^p$ according to (inexact) gradient ascent given by\par}
	\begin{align}\label{eq:policy_update}
		\psi\leftarrow\psi+\kappa_\psi\widehat{\na_\psi \mathcal{J}}(\psi)
	\end{align}
	with $\kappa_\psi>0$ being the learning rate.
	
	\subsection{Monte Carlo and Algorithm Implementation}
	\label{sec:mc}
	
	In this subsection, we present the complete implementable algorithm. We approximate all expectations and integrals using Monte Carlo averages over sampled trajectories. Specifically, for a time discretization $0=t_0<t_1<\cdots<t_{N_T}=T$ with $\Delta t_j:=t_{j+1}-t_j$ for $j=0,1,\ldots,N_T-1$, and collect $N$ trajectories to form the dataset given by
	\begin{align}\label{eq:data}
		\mathcal D=\Big\{\big(X^{\alpha^{\psi}}_{t_j,i},\alpha^{\psi}_{t_j,i},g(X_{T,i}^{\alpha^\psi}),\Delta W_{t_j,i},Y^{\alpha^{\psi}}_{0,i}\big);~
		i=1,\dots,N,\ j=0,\dots,N_T\Big\}.
	\end{align}
	
	\paragraph{Implementation of $\Lambda$ and dual Objective.} Fix the policy parameter $\psi\in\R^p$. Then, for any $w\in\R^q$, the recursion of $\Lambda^w$ is given by, for $j=0,1,\ldots,N_T-1$,
	\begin{align}\label{eq:lambda-disc}
		\Lambda^{w}_{t_{j+1},i}&=\Lambda^{w}_{t_j,i}\exp\left(\big(h_1^{w_1}(t_j,X^{\alpha^\psi}_{t_j,i})-\tfrac12|h_2^{w_2}(t_j,X^{\alpha^\psi}_{t_j,i})|^2\big)\Delta t_j+h_2^{w_2}(t_j,X^{\alpha^\psi}_{t_j,i})^{\top}\Delta W_{t_j,i}\right),\nonumber\\
		\Lambda^{w}_{t_0}&=1,
	\end{align}
	and the Monte-Carlo dual objective is given by
	\begin{align}\label{eq:dual-loss-disc}
		&\mathcal L_1^{\lambda,N,N_T}(w;\psi)\\
		&=\frac1N\sum_{i=1}^N\left(\sum_{j=0}^{N_T-1}\Lambda^{w}_{t_j,i}\,f^\dagger_\lambda\big(t_j,X^{\alpha^{\psi}}_{t_j,i},\alpha^{\psi}_{t_j,i},h_1^{w_1}(t_j,X^{\alpha^{\psi}}_{t_j,i}),h_2^{w_2}(t_j,X^{\alpha^{\psi}}_{t_j,i})\big)\Delta t_j+\Lambda^{w}_{t_{N_T},i}g(X^{\alpha^\psi}_{t_{N_T},i})\right).\nonumber
	\end{align}
	
	\paragraph{Implementation of gradient of $\mathcal L_1$.} Differentiating \eqref{eq:lambda-disc} with respect to $w\in\R^q$ gives the recursion of $\na_w\Lambda^w$ with initial condition $\na_w\Lambda_{t_0,i}^{w}=0$, for $j=0,1,\dots,N_T-1$,
	\begin{align}\label{eq:gradLambda-disc}
		\na_{w_1}\Lambda^{w}_{t_{j+1},i}&=\Big(\na_{w_1}\Lambda^{w}_{t_j,i}+\Lambda^{w}_{t_j,i}\,\na_{w_1}h_1^{w_1}(t_j,X^{\alpha^\psi}_{t_j,i})\Delta t_j\Big)\exp\big(\xi_{t_j,i}\big),\\\nonumber
		\na_{w_2}\Lambda^{w}_{t_{j+1},i}&=\Big(\na_{w_2}\Lambda^{w}_{t_j,i}+\Lambda^{w}_{t_j,i}\na_{w_2}h_2^{w_2}(t_j,X^{\alpha^\psi}_{t_j,i})\big(\Delta W_{t_j,i}-h_2^{w_2}(t_j,X^{\alpha^\psi}_{t_j,i})\Delta t_j\big)\Big)\exp\big(\xi_{t_j,i}\big),
	\end{align}
	where $\xi_{t_j,i}:=\big(h_1^{w_1}(t_j,X^{\alpha^\psi}_{t_j,i})-\tfrac12|h_2^{w_2}(t_j,X^{\alpha^\psi}_{t_j,i})|^2\big)\Delta t_j+h_2^{w_2}(t_j,X^{\alpha^\psi}_{t_j,i})^{\top}\Delta W_{t_j,i}$ is the exponent in \eqref{eq:lambda-disc}, so that \eqref{eq:gradLambda-disc} is the exact derivative of \eqref{eq:lambda-disc} and has \eqref{eq:gradLambdaSDE} as its continuous counterpart.
	Hence, by Lemma~\ref{lem:grad-L1}, the Monte-Carlo and time-discretized gradient of the dual objective is given by
	\begin{align}\label{eq:grad-L1-disc}
		&\widehat{\na_w\Lc_1}^{\lambda,N,N_T}(w;\psi)\\
		&\quad:=\frac1N\sum_{i=1}^N\bigg(\na_w\Lambda^{w}_{t_{N_T},i}\,g(X^{\alpha^\psi}_{t_{N_T},i})+\sum_{j=0}^{N_T-1}\Big(f^\dagger_{\lambda,i}(t_j)\,\na_w\Lambda^{w}_{t_j,i}+\Lambda^{w}_{t_j,i}\,\na_w f^\dagger_{\lambda,i}(t_j)\Big)\Delta t_j\bigg),\nonumber	
	\end{align}
	where $f^\dagger_{\lambda,i}(t_j)$ and $\nabla_w f^\dagger_{\lambda,i}(t_j)=\big((\nabla_{w_1}f^\dagger_{\lambda,i}(t_j))^{\top},(\nabla_{w_2} f^\dagger_{\lambda,i}(t_j))^{\top}\big)^{\top}$ are computed as follows: \begin{align*}
		f^\dagger_{\lambda,i}(t_j)&=f^\dagger_\lambda(t_j,X^{\alpha^\psi}_{t_j,i},\alpha^{\psi}_{t_j,i},h_1^{w_1}(t_j,X^{\alpha^\psi}_{t_j,i}),h_2^{w_2}(t_j,X^{\alpha^\psi}_{t_j,i})),\\
		\nabla_{w_1}f^\dagger_{\lambda,i}(t_j)&=\nabla_{w_1}h_1^{w_1}(t_j,X^{\alpha^\psi}_{t_j,i})\pa_\mu f_\lambda^\dagger(t_j,X^{\alpha^\psi}_{t_j,i},\alpha^{\psi}_{t_j,i},h_1^{w_1}(t_j,X^{\alpha^\psi}_{t_j,i}),h_2^{w_2}(t_j,X^{\alpha^\psi}_{t_j,i})),\\
		\nabla_{w_2}f^\dagger_{\lambda,i}(t_j)&=\nabla_{w_2}h_2^{w_2}(t_j,X^{\alpha^\psi}_{t_j,i})\na_\nu f_\lambda^\dagger(t_j,X^{\alpha^\psi}_{t_j,i},\alpha^{\psi}_{t_j,i},h_1^{w_1}(t_j,X^{\alpha^\psi}_{t_j,i}),h_2^{w_2}(t_j,X^{\alpha^\psi}_{t_j,i})).
	\end{align*}
	The corresponding Monte Carlo estimation error for the gradient is
	\begin{align}\label{eq:err-gradL1}
		e^{\lambda,N,N_T}(w;\psi):=\widehat{\na_w\Lc_1}^{\lambda,N,N_T}(w;\psi)-\na_w\Lc_1^\lambda(w;\psi),
	\end{align}
	which tends to $0$ as $N,N_T\to\infty$.
	
	\paragraph{Implementation of inner loop 2.} Fix the policy parameter $\psi\in\R^p$. Then, for any $\theta\in\R^n$, it follows from \eqref{eq:L2gradient_approx} that the Monte-Carlo and time-discretized version $\widehat{\na_\theta \Lc_2}^{N,N_T}(\theta;\psi)=(\widehat{\pa_{\theta_1}\Lc_2}^{N,N_T}(\theta;\psi),\ldots,\widehat{\pa_{\theta_n}\Lc_2}^{N,N_T}(\theta;\psi))^{\top}$ is given by, for $l=1,\dots,n$,
	\begin{align}\label{eq:gradientL2}
		&\widehat{\pa_{\theta_l}\Lc_2}^{N,N_T}(\theta;\psi)\\
		&\quad=\frac1N\sum_{i=1}^N\left(\sum_{j=0}^{N_T-1}\Lambda_{t_j,i}^{w^*(\psi)}\pa_{\theta_l}h^{\theta}(t_j,X_{t_j,i}^{\alpha^\psi})^{\top}h^{\theta}(t_j,X_{t_j,i}^{\alpha^\psi})\Delta t_j-\frac{Y_{0,i}^{\alpha^{\psi}_{\cdot}+\epsilon\pa_{\theta_l}h^{\theta}(\cdot,X_{\cdot,i}^{\alpha^{\psi}})}-Y_{0,i}^{\alpha^\psi}}{\epsilon}\right).\nonumber
	\end{align}
	To quantify the approximation error of the gradient estimator
	in \eqref{eq:gradientL2}, we decompose it into three parts:
	the learning error $e_{\Lambda}(\theta;\psi)$ of $\Lambda^{\alpha^\psi}$, the first-order variation
	error $e_{\rm var}(\theta;\psi)$, and the Monte-Carlo and time-discretization error $e_{\rm MC}^{N,N_T}(\theta;\psi)$.
	More precisely, the learning error is given by 
	\begin{align}\label{eq:lambda-error}
		e_{\Lambda}(\theta;\psi):=\E\left[\int_0^T
		(\Lambda_t^{w^*(\psi)}-\Lambda_t^{\alpha^\psi})
		\na_\theta h^\theta(t,X_t^{\alpha^\psi})h^\theta(t,X_t^{\alpha^\psi})\d t
		\right].
	\end{align}
	The first-order variation error $e_{\rm var}=(e_{{\rm var},1}^\epsilon,\ldots,e_{{\rm var},n}^\epsilon)^{\top}$ is defined by, for $l=1,\dots,n$
	\begin{align}\label{eq:variation-error}
		e_{\mathrm{var},l}^{\epsilon}(\theta;\psi):=\frac{1}{\epsilon}\E\left[
		Y_0^{\alpha^\psi+\epsilon\pa_{\theta_l}h^{\theta}(\cdot,X_{\cdot}^{\alpha^\psi})}-Y_0^{\alpha^\psi}\right]-\E\left[\int_0^T\Lambda_t^{\alpha^\psi}\pa_{\theta_l}h^{\theta}(t,X_{t}^{\alpha^\psi})^\top\Phi^\psi(t,X_t^{\alpha^\psi})\d t\right].
	\end{align}
	Then, $|e_{\rm var}(\theta;\psi)|$ is of order $O(\epsilon\|\na_\theta h(\cdot,X_{\cdot}^{\alpha^\psi})\|_{L^4}^2)$ by using \eqref{eq:remainder-bound}. Finally, we define the Monte-Carlo and time-discretization error by
	\begin{align}\label{eq:MC-error-L2}
		e_{\mathrm{MC}}^{N,N_T}(\theta;\psi)
		:=\widehat{\na_\theta\Lc_2}^{N,N_T}(\theta;\psi)-\widehat{\na_\theta\Lc_2}(\theta;\psi).
	\end{align}
	
	\paragraph{Implementation of policy gradient.} The time-discretized version of \eqref{eq:pg-approx} becomes that, for $\psi\in\R^p$,
	{\small\begin{align}\label{eq:pg-disc}
			\widehat{\na_\psi{\cal J}}^{N,N_T}(\psi)=\frac1N\sum_{i=1}^N\sum_{j=0}^{N_T-1}\Lambda^{w^*(\psi)}_{t_j,i}
			\big(\na_\psi u^\psi(t_j,X^{\alpha^{\psi}}_{t_j,i})+\Delta^{\psi,\delta}_{t_j,i}\na_x u^\psi(t_j,X^{\alpha^{\psi}}_{t_j,i})\big)h^\theta(t_j,X^{\alpha^{\psi}}_{t_j,i})\Delta t_j,
	\end{align}}where the state sensitivity $\Delta_{t_j,i}^{\psi,\delta}$ is the $i$-th sample realization of $\Delta_{t_j}^{\psi,\delta}$.  To quantify the approximation error of the policy gradient
	estimator in \eqref{eq:pg-disc}, we decompose it into three parts: the $(\Lambda,\Phi)$-learning error $E_{\Lambda,\Phi}(\psi)$, the finite difference error $E_{\rm dif}^\delta(\psi)$, and the Monte-Carlo and time-discretization error $E_{\rm MC}^{N,N_T}(\psi)$. More precisely, let $G^\psi(t):=
	\nabla_\psi u^\psi(t,X_t^{\alpha^\psi})
	+\nabla_\psi X_t^{\alpha^\psi}\nabla_xu^\psi(t,X_t^{\alpha^\psi})$.
	We define the $(\Lambda,\Phi)$-learning error by
	\begin{align}\label{eq:lambdaphi-error-pg}
		E_{\Lambda,\Phi}(\psi):=\E\left[\int_0^T
		G^\psi(t)\left(\Lambda_t^{w^*(\psi)}h^{\theta^*(\psi)}(t,X_t^{\alpha^\psi})-\Lambda_t^{\alpha^\psi}\Phi^\psi(t,X_t^{\alpha^\psi})\right)\,\d t\right].
	\end{align}
	The finite difference error is given by
	\begin{align}\label{eq:diff-error-pg}
		E_{\rm dif}^\delta(\psi):=\E\left[\int_0^T\Lambda_t^{w^*(\psi)}
		\big(\Delta_t^{\psi,\delta}-\nabla_\psi X_t^{\alpha^\psi}\big)\nabla_xu^\psi(t,X_t^{\alpha^\psi})h^{\theta^*(\psi)}(t,X_t^{\alpha^\psi})
		\d t\right].
	\end{align}
	Lastly, we define the Monte-Carlo and time-discretization error by
	\begin{align}\label{eq:MC-error-pg}
		E_{\rm MC}^{N,N_T}(\psi):=\widehat{\nabla_\psi\mathcal J}^{N,N_T}(\psi)
		-\widehat{\nabla_\psi\mathcal J}(\psi).
	\end{align}
	
	The complete learning procedure is summarized in 
	Algorithm~\ref{alg:complete}. The two inner loops are the recursive analogues of the SMP-RL inner loop \cite{bohuangwang26}. Specifically, the first inner loop learns the state-price density $\Lambda^{\alpha}=(\Lambda^{\alpha}_t)_{t\in[0,T]}$ via the dual formulation using the explicit Monte Carlo gradient \eqref{eq:grad-L1-disc}, while the second inner loop  learns the normalized Hamiltonian gradient $\Phi$ under the $\Lambda$-weight. An important feature of the proposed algorithm is that neither the value function $V(t,x)$ nor the associated utility processes $(Y^{\alpha},Z^{\alpha})
	=(Y_t^{\alpha},Z_t^{\alpha})_{t\in[0,T]}$ need to be explicitly 
	learned throughout the learning procedure.
	\begin{algorithm}[htbp]
		\begin{algorithmic}[1]
			\Require initial parameters $w=(w_1,w_2),\theta,\psi$; learning rates $\kappa_{w_1},\kappa_{w_2},\kappa_\theta,\kappa_\psi$;
			perturbation steps $\epsilon,\delta$; penalty parameter $\lambda$; iteration numbers $N_{iter},N_{inner-1},N_{inner-2}$; number of trajectories $N$; time grid $N_T$.
			\For{$\ell=1$ \textbf{to} $N_{iter}$}
			\State \textbf{(1) Data collection:} using the current policy $\alpha^{\psi}$, sample $N$ trajectories
			\begin{align*}
				\mathcal D^{(\ell)}=\Big\{\big(X^{\alpha^{\psi}}_{t_j,i},\alpha^{\psi}_{t_j,i},g(X^{\alpha^{\psi}}_{T,i}),\Delta W_{t_j,i},Y_{0,i}^{\alpha^{\psi}}\big);~i=1,\dots,N,~j=0,\dots,N_T\Big\}.
			\end{align*}
			\State \textbf{(2) Inner loop 1 (learning $\Lambda^{w}$ by dual minimization):}
			\For{$k=1$ \textbf{to} $N_{inner-1}$}
			\State build $\{\Lambda^{w}_{t_j,i}\}$ by \eqref{eq:lambda-disc}, and compute the Moreau envelope $f^\dagger_{\lambda,i}(t_j)$ by \eqref{eq:lambda-maximizer};
			\State compute $\widehat{\na_w\mathcal L_1}^{\lambda,N,N_T}$ by \eqref{eq:grad-L1-disc}, with the log-sensitivity given by
			\eqref{eq:gradLambda-disc};
			\State update $\displaystyle w_1\leftarrow w_1-\kappa_{w_1}\widehat{\na_{w_1}\mathcal L_1}^{\lambda,N,N_T}$ and
			$\displaystyle w_2\leftarrow w_2-\kappa_{w_2}\widehat{\na_{w_2}\mathcal L_1}^{\lambda,N,N_T}$.
			\EndFor
			\State inner loop 1 terminates with $w^*(\psi)$.
			\State \textbf{(3) Inner loop 2 (learning $\Phi^{\psi}$ under the $\Lambda$-weight):}
			\For{$k=1$ \textbf{to} $N_{inner-2}$}
			\State run the perturbed policy
			$\alpha^{\psi}+\epsilon\,\na_{\theta_l}h^{\theta}(\cdot,X_{\cdot}^{\alpha^{\psi}})$ and collect the data
			\begin{align*}
				\big\{Y^{\alpha^{\psi}+\epsilon\na_{\theta_l}h^{\theta}(\cdot,X_{\cdot}^{\alpha^{\psi}})}_{0,i};~ i=1,\dots,N\big\},\quad l=1,\dots,n.
			\end{align*}
			\State compute $\widehat{\na_\theta\mathcal L_2}^{N,N_T}$ by \eqref{eq:gradientL2}, with $\Lambda^{\alpha^\psi}$ replaced by
			$\Lambda^{w^*(\psi)}$ from the inner loop 1;
			\State update $\displaystyle \theta\leftarrow\theta-\kappa_\theta\widehat{\na_\theta\mathcal L_2}^{N,N_T}$.
			\EndFor
			\State inner loop 2 terminates with $\theta^*(\psi)$.
			\State \textbf{(4) Policy update (SMP policy gradient):}
			\State compute the finite difference state sensitivity $\{\Delta^{\psi,\delta}_{t_j,i}\}$ with perturbation step $\delta$;
			\State compute $\widehat{\na_\psi\mathcal J}^{N,N_T}$ by \eqref{eq:pg-disc}, with $h^{\theta^*(\psi)}$ and $\Lambda^{w^*(\psi)}$ returned by the two inner loops;
			\State update $\displaystyle \psi\leftarrow\psi+\kappa_\psi\widehat{\na_\psi\mathcal J}^{N,N_T}$.
			\EndFor
			\State \textbf{Output:} learned parameters $w,\theta,\psi$.
		\end{algorithmic}
		\caption{Dual-based $\Lambda$ learning + SMP policy gradient for recursive utility (Monte Carlo)}
		\label{alg:complete}
	\end{algorithm}
	
\subsection{The Case of Unobservable Initial Utility}\label{sec:unobs}
	
So far, we have assumed that the initial utility $Y_0^{\alpha^\psi}$ is observed, as in the dataset \eqref{eq:data}; it is used in the 2nd inner loop through finite difference terms $(\E[Y_0^{\alpha^\psi+\epsilon\na_{\theta_l}h^\theta}]-\E[Y_0^{\alpha^\psi}])/\epsilon$ for $l=1,\ldots,n$ in \eqref{eq:gradientL2}. As noted in Remark~\ref{rem:runningwardonserve}, in some practical situations even $Y_0^{\alpha^\psi}$ is not observable, and the available data consist only of the state-action trajectories, the terminal utility and the Brownian increments. In this subsection, we propose a variant of the algorithm for this case. We only provide the algorithm and will not give a convergence analysis for it.
	
	\paragraph{Estimating $\E[Y_0^\alpha]$ via the dual representation.} For a given (Markovian) policy $\alpha\in\U[0,T]$, the dual representation \eqref{eq:dual} in Lemma~\ref{lem:dual} expresses $\E[Y_0^\alpha]$ as the infimum of an expectation that depends only on the observable quantities $(X^\alpha,\alpha,g(X^{\alpha}),\Delta W)$, i.e.,
	\begin{align*}
		\E[Y_0^\alpha]=\inf_{(K,L)\in\Pi_M}\E\left[\Lambda^{K,L}_Tg(X^\alpha_T)+\int_0^T\Lambda^{K,L}_tf^\dagger(t,X^\alpha_t,\alpha_t,K_t,L_t)\d t\right],
	\end{align*}
	and the infimum is attained at the pair $(K^*,L^*)=(K_t^*,L_t^*)_{t\in[0,T]}$ given by \eqref{eq:optimal-dual}. This suggests using RHS of \eqref{eq:dual} as a surrogate observation of the initial utility. As in Subsection~\ref{sec:inner1}, we parameterize $K_t=h_1^{w_1}(t,X_t^{\alpha})$ and $L_t=h_2^{w_2}(t,X_t^{\alpha})$ by using a family of parameterized functions $(h_1^{w_1},h_2^{w_2})$ satisfying Assumption~\ref{ass_w}. Then, we define the following unpenalized dual loss given by
	\begin{align}\label{eq:dual-loss-unpen}
		\mathcal L_1(w;\alpha):=\E\left[\Lambda^w_Tg(X^\alpha_T)+\int_0^T\Lambda^w_tf^\dagger(t,X^\alpha_t,\alpha_t,h_1^{w_1}(t,X^\alpha_t),h_2^{w_2}(t,X^\alpha_t))\d t\right].
	\end{align}
	This is just the loss representation \eqref{eq:dual-loss} with $\lambda=0$ (so that $f^\dagger_0=f^\dagger$). Its gradient is computed as in \eqref{eq:gradL1}, with $f^\dagger$ and the Fenchel maximizer $(y^*,z^*)$ of \eqref{eq:yz_minimizer} replacing $f^\dagger_\lambda$ and $(y^*_\lambda,z^*_\lambda)$. In particular, $\na_wf^\dagger$ is given by \eqref{eq:gradient-Moreau} with $\na_\mu f^\dagger=-y^*$ and $\na_\nu f^\dagger=-z^*$. Minimizing $\mathcal L_1(w;\alpha)$ by the gradient descent with learning rates $\kappa_{w_1}>0$ and $\kappa_{w_2}>0$ yields that
	\begin{align*}
		\widehat{\E[Y_0^\alpha]}:=\mathcal L_1^{N,N_T}(\hat w;\alpha),\quad \hat K^*_t:=h_1^{\hat w_1}(t,X_t^\alpha),\quad \hat L^*_t:=h_2^{\hat w_2}(t,X_t^\alpha),
	\end{align*}
	where $\hat w\in\R^q$ is the parameter at which the minimization terminates, $\mathcal L_1^{N,N_T}$ is the Monte Carlo version of \eqref{eq:dual-loss-unpen} (the counterpart of \eqref{eq:dual-loss-disc} with $f^\dagger$ in place of $f^\dagger_\lambda$), and $\Lambda^{\hat w}$ is the associated deflator.
	
	The quadratic penalty of Section~\ref{sec:inner1} is not needed here. Its role was to ensure the uniform smoothness of the dual objective required by the convergence analysis of the first inner loop, whereas here the dual minimization serves only as a numerical device producing the estimates for $\widehat{\E[Y_0^\alpha]}$. Consequently,  the penalty parameter $\lambda$ disappears, and the pair of processes $(K,L)=(K_t,L_t)_{t\in[0,T]}$ is kept in $\Pi_M$ solely through the parameterization.
	
	\paragraph{The second inner loop with dual estimates.} Inspecting \eqref{eq:gradientL2}, the sample values $Y_{0,i}^{\alpha^\psi}$ and $Y_{0,i}^{\alpha^\psi+\epsilon\na_{\theta_l}h^\theta}$ enter only through their sample averages, this is because that
	\begin{align*}
		\frac1N\sum_{i=1}^N\frac{Y_{0,i}^{\alpha^\psi+\epsilon\na_{\theta_l}h^\theta}-Y_{0,i}^{\alpha^\psi}}{\epsilon}=\frac{\bar Y^{\alpha^\psi+\epsilon\na_{\theta_l}h^\theta}-\bar Y^{\alpha^\psi}}{\epsilon},\quad \bar Y^{\alpha^\psi}:=\frac1N\sum_{i=1}^NY_{0,i}^{\alpha^\psi}.
	\end{align*}
	Therefore, when $Y_0^\alpha$ is not observable, we replace these two sample averages by the dual estimates $\widehat{\E[Y_0^{\alpha^\psi}]}$ and $\widehat{\E[Y_0^{\alpha^{\psi,\epsilon}_l}]}$, the latter being computed for each perturbed policy $\alpha^{\psi,\epsilon}_l:=\alpha^\psi+\epsilon\na_{\theta_l}h^\theta(\cdot,X_\cdot^{\alpha^\psi})$ for $l=1,\dots,n$, and we keep the remaining terms of \eqref{eq:gradientL2} unchanged, with $\Lambda^{w^*(\psi)}$ replaced by the deflator $\Lambda^{\hat w(\psi)}$ returned by the dual minimization for the current policy $\alpha^\psi$. This gives the following Monte Carlo gradient given by, for $l=1,\ldots,n$,
	\begin{align}\label{eq:gradientL2-unobs}
		&\widehat{\pa_{\theta_l}\Lc_2}^{N,N_T}(\theta;\psi)\nonumber\\
		&\qquad=\frac1N\sum_{i=1}^N\sum_{j=0}^{N_T-1}\Lambda^{\hat w(\psi)}_{t_j,i}\pa_{\theta_l}h^\theta(t_j,X^{\alpha^\psi}_{t_j,i})^\top h^\theta(t_j,X^{\alpha^\psi}_{t_j,i})\Delta t_j-\frac{\widehat{\E[Y_0^{\alpha^{\psi,\epsilon}_l}]}-\widehat{\E[Y_0^{\alpha^\psi}]}}{\epsilon}.
	\end{align}
	Then, the parameter $\theta$ is updated via the gradient \eqref{eq:gradientL2-unobs}. The policy update of $\psi$ is unchanged, i.e., the gradient \eqref{eq:pg-disc} with $h^{\theta^*(\psi)}$ and $\Lambda^{\hat w(\psi)}$.

	\paragraph{The three-loop algorithm.} The resulting procedure consists of three nested loops. The outer loop updates the policy parameter $\psi\in\R^p$, while the middle loop updates the parameter $\theta\in\R^n$ of parameterized function $h^\theta(t,x)$ according to \eqref{eq:gradientL2-unobs}. The innermost loop uses the dual representation \eqref{eq:dual} to estimate the expected initial utility under both the current policy and its perturbed counterparts, along with the corresponding optimal dual pairs $(K^*,L^*)=(K_t^*,L_t^*)_{t\in[0,T]}$ under the current policy. The optimal dual pair is then used to construct the deflators serving as weights in the middle loop. The complete procedure is summarized in Algorithm~\ref{alg:unobs}. We do not establish a convergence result for this algorithm. Indeed, the convergence analysis in Section~\ref{sec:convergence} concerns the algorithm with an observable initial utility $Y_0^{\alpha^\psi}$, for which the first inner loop is based on the penalized dual loss \eqref{eq:dual-loss}. The analysis does not directly carry over to the dual-based estimates $\widehat{\E[Y_0^\alpha]}$ used in \eqref{eq:gradientL2-unobs}.
	
	\begin{algorithm}[htbp]
		\begin{algorithmic}[1]
			\Require initial parameters $w=(w_1,w_2),\theta,\psi$; learning rates $\kappa_{w_1},\kappa_{w_2},\kappa_\theta,\kappa_\psi$;
			perturbation steps $\epsilon,\delta$; iteration numbers $N_{iter},N_{inner},N_{\rm dual}$; number of trajectories $N$; time grid $N_T$.
			\For{$\ell=1$ \textbf{to} $N_{iter}$}
			\State \textbf{(1) Data collection:} using the current policy $\alpha^{\psi}$, sample $N$ trajectories
			\begin{align*}
				\mathcal D^{(\ell)}=\Big\{\big(X^{\alpha^{\psi}}_{t_j,i},\alpha^{\psi}_{t_j,i},g(X^{\alpha^{\psi}}_{T,i}),\Delta W_{t_j,i}\big);~i=1,\dots,N,~j=0,\dots,N_T\Big\}.
			\end{align*}
			\State \textbf{(2) Third loop (dual estimation of the initial utility):} for $\alpha=\alpha^{\psi}$ run
			\For{$m=1$ \textbf{to} $N_{\rm dual}$}
			\parState{build $\{\Lambda^{w}_{t_j,i}\}$ by \eqref{eq:lambda-disc} along the trajectories of $\alpha$, and compute $f^\dagger(t_j)$ and its gradient from \eqref{eq:yz_minimizer} and \eqref{eq:munu_characterization};}
			\parState{compute $\widehat{\na_w\mathcal L_1}^{N,N_T}(w;\alpha)$ as in \eqref{eq:grad-L1-disc} with $f^\dagger$ and the Fenchel maximizer $(y^*,z^*)$ in place of $f^\dagger_\lambda$ and $(y^*_\lambda,z^*_\lambda)$;}
			\State update $\displaystyle w\leftarrow w-\kappa_{w}\widehat{\na_w\mathcal L_1}^{N,N_T}(w;\alpha)$.
			\EndFor
			\parState{third loop terminates with $\hat w(\psi)$; set
				$\widehat{\E[Y_0^{\alpha^{\psi}}]}:=\mathcal L_1^{N,N_T}(\hat w(\psi);\alpha^\psi)$,
				$\hat K^*_t:=h_1^{\hat w_1(\psi)}(t,X^{\alpha^\psi}_t)$,
				$\hat L^*_t:=h_2^{\hat w_2(\psi)}(t,X^{\alpha^\psi}_t)$.}
			\State \textbf{(3) Second loop (learning $\Phi^\psi$ under the $\Lambda$-weight):}
			\For{$k=1$ \textbf{to} $N_{inner}$}
			\parState{for each $l=1,\dots,n$, run the third loop on the perturbed policy $\alpha^{\psi,\epsilon}_l:=\alpha^\psi+\epsilon\,\na_{\theta_l}h^\theta(\cdot,X_\cdot^{\alpha^\psi})$ and return $\widehat{\E[Y_0^{\alpha^{\psi,\epsilon}_l}]}$ together with the corresponding dual pair;}
			\State compute $\widehat{\na_\theta\mathcal L_2}^{N,N_T}$ by \eqref{eq:gradientL2-unobs} with $\Lambda^{\hat w(\psi)}$ from Step (2);
			\State update $\displaystyle \theta\leftarrow\theta-\kappa_\theta\widehat{\na_\theta\mathcal L_2}^{N,N_T}$.
			\EndFor
			\State second loop terminates with $\theta^*(\psi)$.
			\State \textbf{(4) Policy update (SMP policy gradient):}
			\State compute the finite difference state sensitivity $\{\Delta^{\psi,\delta}_{t_j,i}\}$ with perturbation step $\delta$;
			\State compute $\widehat{\na_\psi\mathcal J}^{N,N_T}$ by \eqref{eq:pg-disc}, with $h^{\theta^*(\psi)}$ and $\Lambda^{\hat w(\psi)}$;
			\State update $\displaystyle \psi\leftarrow\psi+\kappa_\psi\widehat{\na_\psi\mathcal J}^{N,N_T}$.
			\EndFor
			\parState{\textbf{Output:} learned parameters $\theta,\psi$, and along the final trajectories the dual pair $(\hat K^*,\hat L^*)$ and the deflator $\Lambda^{\hat w(\psi)}$.}
		\end{algorithmic}
		\caption{Dual-based three-loop algorithm for recursive utility when $Y_0^{\alpha}$ is unobservable}
		\label{alg:unobs}
	\end{algorithm}
	
	\section{Convergence Analysis}\label{sec:convergence}
	
	In this section we analyze the convergence of the three loops of Algorithm~\ref{alg:complete}. For the inner loops the policy parameter $\psi\in\R^p$ is fixed, and $\lambda>0$ is the penalty parameter of \eqref{eq:f-dagger-lambda}. We begin with inner loop 1, $\ie$ the dual descent \eqref{eq:w_update} for fixed $\psi$ and $\lambda$.
	
	The parameter is split as $w=(w_1,w_2)\in\R^{q_1}\times\R^{q_2}$, where $w_1$ parameterizes the drift $h_1^{w_1}$ and $w_2$ parameterizes the volatility $h_2^{w_2}$ of the deflator \eqref{eq:Lambda-w}. \eqref{eq:w_update} updates the two blocks with the separate learning rates $\kappa^{(k)}_{w_1}$ and $\kappa^{(k)}_{w_2}$. We write the iteration in matrix form as follows:
	\begin{align}\label{eq:inner1-matrix}
		w^{(k+1)}=w^{(k)}-\kappa^{(k)}_w\,\na_w\Lc_1^\lambda(w^{(k)};\psi),\quad \kappa^{(k)}_w:=\begin{pmatrix}\kappa^{(k)}_{w_1}I_{q_1} & 0\\ 0 & \kappa^{(k)}_{w_2}I_{q_2}\end{pmatrix}.
	\end{align}

	\begin{prop}[Convergence of Inner Loop 1]\label{prop:inner1}
		Let Assumptions~\ref{ass1} and \ref{ass_w} hold. Fix $\psi\in\R^p$ and $\lambda>0$. Let $(w^{(k)})_{k\geq0}$ be the sequence generated by the inner loop of Algorithm~\ref{alg:complete}, i.e., the iteration \eqref{eq:inner1-matrix} with the gradient $\na_w\Lc_1^\lambda(w^{(k)};\psi)$ implemented by its Monte-Carlo and time-discretized estimator $\widehat{\na_w\Lc_1}^{\lambda,N_k,N_{T}}(w^{(k)};\psi)$ (see \eqref{eq:grad-L1-disc}) from an arbitrary $w^{(0)}\in\R^q$. We impose the conditions on learning rates $(\kappa_{w_1}^{(k)},\kappa_{w_2}^{(k)})_{k\geq1}$ and the Monte Carlo discretization error $e^{\lambda,N_k,N_T}(w^{(k)};\psi)$ (here $N,N_T$ may depend  on $k$ but we omit it for notational simplicity):
		\begin{align}\label{eq:conv-learning}
			\kappa^{(k)}_{w_i}\downarrow0,\quad \sum_{k\geq0}\kappa^{(k)}_{w_i}=\infty\ (i=1,2),\quad
			\sum_{k\geq0}(\kappa^{(k)}_{w_1}+\kappa^{(k)}_{w_2})\left|e^{\lambda,N_k,N_{T}}(w^{(k)};\psi)\right|^2<\infty.
		\end{align}
		Then, $\Lc_1^\lambda(w^{(k)};\psi)$ converges and $\na_w\Lc_1^\lambda(w^{(k)};\psi)\to0$ as $k\to\infty$. Furthermore, for any $w\in\R^q$,
		\begin{align}\label{eq:learn-error}
			&\E\left[\int_0^T\Lambda^w_t\left|(K^w_t,L^w_t)-(K^*_t,L^*_t)\right|^2\d t\right]\leq 2M\left(\Lc_1^\lambda(w;\psi)-\inf_{w'\in\R^q}\Lc_1^\lambda(w';\psi)\right)\\
			&\qquad\qquad+2M d^{\rm rep}_\lambda(\psi)+M\lambda\left\{2\E\left[\int_0^T\Lambda^w_t|(Y_t^{\alpha^\psi},Z_t^{\alpha^\psi})|^2\d t\right]+8T\right\}.\nonumber
		\end{align}
		Here, $(K^*,L^*)=(K_t^*,L_t^*)_{t\in[0,T]}$ is the optimal dual pair introduced in \eqref{eq:optimal-dual}, and the representation gap is defined by
		\begin{align}\label{eq:rep-gap}
			d^{\rm rep}_\lambda(\psi)
			:=\Big(\inf_{w'\in\R^q}\Lc_1^\lambda(w';\psi)
			-\E\big[Y_0^{\alpha^\psi}\big]\Big)^+.
		\end{align}
		Moreover, the quadratic penalty introduces at most an $O(\lambda)$ bias in the dual value, in the sense that
		\begin{align}\label{eq:bias}
			0&\leq{\cal J}(\psi)-\inf_{(K,L)\in\Pi_M}\E\left[\Lambda^{K,L}_T g(X_T^{\alpha^\psi})
			+\int_0^T\Lambda_t^{K,L} f_\lambda^\dagger(t,X_t^{\alpha^\psi},\alpha_t^\psi,K_t,L_t)\d t\right]\nonumber\\
			&\leq\lambda\left\{\E\left[\int_0^T\Lambda^{\alpha^\psi}_t|(Y_t^{\alpha^\psi},Z_t^{\alpha^\psi})|^2\d t\right]+4T\right\}.
		\end{align}
		Consequently, the representation gap in \eqref{eq:rep-gap} vanishes whenever the optimal dual pair in the above infimum is representable by the parameterized mappings $(h^{w_1},h^{w_2})$ for ${w\in\R^q}$.
		
	\end{prop}
	
	\begin{proof}%[Proof of Proposition~\ref{prop:inner1}]
		To ease the notation, we write $g^{(k)}:=\na_w\Lc_1^\lambda(w^{(k)};\psi)$ and $e^{(k)}:=e^{\lambda,N_k,N_{T}}(w^{(k)};\psi)$. Then, the iteration \eqref{eq:inner1-matrix} reads $w^{(k+1)}=w^{(k)}-\kappa^{(k)}_w(g^{(k)}+e^{(k)})$.  It follows from Lemma~\ref{lem:lip-grad} together with the Taylor's expansion that
		\begin{align*}
			\Lc_1^\lambda(w^{(k+1)};\psi)-\Lc_1^\lambda(w^{(k)};\psi)\leq-(g^{(k)})^{\top}\kappa^{(k)}_w(g^{(k)}+e^{(k)})+\frac{C_\lambda}{2}\left|\kappa^{(k)}_w(g^{(k)}+e^{(k)})\right|^2,
		\end{align*}
		where $C_{\lambda}>0$ is a constant which depends on $\lambda$ only. Note that $(g^{(k)})^{\top}\kappa_w^{(k)}(g^{(k)}+e^{(k)})\geq\frac12(g^{(k)})^{\top}\kappa_w^{(k)}g^{(k)}-\frac12(e^{(k)})^{\top}\kappa_w^{(k)}e^{(k)}$, $|\kappa_w^{(k)}(g^{(k)}+e^{(k)})|^2\leq2(g^{(k)})^{\top}(\kappa_w^{(k)})^2g^{(k)}+2(e^{(k)})^{\top}(\kappa_w^{(k)})^2e^{(k)}$ and, since $\kappa^{(k)}_{w_i}\to0$ by \eqref{eq:conv-learning}, $(\kappa_w^{(k)})^2\preceq\kappa_w^{(k)}/(4C_\lambda)$ for $k$ large enough. Then, we obtain, for $k$ large enough
		\begin{align}\label{eq:conv-descent}
			\Lc_1^\lambda(w^{(k+1)};\psi)\leq\Lc_1^\lambda(w^{(k)};\psi)-\frac14(g^{(k)})^{\top}\kappa_w^{(k)}g^{(k)}+\frac34(e^{(k)})^{\top}\kappa_w^{(k)}e^{(k)}.
		\end{align}
		By \eqref{eq:conv-learning}, we have $\sum_{k\geq0}(e^{(k)})^{\top}\kappa_w^{(k)}e^{(k)}<\infty$, so that $|\kappa_w^{(k)}e^{(k)}|\to0$. Hence, we can deduce by summing \eqref{eq:conv-descent} over $k$ and using $\Lc_1^\lambda(w;\psi)\geq\inf_{w\in\R^q}\Lc_1^\lambda(w;\psi)>-\infty$ that $\sum_{k\geq0}(g^{(k)})^{\top}\kappa_w^{(k)}g^{(k)}<\infty$. By the boundedness and Lipschitz continuity of $\na_w\Lc_1^\lambda(\cdot;\psi)$, the increments obey that
		\begin{align*}
			\left|\na_w\Lc_1^\lambda(w^{(k+1)};\psi)-\na_w\Lc_1^\lambda(w^{(k)};\psi)\right|\leq L_\lambda\left|\kappa_w^{(k)}(g^{(k)}+e^{(k)})\right|.
		\end{align*}
		Since $\sum_k(e^{(k)})^{\top}\kappa_w^{(k)}e^{(k)}<\infty$ by \eqref{eq:conv-learning}, the elementary argument in the proof of Proposition 4.1 in \cite{bohuangwang26} carries over with this $\kappa$-weighted increment bound and gives that $\Lc_1^\lambda(w^{(k)};\psi)$ converges and $\na_w\Lc_1^\lambda(w^{(k)};\psi)\to0$ when $k\to\infty$.  
		
		Now, we turn to verifying \eqref{eq:learn-error}. By applying Lemma~\ref{lem:Y0characterize} to $(K,L)=(K^w,L^w)$ and by using the definition \eqref{eq:dual-loss} of $\Lc_1^\lambda(w;\psi)$, one has
		\begin{align}\label{eq:dual-identity}
			\Lc_1^\lambda(w;\psi)-\E[Y_0^{\alpha^\psi}]&=\E\left[\int_0^T\Lambda^w_t\left(f^\dagger_\lambda(t)-f(t,X_t^{\alpha^\psi},\alpha_t^\psi,Y_t^{\alpha^\psi},Z_t^{\alpha^\psi})\right)\d t\right]\nonumber\\
			&\quad+\E\left[\int_0^T\Lambda^w_t\left(K^w_tY_t^{\alpha^\psi}+(L^w_t)^{\top}Z_t^{\alpha^\psi}\right)\d t\right].
		\end{align}
		Fix $(t,x,a,\mu,\nu)\in{\cal C}_M$ and $(y,z)\in\R\times\R^r$. Set $(\mu^*,\nu^*):=(\partial_y f,\nabla_z f)(t,x,a,y,z)$. Using the uniform bound on the Hessian matrix $\na_{(y,z)}^2f$ in Assumption~\ref{ass1}, we have
		\begin{align*}
			f(t,x,a,y',z')\geq f(t,x,a,y,z)+(\mu^*,\nu^*)^\top((y',z')-(y,z))
			-\frac M2\left|(y',z')-(y,z)\right|^2.    
		\end{align*}
		In terms of \eqref{eq:f-dagger-lambda}, it holds for any $(y',z')\in\mathbb R\times\mathbb R^r$ that
		\begin{align*}
			f^\dagger_\lambda(t,x,a,\mu,\nu)\geq f(t,x,a,y',z')-\mu y'-\nu^\top z'-\frac{\lambda}{2}(|y'|^2+|z'|^2).    
		\end{align*}
		Choosing $(y',z')=(y,z)+M^{-1}((\mu^*,\nu^*)-(\mu,\nu))$
		and combining the above inequalities, we obtain
		\begin{align}\label{eq:f-descent}
			f^\dagger_\lambda(t,x,a,\mu,\nu)-f(t,x,a,y,z)+\mu y+\nu^\top z&\geq\frac{1}{2M}|(\mu,\nu)-(\mu^*,\nu^*)|^2\nonumber\\
			&\quad-\frac{\lambda}{2}\left|(y,z)+M^{-1}((\mu^*,\nu^*)-(\mu,\nu))\right|^2.
		\end{align}
		In particular, since $|(\mu^*,\nu^*)|\leq M$ and $|(\mu,\nu)|\leq M$, we have $\left|(y,z)+M^{-1}((\mu^*,\nu^*)-(\mu,\nu))\right|^2
		\leq 2|(y,z)|^2+8$. Consequently, inserting it into \eqref{eq:f-descent}, we deduce that
		\begin{align*}
			|(\mu,\nu)-(\mu^*,\nu^*)|^2\leq 2M\left(f^\dagger_\lambda(t,x,a,\mu,\nu)
			-f(t,x,a,y,z)+\mu y+\nu^\top z\right)+2M\lambda(|(y,z)|^2+4).
		\end{align*}
		Plugging this estimate with $(\mu,\nu)=(K_t^w,L_t^w)$ and $(y,z)=(Y_t^{\alpha^\psi},Z_t^{\alpha^\psi})$ into \eqref{eq:dual-identity}, and using $\Lambda^w\geq0$, we conclude that
		\begin{align}\label{eq:learn-sharp}
			\E\left[\int_0^T\Lambda^w_t\left|(K^w_t,L^w_t)-(K^*_t,L^*_t)\right|^2\d t\right]
			&\leq 2M\left(\Lc_1^\lambda(w;\psi)-\E[Y_0^{\alpha^\psi}]\right)\nonumber\\
			&\quad+M\lambda\left\{2\E\left[\int_0^T\Lambda^w_t|(Y_t^{\alpha^\psi},Z_t^{\alpha^\psi})|^2\d t\right]+8T\right\}.
		\end{align}
		It remains to replace $\E[Y_0^{\alpha^\psi}]$ by the infimum in \eqref{eq:learn-sharp}. 
		%To do it, let us write
		%\begin{align}\label{eq:inf-step}
		%\Lc_1^\lambda(w;\psi)-\E[Y_0^{\alpha^\psi}]=\left(\Lc_1^\lambda(w;\psi)-\inf_{w'\in\R^q}\Lc_1^\lambda(w';\psi)\right)-\left(\E[Y_0^{\alpha^\psi}]-\inf_{w'\in\R^q}\Lc_1^\lambda(w';\psi)\right).
		%\end{align}
		We first have from \eqref{eq:learn-sharp} that
		\begin{align}\label{eq:inf-order}
			\Lc_1^\lambda(w;\psi)-\E[Y_0^{\alpha^\psi}]
			&=\left(\Lc_1^\lambda(w;\psi)-\inf_{w'\in\R^q}\Lc_1^\lambda(w';\psi)\right)
			-\left(\E[Y_0^{\alpha^\psi}]-\inf_{w'\in\R^q}\Lc_1^\lambda(w';\psi)\right)\nonumber\\
			&\leq\left(\Lc_1^\lambda(w;\psi)-\inf_{w'\in\R^q}\Lc_1^\lambda(w';\psi)\right)
			+\left(\inf_{w'\in\R^q}\Lc_1^\lambda(w';\psi)-\E[Y_0^{\alpha^\psi}]\right)^{+}.
		\end{align}
		Combining \eqref{eq:learn-sharp} and \eqref{eq:inf-order} proves \eqref{eq:learn-error}. It remains to verify \eqref{eq:bias}. Note that neither the identity \eqref{eq:dual-identity} nor the pointwise bound \eqref{eq:f-descent} uses the parametrization: the identity \eqref{eq:dual-identity} holds by using Lemma~\ref{lem:Y0characterize} for every pair $(K,L)\in\Pi_M$, and \eqref{eq:f-descent} is stated for arbitrary $(\mu,\nu)\in{\cal C}_M$ and $(y,z)\in\R\times\R^r$. Hence, for any $(K,L)\in\Pi_M$, it holds that
		\begin{align}\label{eq:bias-step}
			&0\leq\E\left[\int_0^T\Lambda^{K,L}_t\left|(K_t,L_t)-(K^*_t,L^*_t)\right|^2\d t\right]\nonumber\\
			&\leq2M\left\{\E\left[\Lambda^{K,L}_T g(X_T^{\alpha^\psi})
			+\int_0^T\Lambda_t^{K,L} f_\lambda^\dagger(t,X_t^{\alpha^\psi},\alpha_t^\psi,K_t,L_t)\d t\right]-{\cal J}(\psi)\right\}\nonumber\\
			&\quad+M\lambda\left\{2\E\left[\int_0^T\Lambda^{K,L}_t|(Y_t^{\alpha^\psi},Z_t^{\alpha^\psi})|^2\d t\right]+8T\right\}.
		\end{align}
		Taking the infimum over $\Pi_M$ on both sides of \eqref{eq:bias-step}, the upper bound in \eqref{eq:bias} then holds by the fact $(K^*,L^*)\in\Pi_M$ and the lower bound follows directly from $f_{\lambda}^\dagger\leq f^\dagger$. The proof is therefore complete.
	\end{proof}
	The error of the deflator itself, rather than of its slope, is the quantity that enters the analysis of inner loop 2 and of the outer loop.  The next Corollary quantifies the error of the deflators.
	
	\begin{corollary}\label{cor:deflator-error}
		Let Assumptions~\ref{ass1} and \ref{ass_w} hold. Fix $\psi\in\R^p$ and $\lambda>0$. Set $K^w_t:=h_1^{w_1}(t,X_t^{\alpha^\psi})$ and $L^w_t:=h_2^{w_2}(t,X_t^{\alpha^\psi})$ for $t\in[0,T]$. Then, for any $w\in\R^q$ and $q_0\geq1$,
		\begin{align}\label{eq:deflator-error}
			\E\left[\sup_{t\in[0,T]}\left|\Lambda^w_t-\Lambda_t^{\alpha^\psi}\right|^{q_0}\right]
			\leq C_{q_0}(T,M)\left\{\E\left[\int_0^T\Lambda^w_t\left|(K^w_t,L^w_t)-(K^*_t,L^*_t)\right|^2\d t\right]\right\}^{1/2},
		\end{align}
		where, the process $(K^*,L^*)=(K_t^*,L_t^*)_{t\in[0,T]}$ is the optimal dual pair of \eqref{eq:optimal-dual} and the constant $C_{q_0}(T,M)>0$ depends only on $(q_0,T,M)$. In particular, when $f$ is independent of $z$, i.e.,  $h_2^{w_2}\equiv0$, the estimate improves to
		\begin{align}\label{eq:deflator-error-EZ}
			\E\left[\sup_{t\in[0,T]}\left|\Lambda^w_t-\Lambda^{\alpha^\psi}_t\right|^{q_0}\right]\leq
			C_{q_0}(T,M)\,\E\left[\int_0^T\Lambda^w_t\left|(K^w_t,L^w_t)-(K^*_t,L^*_t)\right|^2\d t\right],
		\end{align}
		for $q_0\geq 2$ and some constant $C_{q_0}(T,M)>0$ which depends only on $(q_0,T,M)$.
	\end{corollary}
	
	\begin{proof}
		For any $q_0\geq1$ and $t\in[0,T]$, we can derive by using standard moment estimates that
		\begin{align}\label{eq:lambda-moment}
			\sup_{t\in[0,T]}\E\left[(\Lambda^w_t)^{q_0}\right]\leq e^{q_0 MT+\frac{q_0(q_0-1)}{2}M^2T}.
		\end{align}
		To ease the notation, we set $D_t:=\Lambda^w_t-\Lambda^{\alpha^\psi}_t$, $\delta^K_t:=K^w_t-K^*_t$ and $\delta^L_t:=L^w_t-L^*_t$ for $t\in[0,T]$. Note that both $\Lambda^w=(\Lambda_t^w)_{t\in[0,T]}$ and $\Lambda^{\alpha^\psi}=(\Lambda_t^{\alpha^\psi})_{t\in[0,T]}$ are stochastic exponentials with respective coefficients $(K^w,L^w)=(K^w_t,L^w_t)_{t\in[0,T]}$ and $(K^*,L^*)=(K^*_t,L^*_t)_{t\in[0,T]}$. Then, we have
		\begin{align*}%\label{eq:DSDE}
			\d D_t=(K^w_tD_t+\Lambda^w_t\delta^K_t)\d t+(L^w_tD_t+\Lambda^w_t\delta^L_t)^{\top}\d W_t,\quad D_0=0.
		\end{align*}
		By It\^o's formula to $|D_t|^{q_0}$, Cauchy-Schwarz inequality and Gronwall's inequality, there exists a constant $C=C_{q_0}(T,M)>0$ depending on $(q_0,T,M)$ only such that 
		\begin{align}\label{eq:D-estimate}
			\E\left[\sup_{t\in[0,T]}\left|D_t\right|^{q_0}\right]\leq C\E\left[\int_0^T(\Lambda^w_t)^{q_0}|(K^w_t,L^w_t)-(K^*_t,L^*_t)|^{q_0}\d t\right].
		\end{align}
		Since both $(K^w,L^w)=(K^w_t,L^w_t)_{t\in[0,T]}$ and $(K^*,L^*)=(K^*_t,L^*_t)_{t\in[0,T]}$ take values in $B_M^{1+r}$, we have $|(\delta_t^K,\delta_t^L)|\leq2M$ for all $t\in[0,T]$. The Cauchy-Schwarz inequality together with \eqref{eq:lambda-moment} gives that
		\begin{align*}
			\E\left[\int_0^T(\Lambda^w_t)^{q_0}|\delta_t|^{q_0}\d t\right]&\leq\left\{\E\left[\int_0^T\Lambda^w_t|\delta_t|^2\d t\right]\right\}^{1/2}\left\{(2M)^{2q_0-2}\E\left[\int_0^T(\Lambda^w_t)^{2q_0-1}\d t\right]\right\}^{1/2}\\
			&\leq C\left\{\E\left[\int_0^T\Lambda^w_t|\delta_t|^2\d t\right]\right\}^{1/2},
		\end{align*}
		which verifies \eqref{eq:deflator-error}. In particular, when $h_2^{w_2}\equiv0$, we have $\Lambda^w_t=\exp(\int_0^th_1^{w_1}(s,X_s^{\alpha^{\psi}})\d s)\leq e^{MT}$, and hence $(\Lambda^w_t)^{q_0}\leq e^{(q_0-1)MT}\Lambda^w_t$. \eqref{eq:D-estimate} then yields that
		\begin{align*}
			\E\left[\sup_{t\in[0,T]}\left|D_t\right|^{q_0}\right]\leq C_{q_0}(T,M)\E\left[\int_0^T\Lambda^w_t\,\big|(K^w_t,L^w_t)-(K^*_t,L^*_t)\big|^{q_0}\d t\right].
		\end{align*}
		For $q_0\geq2$, $|\delta_t|\leq2M$ gives $|\delta_t|^{q_0}\leq(2M)^{q_0-2}|\delta_t|^2$, and therefore \eqref{eq:deflator-error-EZ} holds.
	\end{proof}
	
	We turn to the convergence of inner loop 2 and analyze the learning error for the normalized Hamiltonian gradient $\Phi^\psi$. For fixed $\psi\in\R^p$, suppose that the first inner loop terminates with $w^*(\psi)$ and we define the function $V(\cdot;\psi):\R^{n}\to\R$ by
	\begin{align}\label{eq:V-def}
		V(\theta;\psi):=\Lc_2(\theta;\psi)+\underbrace{\frac12\E\left[\int_0^T(\Lambda^{w^*(\psi)}_t-\Lambda^{\alpha^\psi}_t)|h^\theta(t,X_t^{\alpha^\psi})|^2\d t\right]}_{=:\widetilde\Lc_2(\theta;\psi)},\quad \forall\theta\in\R^n.
	\end{align}
	
Then, we have	
\begin{prop}[Inner Loop 2 and Error of Learning $\Phi^\psi$]\label{prop:inner2}
Let Assumptions~\ref{ass1}, \ref{ass_w} and \ref{ass_t} hold. Fix $\psi\in\R^p$. Let $(\theta^{(k)})_{k\geq0}$ be generated by the iteration \eqref{eq:theta_update} with $\na_\theta\Lc_2(\theta;\psi)$ implemented by $\widehat{\na_{\theta}\Lc_2}^{N,N_T}(\theta;\psi)$. Assume that the learning rates and Monte Carlo error satisfy
\begin{align}\label{eq:conv-learning-theta}
&\lim_{k\to\infty}\kappa_\theta^{(k)}=0,\quad \sum_{k\geq0}\kappa^{(k)}_\theta=\infty,\quad
\sum_{k\geq0}\kappa^{(k)}_\theta\left(\epsilon_k^2+\left|e_{\rm MC}^{N,N_T}(\theta^{(k)};\psi)\right|^2\right)<\infty.
\end{align}
Then, $V(\theta^{(k)};\psi)$ converges and $\na_\theta V(\theta^{(k)};\psi)\to0$ as $k\to\infty$. Furthermore, for any $k\geq0$, the weighted error satisfies that
\begin{align}\label{eq:phi-error}
&\E\left[\int_0^T\Lambda_t^{\alpha^\psi}\left|\Phi^\psi(t,X_t^{\alpha^\psi})-h^{\theta^{(k)}}(t,X_t^{\alpha^\psi})\right|^2\d t\right]\leq2\inf_{\theta\in\R^n}\Lc_2(\theta;\psi)+2\Delta(\psi)+\frac72\sum_{j\geq k}\kappa^{(j)}_\theta\left|\na_\theta V(\theta^{(j)};\psi)\right|^2\nonumber\\
&\qquad\qquad+4\sum_{j\geq k}\kappa^{(j)}_\theta|\tilde e^{(j)}|^2+C\left\{\E\left[\sup_{t\in[0,T]}\left|\Lambda^{w^*(\psi)}_t-\Lambda^{\alpha^\psi}_t\right|^{\frac{p_0}{p_0-4}}\right]\right\}^{\frac{p_0-4}{p_0}}.
\end{align}
Here, $C=C(T,M)>0$ is a constant which depends on $(T,M)$ only,  $\tilde e^{(j)}:=e_{\rm MC}^{N,N_T}(\theta^{(j)};\psi)-e_{\rm var}(\theta^{(j)};\psi)$ (recall \eqref{eq:diff-error-pg} and \eqref{eq:MC-error-pg})  and $\Delta(\psi):=\lim_{j\to\infty}V(\theta^{(j)};\psi)-\inf_{\theta\in\R^n} V(\theta;\psi)\geq0$.
\end{prop}
	
\begin{proof}
It follows from Assumption~\ref{ass_t} that $\Lc_2(\cdot;\psi)$ is twice continuously differentiable and it holds that
		\begin{align}\label{eq:L2-hessian}
			\nabla^2_\theta\Lc_2(\theta;\psi)&=\E\left[\int_0^T\Lambda_t^{\alpha^\psi}\na_\theta h^\theta(t,X_t^{\alpha^\psi})\big(\na_\theta h^\theta(t,X_t^{\alpha^\psi})\big)^{\top}\d t\right]\nonumber\\
			&\quad+\E\left[\int_0^T\Lambda_t^{\alpha^\psi}\sum_{i=1}^{l}\big(h_i^\theta(t,X_t^{\alpha^\psi})-\Phi_i^\psi(t,X_t^{\alpha^\psi})\big)\,\na^2_\theta h_i^\theta(t,X_t^{\alpha^\psi})\d t\right].
		\end{align}
		 Let $C=C(T,M)>0$ be a generic constant which depends on $(T,M)$ only, which may be different from line to line. Then, Assumption~\ref{ass_t} together with H\"{o}lder's inequality yields that
		\begin{align}\label{eq:L-const}
			\left|\na^2_\theta\Lc_2(\theta;\psi)\right|&\leq C\left\{\int_0^T(1+M_1(t))^2\E\left[\Lambda_t^{\alpha^\psi}(1+|X_t^{\alpha^\psi}|^4)\right]\d t\right\}\nonumber\\
			&\leq C\left\{\int_0^T(1+M_1(t))^2\left\{\E\left[\left|\Lambda_t^{\alpha^{\psi}}\right|^{\frac{p_0}{p_0-4}}\right]\right\}^{\frac{p_0-4}{p_0}}\left\{\E\left[\left|X_t^{\alpha^\psi}\right|^{p_0}\right]\right\}^{\frac{4}{p_0}}\d t\right\},
		\end{align}
		which is finite by using Lemma~\ref{lem:X_moment_4} and the moment bound \eqref{eq:lambda-moment}.  In light of \eqref{eq:lambda-error}, we have $\na_\theta\widetilde\Lc_2(\theta;\psi)=e_\Lambda(\theta;\psi)$, and hence
		\begin{align}\label{eq:V-gradient}
			\na_\theta V(\theta;\psi)=\na_\theta\Lc_2(\theta;\psi)+e_\Lambda(\theta;\psi).
		\end{align}
		Repeating the computation of \eqref{eq:L2-hessian}-\eqref{eq:L-const} for $\widetilde\Lc_2(\theta;\psi)$ gives that
		\begin{align*}
			\left|\na^2_\theta\widetilde\Lc_2(\theta;\psi)\right|&\leq C\left(\int_0^T(1+M_1(t))^2\d t\right)\left\{\E\left[\sup_{t\in[0,T]}\left|\Lambda^{w^*(\psi)}_t-\Lambda^{\alpha^\psi}_t\right|^{\frac{p_0}{p_0-4}}\right]\right\}^{\frac{p_0-4}{p_0}}\nonumber\\
			&\qquad\times\left\{\E\left[\sup_{t\in[0,T]}\left|X_t^{\alpha^\psi}\right|^{p_0}\right]\right\}^{4/p_0}\leq C,
		\end{align*}
		where the moment of order $q_0:=\frac{p_0}{p_0-4}\geq1$ of the difference $\Lambda_t^w-\Lambda_t^{\alpha^\psi}$ is finite by using \eqref{eq:deflator-error}. Hence, $|\na_{\theta}^2 V(\cdot;\psi)|\leq L_V$ for some constant $L_V>0$ depending on $(T,M)$ only, and the same argument can be applied to $\na_\theta V(\cdot;\psi)$. In light of \eqref{eq:V-gradient}, the recursion \eqref{eq:theta_update} reads $\theta^{(k+1)}=\theta^{(k)}-\kappa^{(k)}_\theta(\na_\theta V(\theta^{(k)};\psi)+\tilde e^{(k)})$. We first have from \eqref{eq:variation-error} and \eqref{eq:remainder-bound} that $|e_{\rm var}(\theta^{(k)};\psi)|\leq C\epsilon_k$. Thus, it holds from \eqref{eq:conv-learning-theta} that
		\begin{align}\label{eq:error-boound-pg}
			\sum_{k\geq0}\kappa^{(k)}_\theta|\tilde e^{(k)}|^2\leq C\sum_{k\geq0}\kappa^{(k)}_\theta\epsilon_k^2+\sum_{k\geq0}\kappa^{(k)}_\theta\left|e_{\rm MC}^{N,N_T}(\theta^{(k)};\psi)\right|^2<\infty.
		\end{align}
		Since $\theta\to\na_\theta V(\cdot;\psi)$ is Lipschitz with Lipschitz coefficient $L_V$, the Taylor expansion and the Cauchy-Schwarz inequalities %$\langle\na_\theta V,\tilde e^{(k)}\rangle\leq\frac12|\na_\theta V|^2+\frac12|\tilde e^{(k)}|^2$ and $|\na_\theta V+\tilde e^{(k)}|^2\leq2|\na_\theta V|^2+2|\tilde e^{(k)}|^2$ 
		yield that, for $k$ large enough,
		\begin{align}\label{eq:V-descent}
			&V(\theta^{(k+1)};\psi)-V(\theta^{(k)};\psi)\leq\langle\na_\theta V(\theta^{(k)};\psi),\theta^{{(k+1)}}-\theta^{(k)}\rangle+\frac{L_V}{2}|\theta^{(k+1)}-\theta^{(k)}|^2\nonumber\\
			&\qquad\qquad=-\kappa^{(k)}_\theta\langle\na_\theta V(\theta^{(k)};\psi),\na_\theta V(\theta^{(k)};\psi)+\tilde e^{(k)}\rangle+\frac{L_V}{2}(\kappa^{(k)}_\theta)^2|\na_\theta V(\theta^{(k)};\psi)+\tilde e^{(k)}|^2\nonumber\\
			&\qquad\qquad\leq-\frac{\kappa^{(k)}_\theta}{4}|\na_\theta V(\theta^{(k)};\psi)|^2+\frac{3\kappa^{(k)}_\theta}{4}|\tilde e^{(k)}|^2,
		\end{align}
		where the last inequality uses $\kappa^{(k)}_\theta\leq(4L_V)^{-1}$, which holds for $k$ large enough since $\kappa^{(k)}_\theta\to0$ in \eqref{eq:conv-learning-theta} as $k\to\infty$. This implies that
		\begin{align*}
			V(\theta;\psi)&=\frac12\E\left[\int_0^T\Lambda^{w^*(\psi)}_t\left|h^\theta(t,X_t^{\alpha^\psi})-\frac{\Lambda^{\alpha^\psi}_t}{\Lambda^{w^*(\psi)}_t}\Phi^\psi(t,X_t^{\alpha^\psi})\right|^2\d t\right]\nonumber\\
			&\quad+\frac12\E\left[\int_0^T\Lambda^{\alpha^\psi}_t\left|\Phi^\psi(t,X_t^{\alpha^\psi})\right|^2\d t\right]-\frac12\E\left[\int_0^T\frac{(\Lambda^{\alpha^\psi}_t)^2}{\Lambda^{w^*(\psi)}_t}\left|\Phi^\psi(t,X_t^{\alpha^\psi})\right|^2\d t\right].
		\end{align*}
		Note that $(\Lambda_t^{\alpha^\psi}/\Lambda_t^{w^*(\psi)})_{t\in[0,T]}$ is a stochastic exponential with bounded coefficients. Then, $\theta\to V(\theta;\psi)$ is bounded below. By summing \eqref{eq:V-descent} over $k\geq0$, and using \eqref{eq:error-boound-pg}, we conclude that
		\begin{align}\label{eq:sum-grad-V}
			\sum_{k\geq0}\kappa^{(k)}_\theta\left|\na_\theta V(\theta^{(k)};\psi)\right|^2<\infty .
		\end{align}
		On the other hand, it follows from \eqref{eq:error-boound-pg} and \eqref{eq:V-descent} that $k\to V(\theta^{(k)};\psi)+\frac34\sum_{j\geq k}\kappa^{(j)}_\theta|\tilde e^{(j)}|^2$ is non-increasing and bounded below. Consequently,  $V(\theta^{(k)};\psi)$ converges as $k\to\infty$. By the Lipschitz continuity of $\theta\to\na_\theta V(\theta;\psi)$, we deduce that
		\begin{align*}
			\left|\na_\theta V(\theta^{(k+1)};\psi)-\na_\theta V(\theta^{(k)};\psi)\right|\leq L_V\left|\theta^{(k+1)}-\theta^{(k)}\right|\leq L_V\kappa^{(k)}_\theta\left(\left|\na_\theta V(\theta^{(k)};\psi)\right|+\left|\tilde e^{(k)}\right|\right).
		\end{align*}
		Since $\sum_{k\geq0}\kappa^{(k)}_\theta|\tilde e^{(k)}|^2<\infty$ by using \eqref{eq:error-boound-pg} and $\kappa^{(k)}_\theta\to0$ as $k\to\infty$, the elementary argument of Lemma A.1 in Bo et al.~\cite{bohuangwang26} applies with this $\kappa$-weighted bound and gives $\na_\theta V(\theta^{(k)};\psi)\to0$ as $k\to\infty$. 
		
		It remains to prove \eqref{eq:phi-error}. Expanding $\theta\to V(\theta;\psi)$ at $\theta^{(k+1)}$ instead of $\theta^{(k)}$, and using again the uniform boundedness of $\theta\to \na_\theta^2 V(\cdot;\psi)$, we obtain
		\begin{align*}
			& V(\theta^{(k+1)};\psi)-V(\theta^{(k)};\psi)\geq\langle\na_\theta V(\theta^{(k+1)};\psi),\theta^{(k+1)}-\theta^{(k)}\rangle-\frac{L_V}{2}|\theta^{(k+1)}-\theta^{(k)}|^2\\
			&\qquad\qquad=-\kappa^{(k)}_\theta\langle\na_\theta V(\theta^{k+1};\psi),\na_\theta V(\theta^k;\psi)+\tilde e^{(k)}\rangle-\frac{L_V}{2}(\kappa^{(k)}_\theta)^2\left|\na_\theta V(\theta^k;\psi)+\tilde e^{(k)}\right|^2 .
		\end{align*}
		Combining with \eqref{eq:V-descent}, we further have
		\begin{align*}
			\left|V(\theta^{(k)};\psi)-V(\theta^{(k+1)};\psi)\right|\leq\frac74\kappa^{(k)}_\theta\left|\na_\theta V(\theta^{(k)};\psi)\right|^2+2\kappa^{(k)}_\theta\left|\tilde e^{(k)}\right|^2 .
		\end{align*}
		Summing over $k,\ldots,K$, and letting $K\to\infty$ gives that
		\begin{align*}
			V(\theta^{(k)};\psi)\leq \lim_{j\to\infty}V(\theta^{(j)};\psi) +\frac74\sum_{j\geq k}\kappa^{(j)}_\theta\left|\na_\theta V(\theta^{(j)};\psi)\right|^2+2\sum_{j\geq k}\kappa^{(j)}_\theta\left|\tilde e^{(j)}\right|^2 .
		\end{align*}
		On the other hand, by \eqref{eq:V-def} and H\"older's inequality, one has
		\begin{align*}
			\sup_{\theta\in\R^n}\left|\widetilde\Lc_2(\theta;\psi)\right|\leq C\left\{\E\left[\sup_{t\in[0,T]}\left|\Lambda^{w^*(\psi)}_t-\Lambda^{\alpha^\psi}_t\right|^{\frac{p_0}{p_0-4}}\right]\right\}^{\frac{p_0-4}{p_0}}.
		\end{align*}
		Note that $\Lc_2(\theta^{(k)};\psi)=V(\theta^{(k)};\psi)-\widetilde\Lc_2(\theta^{(k)};\psi)$ and $\lim_{j\to\infty}V(\theta^{(j)};\psi)=\inf_{\theta\in\R^n} V(\theta;\psi)+\Delta(\psi)$. Then, we have
		\begin{align*}	2\Lc_2(\theta^{(k)};\psi)&\leq2\inf_{\theta\in\R^n}\Lc_2(\theta;\psi)+2\Delta(\psi)+\frac72\sum_{j\geq k}\kappa^{(j)}_\theta\left|\na_\theta V(\theta^{(j)};\psi)\right|^2+4\sum_{j\geq k}\kappa^{(j)}_\theta\left|\tilde e^{(j)}\right|^2\nonumber\\
			&\quad+C\left\{\E\left[\sup_{t\in[0,T]}\left|\Lambda^{w^*(\psi)}_t-\Lambda^{\alpha^\psi}_t\right|^{\frac{p_0}{p_0-4}}\right]\right\}^{\frac{p_0-4}{p_0}}.
		\end{align*}
		This proves \eqref{eq:phi-error}, and hence the proof is complete.
	\end{proof}
	
\begin{remark}[The $(\Lambda,\Phi)$-Learning Error]\label{rem:product}
Let the inner loop 2 of Algorithm~\ref{alg:complete} terminate with $\theta^*(\psi)$, and we write $e^{\theta^*(\psi)}:=h^{\theta^*(\psi)}-\Phi^\psi$. Note that $\Lambda^{w^*(\psi)}_t h^{\theta^*(\psi)}(t,X_t^{\alpha^\psi})-\Lambda^{\alpha^\psi}_t\Phi^\psi(t,X_t^{\alpha^\psi})
=\Lambda^{\alpha^\psi}_t e^{\theta^*(\psi)}(t,X_t^{\alpha^\psi})
+(\Lambda^{w^*(\psi)}_t-\Lambda^{\alpha^\psi}_t)h^{\theta^*(\psi)}(t,X_t^{\alpha^\psi})$, a.s.. Then, by Cauchy--Schwarz inequality, \eqref{eq:G-bound-4} and H\"older's inequality, there exists a constant $C=C(T,M)>0$ such that
\begin{align}\label{eq:lambdaphi-error}
\left|E_{\Lambda,\Phi}(\psi)\right|^2
&\leq C\E\left[\int_0^T\Lambda^{\alpha^\psi}_t\left|h^{\theta^*(\psi)}(t,X_t^{\alpha^\psi})-\Phi^\psi(t,X_t^{\alpha^\psi})\right|^2\d t\right]\nonumber\\
&\quad+C\E\left[\int_0^T\left|\Lambda^{w^*(\psi)}_t-\Lambda^{\alpha^\psi}_t\right|^2\left|h^{\theta^*(\psi)}(t,X_t^{\alpha^\psi})\right|^2\d t\right].
\end{align}
The 1st summand in \eqref{eq:lambdaphi-error} is controlled by \eqref{eq:phi-error}; while the 2nd one is controlled by \eqref{eq:deflator-error} in Corollary~\ref{cor:deflator-error} with $q_0=\frac{p_0}{p_0-4}$ together with the moment bound given in Lemma~\ref{lem:X_moment_4}.
\end{remark}
	
	Now, we can state our main result in this section: the convergence and error analysis for Algorithm~\ref{alg:complete}.
	\begin{theorem}[Error Analysis of Outer Loop]\label{thm:outer}
		Let Assumptions~\ref{ass1}, \ref{ass_w} and \ref{ass_t} hold. Given an arbitrary initial policy parameter $\psi^{(0)}\in\R^p$, let $(\psi^{(n)})_{n\geq0}$ be generated by the iteration \eqref{eq:policy_update} with $\na_\psi\mathcal{J}(\psi)$ approximated by $\widehat{\na_\psi\mathcal{J}}^{N,N_T}(\psi)$. Assume that the learning rates $\kappa_\psi^{(n)}>0$, the Monte Carlo errors $E_{\rm MC}^{N,N_T}(\psi^{(n)})$, the finite-difference steps $\delta_n>0$, the optimization gaps and penalty parameters in the first inner loop and the objective values of the 2nd inner loop satisfy that
		\begin{align}\label{eq:outer-cond}
			\begin{cases}
				\displaystyle~\lim_{n\to\infty}\kappa^{(n)}_\psi=0,\quad \sum_{n\geq0}\kappa^{(n)}_\psi=\infty,\\[1em]	\displaystyle~\sum_{n\geq0}\kappa^{(n)}_\psi\Big[\Big(\Lc_1^{\lambda_n}(w^*(\psi^{(n)});\psi^{(n)})-\inf_{w\in\R^q}\Lc_1^{\lambda_n}(w;\psi^{(n)})\Big)^{\frac{p_0-4}{2p_0}}+\Lc_2(\theta^*(\psi^{(n)});\psi^{(n)})\\[1em]
				\displaystyle~~~~~~~~~~~~+\lambda_n^{\frac{p_0-4}{2p_0}}+\delta_n^2+|E_{\rm MC}^{N,N_T}(\psi^{(n)})|^2\Big]<\infty.
			\end{cases}
		\end{align}
		Suppose, in addition, that the representation gap vanishes $d^{\rm rep}_{\lambda_n}(\psi^{(n)})=0$ for $n\geq0$ (which can be ensured by a suitable parameterization of the deflator family $(h^{w_1},h^{w_2})_{w\in\R^q}$). Then, ${\cal J}(\psi^{(n)})$ converges to some limit ${\cal J}^*$ as $n\to\infty$ and $\lim_{n\to\infty}\na_\psi{\cal J}(\psi^{(n)})=0$. Furthermore, the following error estimate holds, for some constant $C=C(T,M)>0$ depending on $(T,M)$ only
		\begin{align}\label{eq:outer-error}
			\left|{\cal J}(\psi^{(n)})-{\cal J}^*\right|\leq&\frac74\sum_{j\geq n}\kappa^{(j)}_\psi\left|\na_\psi{\cal J}(\psi^{(j)})\right|^2+\sum_{j\geq n}\kappa^{(j)}_\psi\left(\Lc_1^{\lambda_j}(w^*(\psi^{(j)});\psi^{(j)})
			-\inf_{w\in\R^q}\Lc_1^{\lambda_j}(w;\psi^{(j)})\right)^{\frac{p_0-4}{2p_0}}\nonumber\\
			&+C\sum_{j\geq n}\kappa^{(j)}_\psi\left[\Lc_2(\theta^*(\psi^{(j)});\psi^{(j)})
			+\lambda_j^{\frac{p_0-4}{2p_0}}+\delta_j^2+\left|E_{\rm MC}^{N,N_T}(\psi^{(j)})\right|^2\right].
		\end{align}
	\end{theorem}
	
	\begin{proof}
		 Let $C=C(T,M)>0$ be a generic constant which depends on $(T,M)$ only, which may be different from line to line.  To simplify the notation, set $E_n:=E_{\Lambda,\Phi}(\psi^{(n)})+E_{\rm dif}^{\delta_n}(\psi^{(n)})+E_{\rm MC}^{N,N_T}(\psi^{(n)})$ for $n\geq0$. Then,  $\widehat{\na_\psi{\cal J}}^{N,N_T}(\psi^{(n)})=\na_\psi{\cal J}(\psi^{(n)})+E_n$, and the policy update \eqref{eq:policy_update} (gradient ascent) can be written as $\psi^{(n+1)}-\psi^{(n)}=\kappa^{(n)}_\psi(\na_\psi{\cal J}(\psi^{(n)})+E_n)$. By Remark~\ref{rem:product} and \eqref{eq:lambdaphi-error}, we have
		\begin{align}\label{eq:Elphiphi}
			&\left|E_{\Lambda,\Phi}(\psi^{(n)})\right|^2\nonumber\leq C\E\left[\int_0^T\Lambda^{\alpha^{\psi^{(n)}}}_t\left|h^{\theta^*(\psi^{(n)})}(t,X_t^{\alpha^{\psi^{(n)}}})-\Phi^{\psi^{(n)}}(t,X_t^{\alpha^{\psi^{(n)}}})\right|^2\d t\right]\nonumber\\
			&\qquad+C\E\left[\int_0^T\left|\Lambda^{w^*(\psi^{(n)})}_t-\Lambda^{\alpha^{\psi^{(n)}}}_t\right|^2\left|h^{\theta^*(\psi^{(n)})}(t,X_t^{\alpha^{\psi^{(n)}}})\right|^2\d t\right]\nonumber\\
			&\quad=2C\,\Lc_2(\theta^*(\psi^{(n)});\psi^{(n)})
			+C\E\left[\int_0^T\left|\Lambda^{w^*(\psi^{(n)})}_t-\Lambda^{\alpha^{\psi^{(n)}}}_t\right|^2\left|h^{\theta^*(\psi^{(n)})}(t,X_t^{\alpha^{\psi^{(n)}}})\right|^2\d t\right]\nonumber\\
			&\quad\leq C\left[\Lc_2(\theta^*(\psi^{(n)});\psi^{(n)})
			+\left(\Lc_1^{\lambda_n}(w^*(\psi^{(n)});\psi^{(n)})-\inf_{w\in\R^q}\Lc_1^{\lambda_n}(w;\psi^{(n)})+\lambda_n\right)^{\frac{p_0-4}{2p_0}}\right],
		\end{align}
		where the equality uses the definition \eqref{eq:weighted-L2} of $\Lc_2$, and the last inequality uses Corollary~\ref{cor:deflator-error} with $q_0:=\frac{p_0}{p_0-4}$ and the moment bound in Lemma~\ref{lem:X_moment_4} to estimate the second summand.
		Indeed, by using Corollary~\ref{cor:deflator-error} with $q_0:=\frac{p_0}{p_0-4}$ and \eqref{eq:learn-error} in Proposition~\ref{prop:inner1}, we obtain
		\begin{align*}
			&\left\{\E\left[\sup_{t\in[0,T]}\left|\Lambda^{w^*(\psi^{(n)})}_t
			-\Lambda^{\alpha^{\psi^{(n)}}}_t\right|^{\frac{p_0}{p_0-4}}\right]\right\}^{\frac{p_0-4}{p_0}}\nonumber\\
			&\qquad\leq C\left(\Lc_1^{\lambda_n}(w^*(\psi^{(n)});\psi^{(n)})-\inf_{w\in\R^q}\Lc_1^{\lambda_n}(w;\psi^{(n)})
			+\lambda_n\right)^{\frac{p_0-4}{2p_0}}.
		\end{align*}
		On the other hand, in light of \eqref{eq:diff-error-pg}, the Cauchy-Schwarz inequality and Lemma~3.4 of \cite{bohuangwang26}, one has
		\begin{align*}
			\left|E_{\rm dif}^{\delta_n}(\psi^{(n)})\right|&\leq\left\{\E\left[\int_0^T
			\left|\Lambda^{w^*(\psi^{(n)})}_t\Big(\na_xu^{\psi^n}(t,X_t^{\alpha^{\psi^{(n)}}})\Big)h^{\theta^*(\psi^{(n)})}(t,X_t^{\alpha^{\psi^{(n)}}})\right|^2\d t\right]\right\}^{1/2}\\
			&\quad\times\left\{\E\left[\sup_{t\in[0,T]}\left|\Delta^{\psi^{(n)},\delta_n}_t
			-\na_\psi X_t^{\alpha^{\psi^{(n)}}}\right|^2\right]\right\}^{1/2}\leq C\delta_n.
		\end{align*}
		Combining the preceding estimates, we arrive at
		\begin{align}\label{eq:E-bound}
			\left|E_n\right|^2&\leq C\Bigg[\Lc_2(\theta^*(\psi^{(n)});\psi^{(n)})+\left(
			\Lc_1^{\lambda_n}(w^*(\psi^{(n)});\psi^{(n)})-\inf_{w\in\R^q}\Lc_1^{\lambda_n}(w;\psi^{(n)})+\lambda_n\right)^{\frac{p_0-4}{2p_0}}\nonumber\\
			&\qquad\quad+\delta_n^2+\left|E_{\rm MC}^{N,N_T}(\psi^{(n)})\right|^2\Bigg].
		\end{align}
		It then follows from \eqref{eq:outer-cond} that $\sum_{n\geq0}\kappa^{(n)}_\psi|E_n|^2<\infty$. Then, 
		the remainder of the proof follows from the same Taylor expansion argument as in Propositions~\ref{prop:inner1} and \ref{prop:inner2}, together with Lemma~\ref{lem:lip-grad-J} and \eqref{eq:outer-cond}.
	\end{proof}
	
	When the aggregator $f$ is independent of $z$, the 2nd estimate \eqref{eq:deflator-error-EZ} of Corollary~\ref{cor:deflator-error} supplies a linear bound for the error of the deflator. Replacing \eqref{eq:deflator-error} with \eqref{eq:deflator-error-EZ} in the proof of Theorem~\ref{thm:outer}, while keeping all other arguments unchanged, weakens the requirement on the learning rate in \eqref{eq:outer-cond} and improves the exponent in the error estimate. This is summarized in the following result whose proof is omitted.
	
\begin{corollary}[The $z$-independent SDU]\label{cor:outer-EZ}
Consider the aggregator $f$ independent of $z$. Then, $h_2^{w_2}\equiv0$ and the 2nd estimate \eqref{eq:deflator-error-EZ} in Corollary~\ref{cor:deflator-error} holds. Assume that the conditions of Theorem~\ref{thm:outer} are satisfied except that the condition \eqref{eq:outer-cond} is replaced by the following condition (in which the exponent $\frac{p_0-4}{2p_0}$ of optimization gap and that of penalty parameter is replaced by $\frac{p_0-4}{p_0}$):
\begin{align}\label{eq:outer-cond-EZ}
\begin{cases}	\displaystyle~\lim_{n\to\infty}\kappa^{(n)}_\psi=0,\quad \sum_{n\geq0}\kappa^{(n)}_\psi=\infty,\\[1em]
\displaystyle~\sum_{n\geq0}\kappa^{(n)}_\psi\Big[\big(\Lc_1^{\lambda_n}(w^*(\psi^{(n)});\psi^{(n)})-\inf_{w\in\R^q}\Lc_1^{\lambda_n}(w;\psi^{(n)})\big)^{\frac{p_0-4}{p_0}}+\Lc_2(\theta^*(\psi^n);\psi^{(n)})\\[1em]
\displaystyle~~~~~~~~~~+\lambda_n^{\frac{p_0-4}{p_0}}+\delta_n^2+\left|E_{\rm MC}^{N,N_T}(\psi^{(n)})\right|^2\Big]<\infty.
\end{cases}
\end{align}
Then, ${\cal J}(\psi^{(n)})$ converges to some limit ${\cal J}^*$ as $n\to\infty$ and $\lim_{n\to\infty}|\na_\psi{\cal J}(\psi^{(n)})|=0$. Furthermore, the error estimate \eqref{eq:outer-error} holds with the exponent $\frac{p_0-4}{2p_0}$ replaced by $\frac{p_0-4}{p_0}$.
\end{corollary}
	
	\begin{remark}[The Error Decomposition]\label{rem:outer-error}
		The estimate \eqref{eq:outer-error} identifies several distinct sources of error. The 1st term $\frac74\sum_{j\geq n}\kappa^{(j)}_\psi|\na_\psi{\cal J}(\psi^{(j)})|^2$ is the optimization error of outer loop, measuring the residual gradient along policy updates. The 2nd term $\sum_{j\geq n}\kappa^{(j)}_\psi(\Lc_1^{\lambda_j}(w^*(\psi^{(j)});\psi^{(j)})-\inf_{w\in\R^q}\Lc_1^{\lambda_j}(w;\psi^{(j)}))^{\frac{p_0-4}{2p_0}}$, together with the term $C\sum_{j\geq n}\kappa^{(j)}_\psi\lambda_j^{\frac{p_0-4}{2p_0}}$, accounts for the errors arising from the 1st inner loop, i.e., the optimization gap of penalized dual problem and the bias introduced by quadratic regularization, respectively. Both errors propagate through the deflator-weight approximation error $\Lambda^{w^*(\psi^{(j)})}-\Lambda^{\alpha^{\psi^{(j)}}}$ and give rise to the exponent $\frac{p_0-4}{2p_0}$ via Corollary~\ref{cor:deflator-error} and \eqref{eq:learn-error} in Proposition~\ref{prop:inner1}. In the $z$-independent setting in Corollary~\ref{cor:outer-EZ}, the 2nd estimate \eqref{eq:deflator-error-EZ} in Corollary~\ref{cor:deflator-error} yields the improved exponent $\frac{p_0-4}{p_0}$. Throughout, the representation gap $d^{\rm rep}_{\lambda_j} (\psi^j)$ is assumed to vanish, as stated in Theorem~\ref{thm:outer}.  The term $C\sum_{j\geq n}\kappa^{(j)}_\psi\Lc_2(\theta^*(\psi^{(j)});\psi^{(j)})$ is the residual loss of the 2nd inner loop evaluated at the parameter passed to the outer loop, and hence quantifies the learning error of the normalized Hamiltonian gradient $\Phi^\psi$. It plays a role analogous to that of residual Hamiltonian-gradient loss in Theorem~4.3 of \cite{bohuangwang26}. Finally, the term $C\sum_{j\geq n}\kappa^{(j)}_\psi\delta_j^2$ accounts for the squared finite-difference approximation error in the state sensitivity $\na_\psi X^{\alpha^\psi}$ (see Lemma~3.4 of \cite{bohuangwang26}), whereas $C\sum_{j\geq n}\kappa^{(j)}_\psi|E_{\rm MC}^{N,N_T}(\psi^{(j)})|^2$ captures the combined Monte Carlo and time-discretization errors.
		In particular, when the initial data $\xi$ in \eqref{eq:state} is deterministic. Then, $\xi\in L^{p_0}(\F_0)$ for any $p_0>4$, and hence Lemma~\ref{lem:X_moment_4}, together with moment estimates for the deflator $\Lambda^{\alpha^\psi}$, remains valid for arbitrary moment orders $p_0>4$. Consequently, the exponents $\frac{p_0-4}{2p_0}$ and $\frac{p_0-4}{p_0}$ appearing in \eqref{eq:outer-cond}, \eqref{eq:outer-error} and \eqref{eq:outer-cond-EZ} can be replaced by any $\alpha<\frac12$ and $\alpha<1$, respectively. Specifically, the summability condition on penalty parameters in \eqref{eq:outer-cond} can be relaxed to $\sum_{n\geq0}\kappa^{(n)}_\psi\lambda_n^\alpha<\infty$ for any $\alpha<\frac12$; while in the $z$-independent setting, the corresponding condition in \eqref{eq:outer-cond-EZ} can be relaxed to $\sum_{n\geq0}\kappa^{(n)}_\psi\lambda_n^\alpha<\infty$ for any $\alpha<1$. The same improved exponents can be used in the corresponding penalty-parameter terms of error estimates.
	\end{remark}
	
	\section{Numerical Experiments}\label{sec:numerical}
	
	In this section, we conduct numerical experiments to illustrate the effectiveness of the proposed SMP-based RL algorithm for stochastic control problems under SDU.
	
	\subsection{Recursive Utility  with $z$-Independent Aggregator}\label{sec:numerical1}
	
	We consider the case with $d=l=1$ and $r=2$. The dynamics of the state process is given by, for any $\alpha=(\alpha_t)_{t\in[0,T]}\in\U[0,T]$, 
	\begin{align}\label{eq:example-state}
		\d X_t^\alpha=(-\kappa X_t^\alpha+\alpha_t)\d t+\sigma_1\d W_t^1+\sigma_2\alpha_t\d W_t^2,\quad X_0^\alpha=x_0,
	\end{align}
	where $\kappa,\sigma_1,\sigma_2>0$ are constants unknown to the agent and $W=(W^1,W^2)$ is a two-dimensional standard Brownian motion. 
	
	We here consider a nonlinear recursive utility with the following $z$-independent aggregator given by, for $(x,a,y)\in\R\times\R\times\R$,
	\begin{align}\label{eq:example-driver}
		f(x,a,y)=-\frac{A}{2}x^2-\frac{B}{2}a^2-Cy-D\left(\sqrt{1+y^2}-1\right).
	\end{align}
	The terminal payoff function is specified as $g(x)=-\frac{E}{2}x^2$ for $x\in\R$ with $E>0$. Here, the constants $A,B>0$, $C>D>0$ are known to the agent. Since the aggregator \eqref{eq:example-driver} is independent of $z$ and $\partial_y f(x,a,y)=-C-\frac{Dy}{\sqrt{1+y^2}}$ for $y\in\R$, the marginal utility process admits the following representation given by, for any $\alpha\in\U[0,T]$,
	\begin{align*}
		\Lambda_t^\alpha=\exp\left(-Ct-D\int_0^t\frac{Y_s^\alpha}{\sqrt{1+|Y_s^\alpha|^2}}\d s\right),\quad \forall t\in[0,T].
	\end{align*}
	
	Using the symmetry of the control problem, we adopt the following parameterizations, for $(t,x)\in[0,T]\times\R$,
	\begin{align}\label{eq:example-parameterization}
		\begin{cases}
			\displaystyle u^\psi(t,x)=-x\left(\tanh(\psi_1)+t\tanh(\psi_2)+t^2\tanh(\psi_3)+\tanh(\psi_4)\tanh(x^2)\right),\\[0.4em]
			\displaystyle h_1^w(t,x)=-C+D\tanh\left(w_1+w_2t+w_3\log(1+x^2)+w_4t\log(1+x^2)\right),\\[0.4em]
			\displaystyle h^\theta(t,x)=x\left(\tanh(\theta_1)+t\tanh(\theta_2)+t^2\tanh(\theta_3)+\tanh(\theta_4)\tanh(x^2)\right)
		\end{cases}
	\end{align}
	with unknown parameters $\psi,w,\theta\in\R^4$. Here, $u^\psi(t,x)$ parameterizes the Markovian policy, $h_1^w(t,x)$ approximates the drift coefficient of the marginal utility process; while $h^\theta(t,x)$ approximates the normalized Hamiltonian gradient $\Phi^\psi$. In particular, the parameterization $h_1^w(t,x)$ ensures that $h_1^w(t,x)\in(-C-D,-C+D)$ for all $(t,x,w)\in[0,T]\times\R\times\R^4$.  It can be easily verified that the model coefficients and the parameterized functions given by \eqref{eq:example-parameterization} satisfy Assumptions~\ref{ass1}-\ref{ass_t}.
	
	We set $T=x_0=1$, $(\kappa,\sigma_1,\sigma_2)=(0.5,0.3,0.2)$ and $(A,B,C,D,E)=(1,1,1,0.5,1)$. We use $N_T=100$ uniform time
	steps and $N=2048$ trajectories per outer iteration. The experiment uses $N_{iter}=300$ outer iterations and $N_{inner-1}=N_{inner-2}=20$ updates in each inner loop per outer iteration. All three parameter vectors $(\psi,w,\theta)$ are initialized at zero.  For the cumulative inner iteration index $k\geq1$ in each loop and the outer index $n\geq1$, the learning rates, perturbation sizes and penalty parameter are given by
	\begin{align*}
		\kappa_{w}^{(k)}&=\frac{0.5}{(k+20)^{0.65}},&
		\kappa_{\theta}^{(k)}&=\frac{1.0}{(k+20)^{0.65}},&
		\kappa_{\psi}^{(n)}&=\frac{2.0}{(n+20)^{0.65}},\\
		\epsilon_k&=\frac{0.02}{(k+20)^{0.40}},&
		\delta_n&=\frac{0.05}{(n+20)^{0.30}},& \lambda_n&=\frac{0.21}{n+20}.
	\end{align*}
	
\begin{figure}[h]
		\centering
		\includegraphics[width=\linewidth]{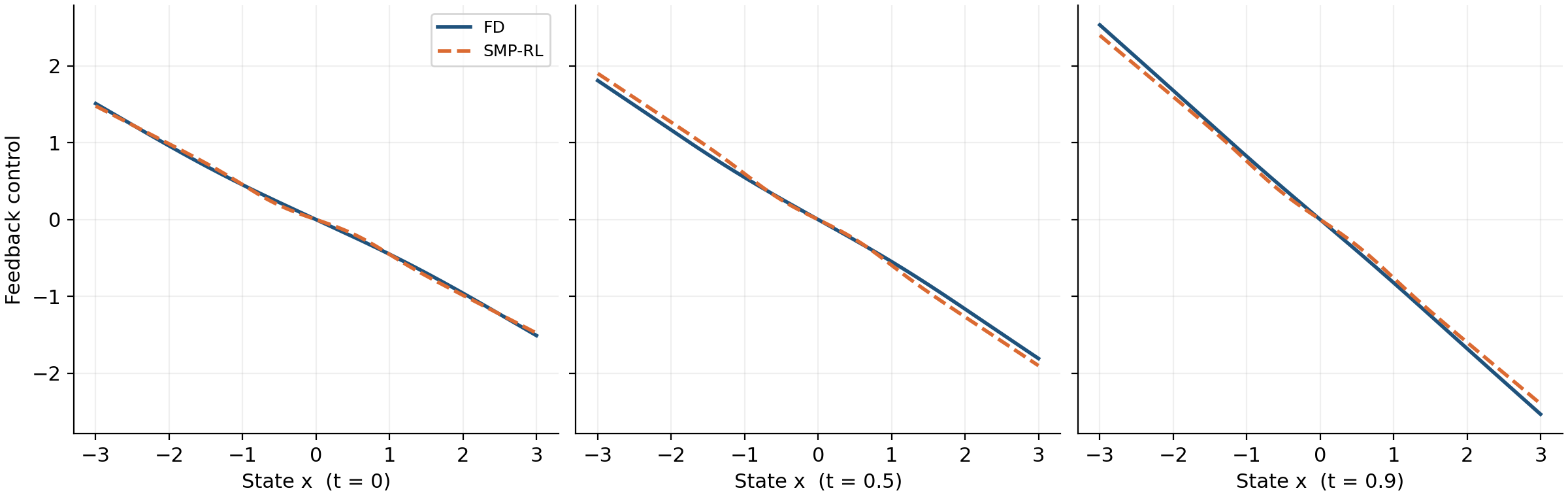}
		\caption{Comparison of the learned feedback policy with the FD benchmark at $t=0,0.5,0.9$.}
		\label{fig:sdu-num-policy}
	\end{figure}

	Figure~\ref{fig:sdu-num-policy} compares the learned feedback
	policy with the optimal feedback policy obtained from the
	HJB equation by finite differences (FD) method at the same three time instances. The close agreement between the two policies demonstrates
	the effectiveness of the proposed SMP-based RL algorithm in learning the optimal feedback control.
	
\begin{figure}[h]
		\centering
		\includegraphics[width=\linewidth]{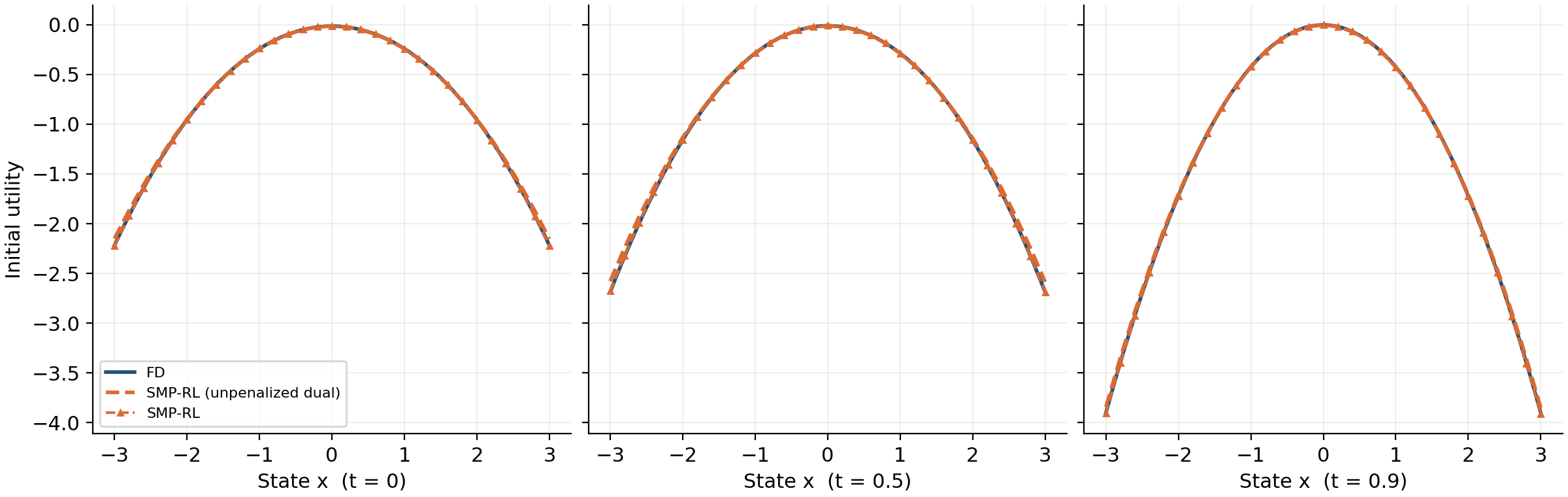}
		\caption{Comparison of the value function under learned policy and FD benchmark  at $t=0,0.5,0.9$.}
		\label{fig:sdu-num-value}
	\end{figure}

\begin{figure}[h]
		\centering
		\includegraphics[width=0.62\linewidth]{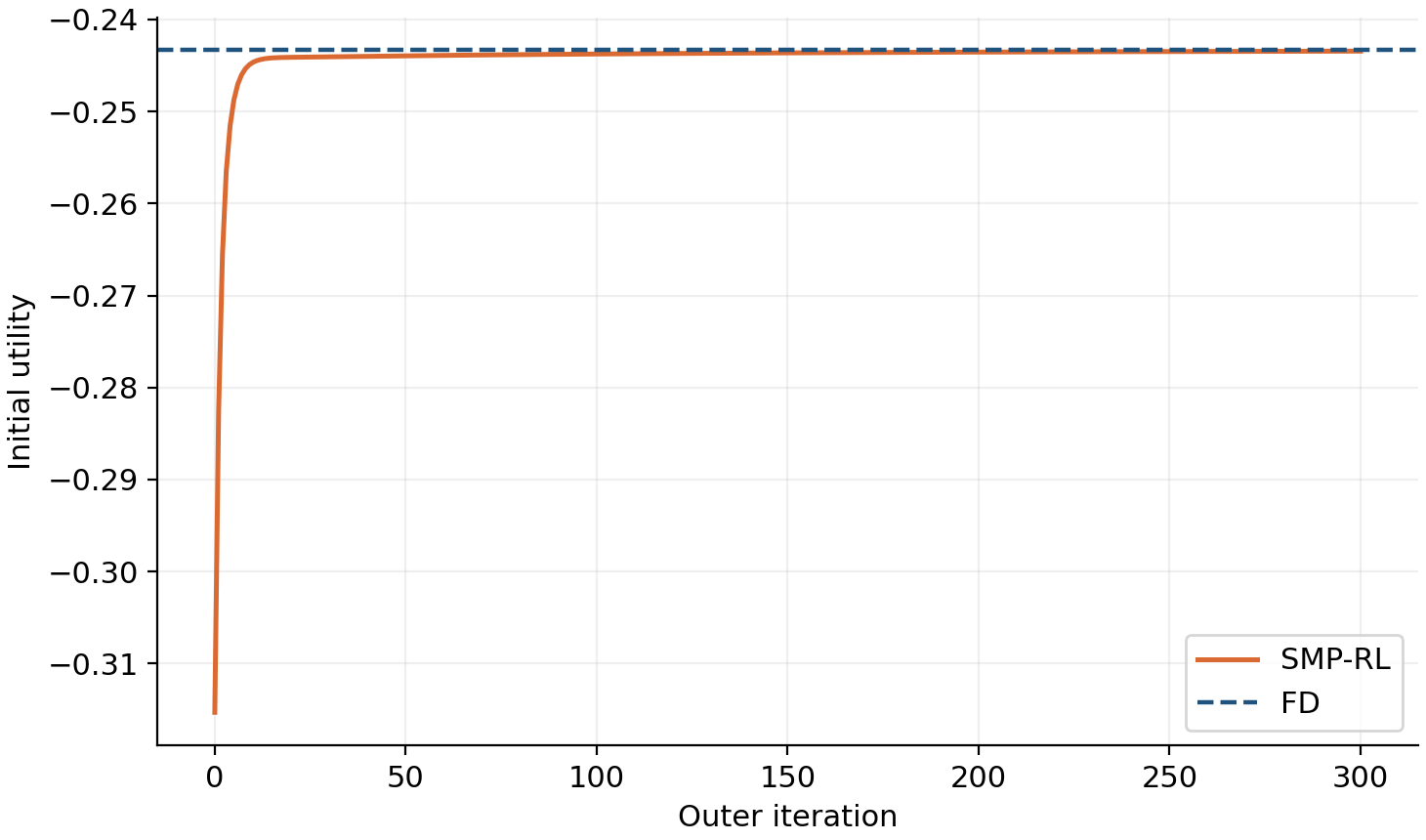}
		\caption{Evolution of the initial recursive utility over
			the outer iterations, compared with the FD benchmark.}
		\label{fig:sdu-num-training}
	\end{figure}

	Figure~\ref{fig:sdu-num-value} compares the numerical solution of
	the HJB equation with the Monte Carlo estimates of the value
	function associated with the learned policy at $t=0,0.5,0.9$.
	For each initial condition $(t,x)$, the value estimate is obtained
	by executing the learned policy and evaluating the associated
	recursive utility using a BSDE solver with $4096$ sampled
	trajectories. The estimates exhibit close agreement with the
	HJB benchmark across different times and states.
	Figure~\ref{fig:sdu-num-training} illustrates the evolution of
	the initial recursive utility over the outer iterations.
	The initial utility improves rapidly during the early iterations
	and subsequently stabilizes near the HJB benchmark, demonstrating
	the effectiveness of the proposed policy gradient learning scheme.
	
	\subsection{Recursive Utility with $z$-Dependent Aggregator}\label{sec:numerical2}
	
	We now consider a recursive utility control problem in which the aggregator depends explicitly on the utility volatility $z$.  We retain the controlled state dynamics \eqref{eq:example-state} and consider the following aggregator given by, for $(t,x,a,y,z)\in[0,T]\times\R\times\R\times\R\times\R^2$,
	{\small\begin{align*}
			f(x,a,y,z)&=-\frac{A}{2}x^2-\frac{B}{2}a^2-Cy-D\left(\sqrt{1+y^2}-1\right)-G_1\left(\sqrt{1+z_1^2}-1\right)
			-G_2\left(\sqrt{1+z_2^2}-1\right)
	\end{align*}}with $z=(z_1,z_2)^\top\in\R^2$. Here, the constants $A,B,G_1,G_2>0$ and $C>D>0$, which are constant to the agent. The terminal payoff function remains $g(x)=-Ex^2/2$ for $x\in\R$ with $E>0$.
	
	For any admissible control $\alpha\in\U[0,T]$, the marginal utility process $\Lambda^\alpha=(\Lambda_t^\alpha)_{t\in[0,T]}$ is given by
	\begin{align*}
		\Lambda_t^\alpha=\exp\left\{\int_0^t\left(K_s^\alpha-\frac12|L_s^\alpha|^2\right)\d s+\int_0^t(L_s^\alpha)^\top\d W_s\right\},\quad\forall t\in[0,T].
	\end{align*}
	where the pair of processes $(K^{\alpha},L^{\alpha})=(K_t^{\alpha},L_t^{\alpha})_{t\in[0,T]}$ are provided below:
	\begin{align*}
		K_t^\alpha=-C-\frac{DY_t^\alpha}{\sqrt{1+|Y_t^\alpha|^2}},\quad
		L_t^\alpha=-\left( \frac{G_1Z_{t,1}^\alpha}{\sqrt{1+|Z_{t,1}^\alpha|^2}},\frac{G_2Z_{t,2}^\alpha}{\sqrt{1+|Z_{t,2}^\alpha|^2}}\right)^\top.
	\end{align*}
	Then, the concave conjugate of the aggregator admits the following explicit representation, for $(x,a)\in\R^2$, $\mu\in(-C-D,-C+D)$ and $\nu=(\nu_1,\nu_2)\in(-G_1,G_1)\times(-G_2,G_2)$,
	\begin{align*}
		f^\dagger(x,a,\mu,\nu)=-\frac{A}{2}x^2-\frac{B}{2}a^2
		+D-\sqrt{D^2-(\mu+C)^2}+\sum_{i=1}^2\left(G_i-\sqrt{G_i^2-\nu_i^2}\right).
	\end{align*}
	
	We retain the parameterizations of the feedback policy $u^\psi(t,x)$, the dual drift coefficient $h_1^{w_1}(t,x)$ and the normalized Hamiltonian gradient $h^\theta(t,x)$ given by \eqref{eq:example-parameterization} in Section \ref{sec:numerical1}. Using the symmetry of problem again, we parameterize the dual diffusion coefficient as follows, for $(t,x)\in[0,T]\times\R$,
	\begin{align}\label{eq:example-dual-z}
		h_2^{w_2}(t,x)=-\begin{pmatrix}
			G_1\tanh(S_1^{w_2}(t,x))\\
			G_2\tanh(S_2^{w_2}(t,x))
		\end{pmatrix},
	\end{align}
	where, for $w_2\in\R^8$, the parameterized functions $S_1^{w_2}(t,x)$ and $S_2^{w_2}(t,x)$ are given by
	\begin{align*}
		S_1^{w_2}(t,x):=&\operatorname{arsinh}(x)\left(w_{2,1}+tw_{2,2}+t^2w_{2,3}+w_{2,4}\tanh(x^2)\right),\\
		S_2^{w_2}(t,x):=&\log(1+x^2)\left(w_{2,5}+tw_{2,6}+t^2w_{2,7}+w_{2,8}\tanh(x^2)\right).
	\end{align*}
	We then test both Algorithms \ref{alg:complete} and \ref{alg:unobs} and compare their performance. We set $T=x_0=1$, $(\kappa,\sigma_1,\sigma_2)=(0.5,0.3,0.2)$, $(A,B,C,D,E)=(1,1,1,0.5,1)$ and $(G_1,G_2)=(0.3,0.5)$. For both algorithms, we use $N_T=40$ uniform time steps and $N=512$ sample trajectories per outer iteration. The experiment uses $N_{iter}=150$ outer iterations, with $N_{inner-1}=8$ and $N_{inner-2}=5$ updates in the respective inner loops. All three parameter vectors $(\psi,w,\theta)$ are initialized at zero. For the cumulative inner iteration index $k\geq1$
	in each loop and the outer iteration index $n\geq1$, the learning
	rates and perturbation sizes are chosen as follows:
	\begin{align*}
		\kappa_{w}^{(k)}&=\frac{0.5}{(k+20)^{0.65}},&
		\kappa_{\theta}^{(k)}&=\frac{1.0}{(k+20)^{0.65}},&
		\kappa_{\psi}^{(n)}&=\frac{2.0}{(n+20)^{0.65}},\\
		\epsilon_k&=\frac{0.02}{(k+20)^{0.40}},&
		\delta_n&=\frac{0.05}{(n+20)^{0.30}}.
	\end{align*}
	For Algorithm~\ref{alg:complete}, the penalty parameter is chosen as $\lambda_n=0.21/(n+20)$, whereas Algorithm~\ref{alg:unobs}  relies on the unpenalized dual formulation. 
	
\begin{figure}[h]
		\centering
		\includegraphics[width=\linewidth]{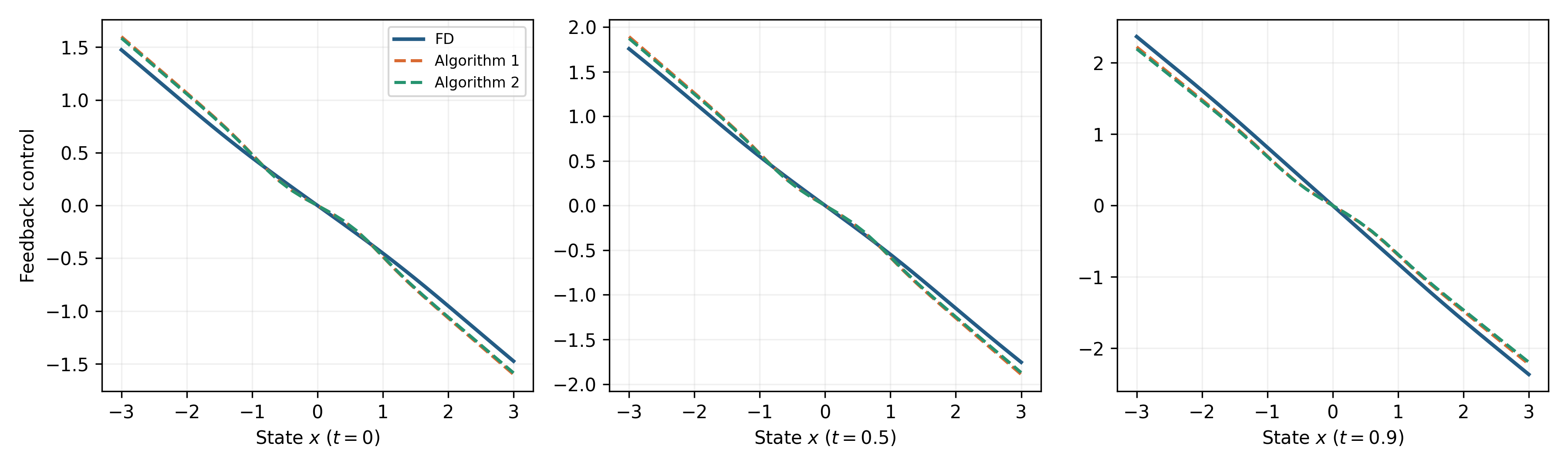}
		\caption{Comparison of the learned feedback policies under  Algorithms~\ref{alg:complete} and~\ref{alg:unobs} with the FD benchmark at $t=0,0.5,0.9$.}
		\label{fig:z-policy}
	\end{figure}

\begin{figure}[h]
		\centering
		\includegraphics[width=\linewidth]{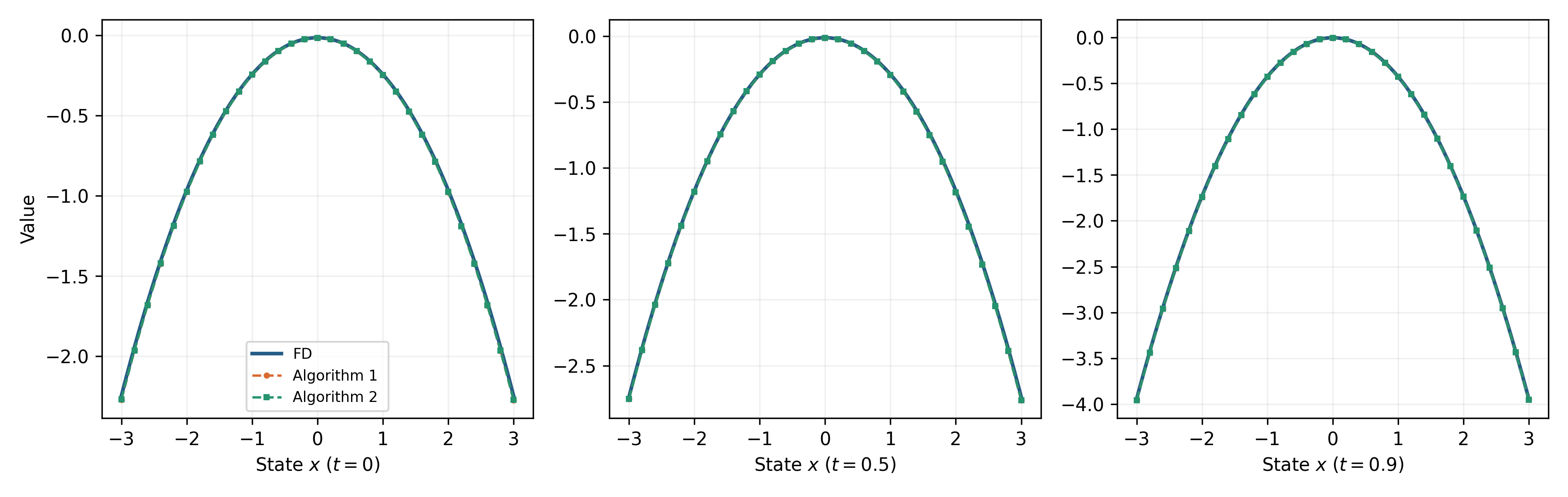}
		\caption{Comparison of the value functions under learned policies and FD benchmark  at $t=0,0.5,0.9$.}
		\label{fig:z-value}
	\end{figure}

	Figures~\ref{fig:z-policy} and \ref{fig:z-value} compare the  feedback policies and value functions  obtained from Algorithms~\ref{alg:complete} and~\ref{alg:unobs} with the corresponding numerical solutions of the HJB
	equation by FD method at $t=0,0.5,0.9$.  The value functions are estimated using $4096$ evaluation trajectories for each initial condition $(t,x)$. Both algorithms produce value functions and feedback policies that closely match the numerical benchmarks.

\begin{figure}[h]
		\centering
		\includegraphics[width=0.62\linewidth]{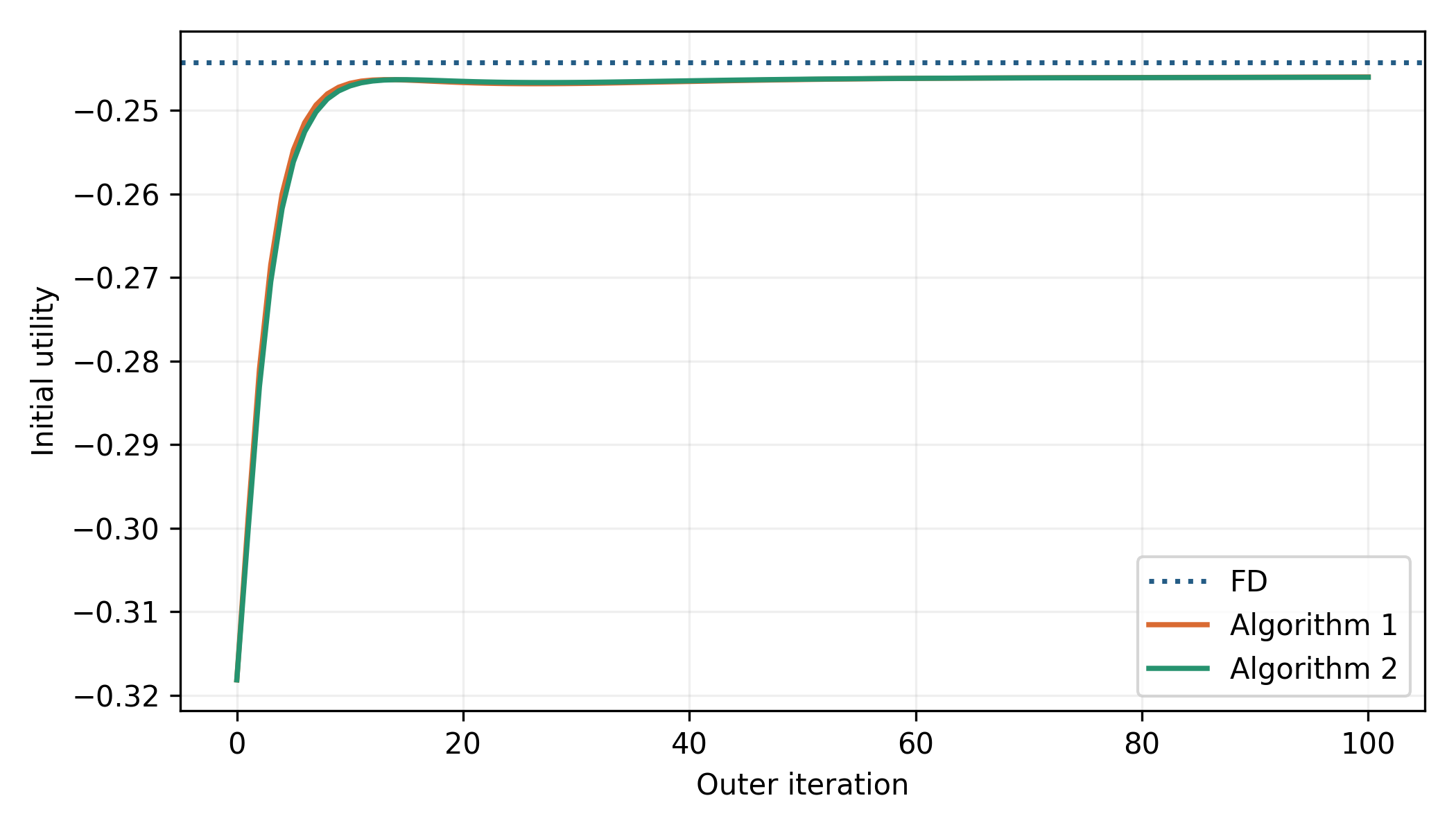}
		\caption{Evolution of the initial recursive utilities over
			the outer iterations, compared with the HJB benchmark.}
		\label{fig:z-training}
	\end{figure}

\begin{figure}[h]
		\centering
		\subfigure[]{
			\includegraphics[width=0.4\linewidth]{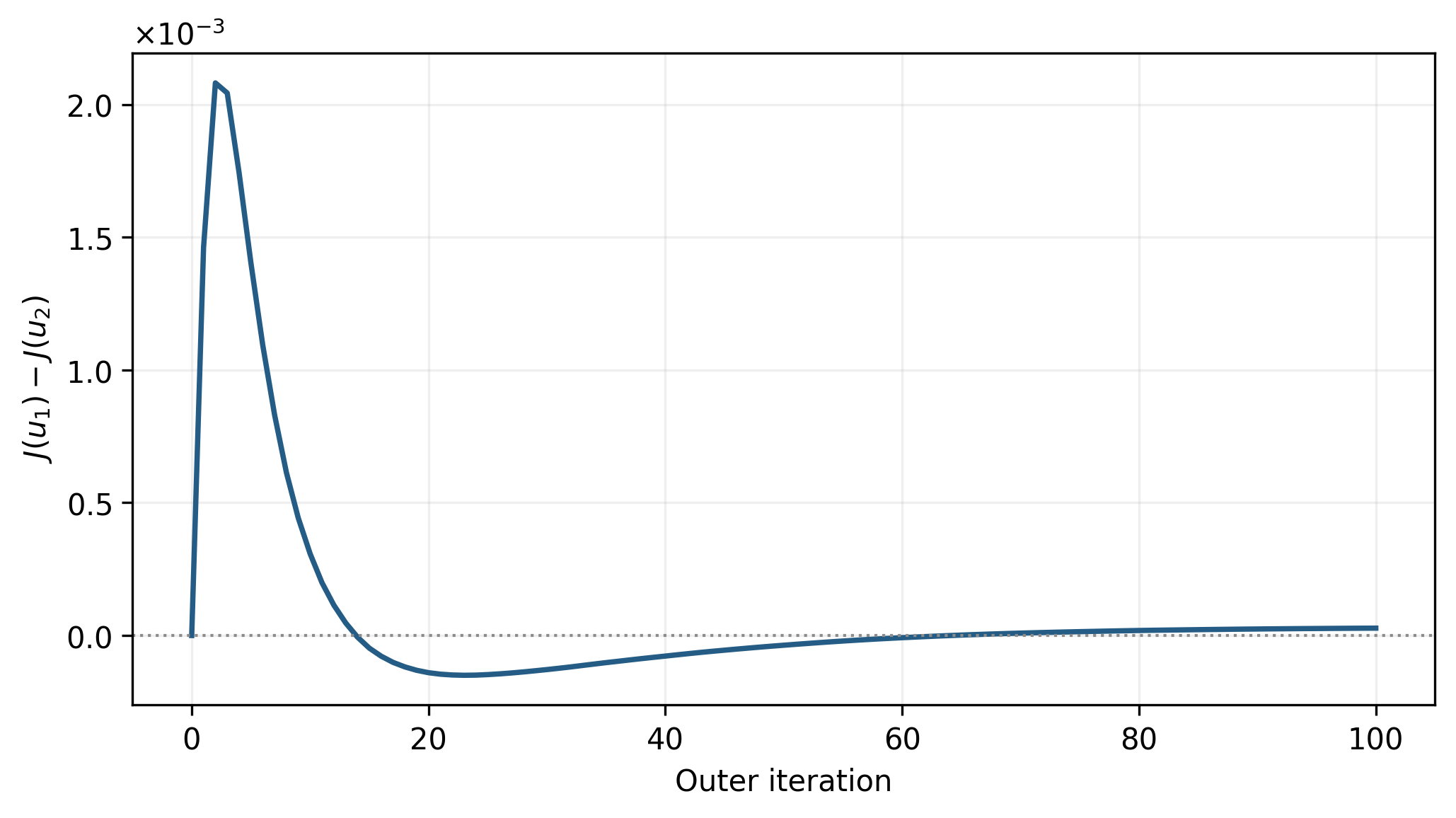}
		}
		\subfigure[]{
			\includegraphics[width=0.4\linewidth]{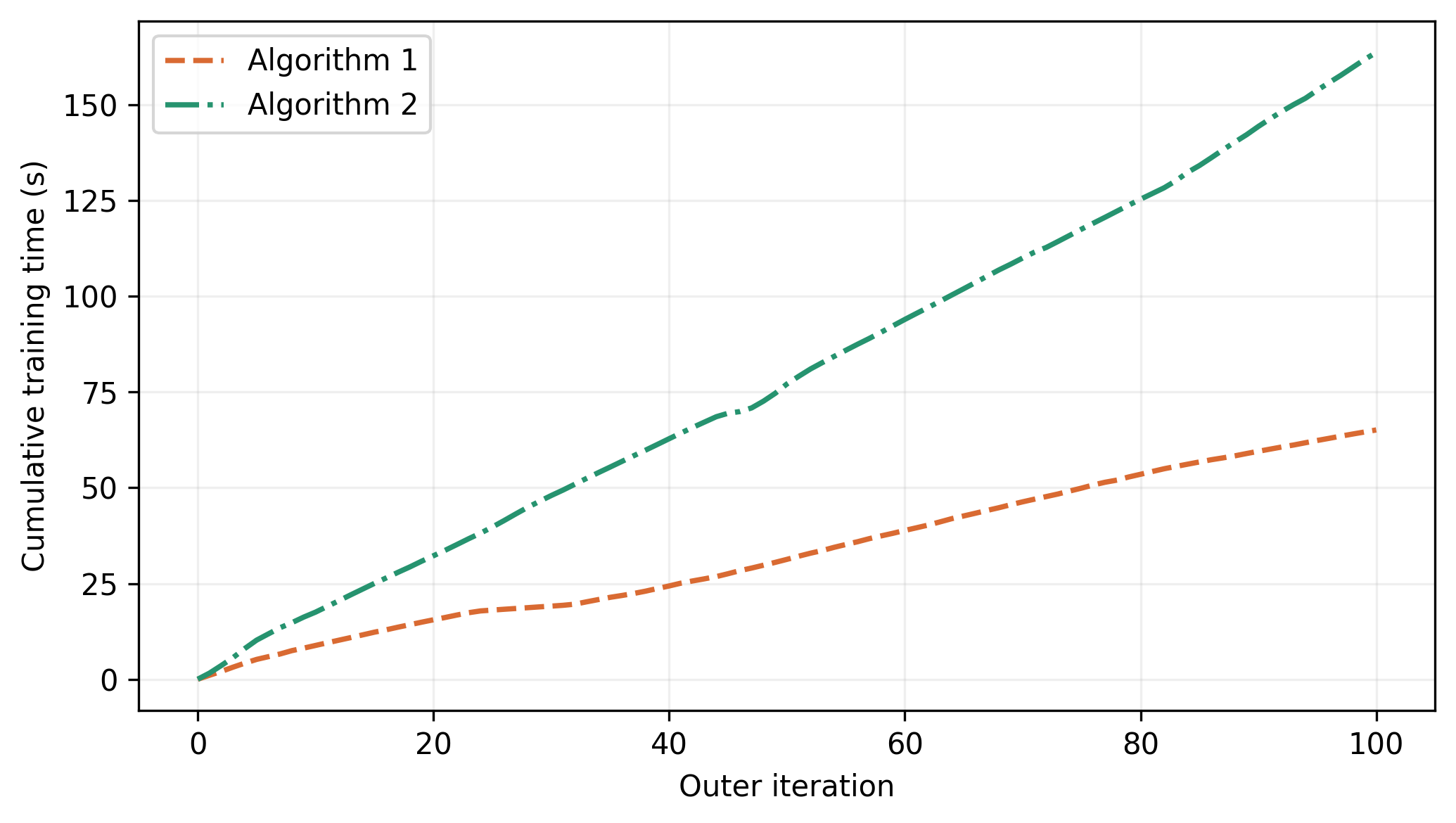}
		}
		\caption{(a): Difference in the initial utility estimates between Algorithms~\ref{alg:complete} and~\ref{alg:unobs} over the outer iterations. (b) Comparison of the cumulative training times of Algorithms~\ref{alg:complete} and~\ref{alg:unobs}.}\label{fig:z-cost}
	\end{figure}

	Figure~\ref{fig:z-training} illustrates the evolution of the
	initial recursive utility over the outer iterations.
	Both algorithms achieve a rapid improvement during the early iterations and gradually approach the FD benchmark. To further distinguish their convergence behavior, Figure~\ref{fig:z-cost}-(a) displays the difference between the initial utilities of the two learned policies at each outer iteration, estimated using the same independent Monte Carlo trajectories. While some differences are observed during the early stages of training, the utility difference gradually diminishes and becomes negligible towards the end of training. Lastly, Figure~\ref{fig:z-cost}-(b) compares the cumulative training times of two algorithms. Algorithm~\ref{alg:unobs} incurs a higher
	computational cost due to the additional dual optimization required for each perturbed control. Nevertheless, it eliminates the need for direct observations of the initial utility during
	training. These numerical results illustrate the trade-off
	between computational costs and information requirements in the two proposed algorithms.
	
	\appendix
	\section{Appendix}\label{sec:appendix}
	This section collects the proofs of auxiliary results in the main body of the paper. Throughout the section, we let $C>0$ be a generic constant only depending on $T$ and $M$ introduced in Assumption~\ref{ass1}, which may vary from line to line.
	
	\begin{proof}[Proof of Lemma~\ref{lem:value_wellposed}]
		Fix $\psi\in\R^p$ and write $X=X^{\alpha^{\psi}}$, $Y=Y^{\alpha^{\psi}}$ and $Z=Z^{\alpha^{\psi}}$ for simplicity.
		By Lemma~\ref{lem:X_moment_4}, there exists a constant $C>0$ such that $\E[\sup_{t\in [0,T]}|X_t|^4]\leq C$. Using Assumption~\ref{ass1}-(A2), we have, for any $(t,x,a,y,z)\in [0,T]\times\R^d\times\R^l\times\R\times\R^r$,
		\begin{align*}
			|f(t,x,a,y,z)|\le C(1+|x|^2+|a|^2+|y|+|z|),\quad |g(x)|\le C(1+|x|^2).    
		\end{align*}
		Hence, it holds from Assumption~\ref{ass1} again that, a.s.
		\begin{align*}
			|f(t,X_t,a_t,Y_t,Z_t)|\le C(M_1(t)+|X_t|^2)+M(|Y_t|+|Z_t|),\quad\forall t\in [0,T].    
		\end{align*}
		By the standard $L^2$ estimate for Lipschitz BSDEs (see, e.g., Pardoux and Peng \cite{pardouxpeng90}), there is a constant $C>0$ such that
		\begin{align*}
			\E\left[\sup_{t\in[0,T]}|Y_t|^2+\int_0^T|Z_t|^2\d t\right]
			\le C\E\left[\left|g(X_T)\right|^2+\int_0^T\left(M_1(t)^4+|X_t|^4\right)\d t\right]<\infty.    
		\end{align*}
		Since the above constants are all independent of $\psi$, the desired result \eqref{eq:Y_Z_moment} holds. The well-posedness of the optimization problem \eqref{eq:Jpsi} then follows from H\"{o}lder's inequality.
	\end{proof}
	
	\begin{proof}[Proof of Lemma~\ref{lem:decoupling_YZ}]
		For $(t,x)\in[0,T]\times\mathbb{R}^d$ and $\psi\in\R^p$, consider the FBSDE starting from $(t,x)$:
		{\small\begin{align}\label{eq:FBSDEYZ_initial}
				\begin{cases}
					\displaystyle ~X_s^{t,x,\psi}=x+\int_t^sb(r,X_r^{t,x,\psi},u^\psi(r,X_r^{t,x,\psi}))\,\mathrm{d}r
					+\int_t^s\sigma(r,X_r^{t,x,\psi},u^\psi(r,X_r^{t,x,\psi}))\,\mathrm{d}W_r,\\[1em]
					\displaystyle~Y_s^{t,x,\psi}=g(X_T^{t,x,\psi})+\int_s^Tf(r,X_r^{t,x,\psi},u^\psi(r,X_r^{t,x,\psi}),Y_r^{t,x,\psi},Z_r^{t,x,\psi})\,\mathrm{d}r-\int_s^T(Z_r^{t,x,\psi})^{\top}\,\mathrm{d}W_r.
				\end{cases}
		\end{align}}By Assumption~\ref{ass1} and Theorem 6.3.3 of Pham \cite{Pham}, there exists a jointly continuous (deterministic) mapping $v^{\psi}:[0,T]\times\R^d\to \R$ such that $Y_t^{t,x,\psi}=v^{\psi}(t,x)$ for all $(t,x)\in[0,T]\times\R^d$.
		
		We next verify that $v^{\psi}(t,x)$ is continuously differentiable with respect to $x\in\R^d$ and satisfies the estimate \eqref{eq:dec-growthYZ}. Fix $(t,x)\in[0,T]\times\R^d$ and $e\in\mathbb{R}^d$. Set $x^\epsilon:=x+\epsilon e$. Write $\eta_s^{t,x,\psi}:=(s,X_s^{t,x,\psi},u^{\psi}(s,X_s^{t,x,\psi}))$ for $s\in[t,T]$. Let $J^{t,x,\psi}(e)=(J_s^{t,x,\psi}(e))_{s\in[t,T]}$ be the unique solution of the linear SDE: 
		\begin{align}\label{eq:forwardSDEJ}
			J_s^{t,x,\psi}(e)&=e+\int_t^s\big[\nabla_xb(\eta_r^{t,x,\psi})+\nabla_xu^\psi(r,X_r^{t,x,\psi})\,\nabla_ab(\eta_r^{t,x,\psi})\big]^{\top}J_r^{t,x,\psi}(e)\,\mathrm{d}r\\
			&+\int_t^s\left(\sum_{k=1}^{d}\partial_{x_k}\sigma(\eta_r^{t,x,\psi})J_{r,k}^{t,x,\psi}(e)+\sum_{i=1}^{l}\partial_{a_i}\sigma(\eta_r^{t,x,\psi})\big[(\na_xu^\psi(r,X_r^{t,x,\psi}))^{\top}J_r^{t,x,\psi}(e)\big]_i\right)\mathrm{d}W_r.\nonumber
		\end{align}
		By the standard moment estimates for linear SDEs, the BDG's inequality and Gronwall's inequality, it holds uniformly in $(t,x,\psi)\in[0,T]\times\R^d\times\R^p$ that
		\begin{align}\label{eq:Jmoment_estimation}
			\lim_{\epsilon\to0}\mathbb{E}\left[\sup_{s\in[t,T]}\left|\frac{X_s^{t,x^{\epsilon},\psi}-X_s^{t,x,\psi}}{\epsilon}-J_s^{t,x,\psi}(e)\right|^2\right]=0,\quad
			\mathbb{E}\left[\sup_{s\in[t,T]}|J_s^{t,x,\psi}(e)|^2\right]<C|e|^2.
		\end{align}
		
		Next, consider the linearized BSDE given by
		\begin{align}\label{eq:linearYZ_BSDE}
			\bar Y_s^{t,x,\psi}(e)&=\nabla_x g(X_T^{t,x,\psi})^{\top}J_T^{t,x,\psi}(e)+\int_s^T\big[\partial_yf(\eta_r^{t,x,\psi},Y_r^{t,x,\psi},Z_r^{t,x,\psi})\bar Y_r^{t,x,\psi}(e)\nonumber\\
			&\quad+\nabla_zf(\eta_r^{t,x,\psi},Y_r^{t,x,\psi},Z_r^{t,x,\psi})^{\top}\bar Z_r^{t,x,\psi}(e)+(\nabla_xf(\eta_r^{t,x,\psi},Y_r^{t,x,\psi},Z_r^{t,x,\psi})\\
			&\quad+\nabla_xu^\psi(r,X_r^{t,x,\psi})\nabla_af(\eta_r^{t,x,\psi},Y_r^{t,x,\psi},Z_r^{t,x,\psi}))^{\top}J_r^{t,x,\psi}(e)\big]\mathrm{d}r-\int_s^T\bar Z_r^{t,x,\psi}(e)^{\top}\,\mathrm{d}W_r.\nonumber
		\end{align}
		Assumption~\ref{ass1} and the classical $L^2$-theory of Lipschitz BSDEs (cf. \cite{pardouxpeng90}) yield that the BSDE admits the unique solution $(\bar Y^{t,x,\psi}(e),Z^{t,x,\psi}(e))=(\bar Y_s^{t,x,\psi}(e),Z_s^{t,x,\psi}(e))_{s\in [t,T]}$. Moreover, the $L^2$ stability of Lipschitz BSDEs gives that, uniformly in $(t,x,\psi,e)\in[0,T]\times\R^d\times\R^p\times\R^d$ with $|e|=1$,
		{\small\begin{align}\label{eq:linearYZ_convergence}
				\lim_{\epsilon\to0}\mathbb{E}\left[\sup_{s\in[t,T]}\left|\frac{Y_s^{t,x^{\epsilon},\psi}-Y_s^{t,x,\psi}}{\epsilon}-\bar Y_s^{t,x,\psi}(e)\right|^2+\int_t^T\left|\frac{Z_s^{t,x^{\epsilon},\psi}-Z_s^{t,x,\psi}}{\epsilon}-\bar Z_s^{t,x,\psi}(e)\right|^2\,\mathrm{d}s\right]=0.
		\end{align}}We first note that the convergence in \eqref{eq:linearYZ_convergence} evaluated at $s=t$, implies that, as $\epsilon\to0$, 
		\begin{align}\label{eq:difference_quotient_YZ}
			\frac{V^\psi(t,x+\epsilon e)-V^\psi(t,x)}{\epsilon}
			=\frac{Y_t^{t,x^{\epsilon},\psi}-Y_t^{t,x,\psi}}{\epsilon}
			\longrightarrow\bar Y_t^{t,x,\psi}(e),\quad\text{in }L^2(\Omega),
		\end{align}
		where, we used $Y_t^{t,x,\psi}=V^\psi(t,x)$ and $Y_t^{t,x^{\epsilon},\psi}=V^\psi(t,x+\epsilon e)$. The LHS of \eqref{eq:difference_quotient_YZ} is deterministic, so its $L^2$-limit $\bar Y_t^{t,x,\psi}(e)$ is deterministic and the convergence also holds with probability $1$. Hence, the directional derivative $\partial_eV^\psi(t,x)$ exists and equals to $\bar Y_t^{t,x,\psi}(e)$. 
		
		We next prove that this directional derivative is a bounded linear functional of $e\in\R^d$ with $|e|=1$. Since the SDE \eqref{eq:forwardSDEJ} is linear and its initial value is $e$, the solution $J^{t,x,\psi}(e)$ is a linear functional of the initial data $e$. On the other hand, because the BSDE \eqref{eq:linearYZ_BSDE} is linear in $(J,\bar Y,\bar Z)$ and its terminal condition is linear in $J_T$, the map $e\to(\bar Y^{t,x,\psi}(e),\bar Z^{t,x,\psi}(e))$ is linear as well. In particular, $e\to\bar Y_t^{t,x,\psi}(e)$ is linear. We then verify that boundedness of this linear mapping. The estimate \eqref{eq:Jmoment_estimation} implies $\mathbb{E}[\sup_{s\in[t,T]}|J_s^{t,x,\psi}(e)|^2]\leq C|e|^2$. By the Cauchy-Schwarz inequality and the estimate $|\nabla_xg(x)|\leq C(1+|x|)$, we have
		\begin{align*}
			\mathbb{E}\left[\left|\nabla_xg(X_T^{t,x,\psi})^{\top}J_T^{t,x,\psi}(e)\right|\right]
			&\leq C\mathbb{E}\left[\left(1+|X_T^{t,x,\psi}|\right)\left|J_T^{t,x,\psi}(e)\right|\right]\\
			&\leq C\left\{1+\mathbb{E}\left[\left|X_T^{t,x,\psi}\right|^2\right]\right\}^{1/2}\left\{\mathbb{E}\left[\left|J_T^{t,x,\psi}(e)\right|^2\right]\right\}^{1/2}\leq C(1+|x|)|e|,
		\end{align*}
		where we used the standard 2nd-moment estimate $\mathbb{E}[\sup_{s\in [t,T]}|X_s^{t,x,\psi}|^2]\leq C(1+|x|^2)$ in view of \eqref{eq:FBSDEYZ_initial}. Similarly, it follows from Assumption~\ref{ass1} that, a.s.
		\begin{align*}
			&\left|\nabla_xf(\eta_r^{t,x,\psi},Y_r^{t,x,\psi},Z_r^{t,x,\psi})
			+\nabla_xu^\psi(r,X_r^{t,x,\psi})\nabla_af(\eta_r^{t,x,\psi},Y_r^{t,x,\psi},Z_r^{t,x,\psi})\right|\\
			&\qquad\leq C(1+M_1(r))^2(1+|x|).    
		\end{align*}
		By using the H\"{o}lder's inequality, we deduce that
		\begin{align*}
			&\mathbb{E}\left[\int_t^T\left|(\nabla_xf(\eta_r^{t,x,\psi},Y_r^{t,x,\psi},Z_r^{t,x,\psi})+\nabla_xu^\psi(r,X_r^{t,x,\psi})\nabla_af(\eta_r^{t,x,\psi},Y_r^{t,x,\psi},Z_r^{t,x,\psi}))^{\top}J_r^{t,x,\psi}(e)\right|\d r\right]\\
			&\qquad\leq C\left\{\mathbb{E}\left[\sup_{s\in[t,T]}\left|J_s^{t,x,\psi}(e)\right|^2\right]\right\}^{\frac12}\left\{\int_0^T|1+M_1(t)|^4\d t\right\}^{\frac12}\left\{\E\left[\sup_{s\in [t,T]}\left(1+\left|X_s^{t,x,\psi}\right|^2\right)\right]\right\}^{\frac12}\nonumber\\
			&\qquad\leq C(1+|x|)|e|.
		\end{align*}
		Inserting these two estimates into \eqref{eq:linearYZ_BSDE}, using Gronwall's inequality and evaluating at $s=t$ gives $\E[\sup_{t\in[0,T]}|\bar Y_t^{t,x,\psi}(e)|]\leq C(1+|x|)|e|$ for all $e\in\R^d$. Since $Y_t^{t,x,\psi}$ is deterministic for every $(t,x)\in [0,T]\times\R^d$,  $e\to\bar Y_t^{t,x,\psi}(e)$ is a bounded linear functional on $\mathbb{R}^d$. By the Riesz's representation theorem, there exists a unique vector $\nabla_xV^\psi(t,x)\in\mathbb{R}^d$ such that $\nabla_xV^\psi(t,x)^{\top}e=\bar Y_t^{t,x,\psi}(e)$ for any $e\in\R^d$. This is precisely the Fr\'echet derivative of $V^\psi(t,\cdot)$ at $x$, and for any $(t,x)\in[0,T]\times\R^d$,
		\begin{align}\label{eq:gradient_YZ}
			\left|\nabla_xV^\psi(t,x)\right|=\sup_{|e|=1,e\in\R^d}\left|\bar Y_t^{t,x,\psi}(e)\right|\leq C(1+|x|).
		\end{align}
		Moreover, the mapping $(t,x)\to\nabla_xV^\psi(t,x)$ is continuous. Indeed, by the stability of the linearized FBSDE w.r.t. $(t,x)$, the map $(t,x)\to\bar Y_t^{t,x,\psi}(e)$ is continuous uniformly in $e\in\R^d$. Since taking the supremum over $|e|=1$  in \eqref{eq:gradient_YZ} preserves the continuity, we have that $V^\psi$ is continuously differentiable in $x$ and satisfies the estimate \eqref{eq:dec-growthYZ}.
		
		By the pathwise uniqueness of the forward SDE and the BSDE, we can conclude that $Y_t^{\alpha^{\psi}}=v^{\psi}(t,X_t^{\alpha^{\psi}})$ for $t\in[0,T]$, ${\tt m}\times \Pb$-a.s.. It remains to identify $Z^{\alpha^{\psi}}=(Z^{\alpha^{\psi}}_t)_{t\in[0,T]}$. By Assumption~\ref{ass1}, the processes $(X^{\alpha^{\psi}},Y^{\alpha^{\psi}},Z^{\alpha^{\psi}})=(X_t^{\alpha^{\psi}},Y_t^{\alpha^{\psi}},Z_t^{\alpha^{\psi}})_{t\in[0,T]}$ are Malliavin differentiable. Using the Clark-Ocone's formula (c.f. Proposition 2.1 in Ocone and Karatzas~\cite{OconeKaratzas1991}), we derive,  ${\tt m}\times\Pb$-a.s.,
		\begin{align*}
			Z_t^{\alpha^{\psi}}=D_t Y_t^{\alpha^{\psi}}=D_tX_t^{\alpha^{\psi}\top}\nabla_xV^\psi(t,X_t^{\alpha^\psi})=\sigma(t,X_t^{\alpha^{\psi}},u^{\psi}(t,X_t^{\alpha^{\psi}}))^{\top}\nabla_xV^{\psi}(t,X_t^{\alpha^{\psi}}).
		\end{align*}
		where, $D_t$ stands for the Malliavin's derivative operator at time $t\in [0,T]$.  So far, we finished the proof. 
	\end{proof}
	
	\begin{proof}[Proof of Lemma~\ref{lem:linearization}]
		The well-posedness of \eqref{eq:linY} follows from Assumption~\ref{ass1} and classical SDE and BSDE theory.  We then write $\Delta X_s:=X^{\alpha^\epsilon}_s-X_s^{\alpha}$ for $s\in[0,T]$ to ease the notation. It follows from \eqref{eq:state} that
		\begin{align}\label{eq:DeltaXvarDec}
			\frac{\Delta X_t}{\epsilon}=\int_0^t\frac{b(s,X^{\alpha^\epsilon}_s,\alpha^{\epsilon}_s)-b(s,X_s^{\alpha},\alpha_s)}{\epsilon}\d s +\int_0^t\frac{\sigma(s,X^{\alpha^\epsilon}_s,\alpha^{\epsilon}_s)-\sigma(s,X_s^{\alpha},\alpha_s)}{\epsilon}\d W_s.    
		\end{align}
		We have from the mean value theorem that, for $h\in\{b,\sigma\}$,
		\begin{align*}
			\frac{h(s,X^{\alpha^\epsilon}_s,\alpha^\epsilon_s)-h(s,X_s^{\alpha},\alpha_s)}{\epsilon}=\int_0^1(\nabla_xh_s^{r,\epsilon})^{\top}\frac{\Delta X_s}{\epsilon}\d r+\int_0^1 (\nabla_ah_s^{r,\epsilon})^{\top}\beta_s\d r    
		\end{align*}
		with the notation $\nabla_xh_s^{r,\epsilon}:=\na_x h(s,X_s^{\alpha}+r\Delta X_s,\alpha_s^{\epsilon})$ and $\nabla_ah_s^{r,\epsilon}:=\na_a h(s,X_s^{\alpha},\alpha_s+r\epsilon\beta_s)$. Then, we have from \eqref{eq:DeltaXvarDec} that, for any $t\in[0,T]$,
		{\small\begin{align*}
				\frac{\Delta X_t}{\epsilon}-\Xi_t&=\int_0^t\left[\int_0^1\left((\nabla_xb_s^{r,\epsilon})^{\top}\frac{\Delta X_s}{\epsilon}-(\na_xb(\eta_s^{\alpha}))^{\top}\Xi_s\right)\d r+\int_0^1\left(\nabla_ab_s^{r,\epsilon}-\na_ab(\eta_s^{\alpha})\right)^{\top}\beta_s\d r\right]\d s\nonumber\\
				&\quad+\int_0^t\left[\int_0^1\left((\nabla_x\sigma^{r,\epsilon}_s)^{\top}\frac{\Delta X_s}{\epsilon}-(\na_x\sigma(\eta_s^{\alpha}))^{\top}\Xi_s\right)\d r+\int_0^1\left(\nabla_a\sigma^{r,\epsilon}_s-\na_a\sigma(\eta_s^{\alpha})\right)^{\top}\beta_s\d r\right]\d W_s.
		\end{align*}}
		{\sloppy It follows from triangle inequality and Assumption~\ref{ass1} that $|(\nabla_xh_s^{r,\epsilon})^{\top}\frac{\Delta X_s}{\epsilon}-(\na_xh(\eta_s^{\alpha}))^{\top}\Xi_s|\leq|\nabla_xh_s^{r,\epsilon}||\frac{\Delta X_s}{\epsilon}-\Xi_s|+|\nabla_xh_s^{r,\epsilon}-\na_xh(\eta_s^{\alpha})||\Xi_s|\leq M|\frac{\Delta X_s}{\epsilon}-\Xi_s|+|\nabla_xh_s^{r,\epsilon}-\na_xh_s||\Xi_s|$ for $h\in\{b,\sigma\}$. By applying BDG inequality, there exists a positive constant $C$ only depending on $M$ and $T$ such that, for any $t\in[0,T]$,\par}
		{\small\begin{align*}
				\E\left[\sup_{s\in[0,t]}\left|\frac{\Delta X_s}{\epsilon}-\Xi_s\right|^2\right]&\leq C\E\left[\int_0^t\left|\frac{\Delta X_s}{\epsilon}-\Xi_s\right|^2\d s\right] + \underbrace{\E\left[\int_0^t\int_0^1 |\nabla_xb_s^{r,\epsilon}-\na_xb(\eta_s^{\alpha})|^2(|\Xi_s|^2+|\beta_s|^2)\d r\d s\right]}_{=:\phi_b^{\epsilon}(t)} \nonumber\\
				&\quad+\underbrace{\E\left[\int_0^t\int_0^1 |\nabla_x\sigma^{r,\epsilon}_s-\na_x\sigma^(\eta_s^{\alpha})|^2(|\Xi_s|^2+|\beta_s|^2)\d r\d s\right]}_{=:\phi_{\sigma}^{\epsilon}(t)}. 
		\end{align*}}
		This yields from the Gronwall's lemma that, for $t\in[0,T]$, 
		\begin{align*}
			\E\left[\sup_{s\in[0,t]}\left|\frac{\Delta X_s}{\epsilon}-\Xi_s\right|^2\right]&\leq \phi_{b}^{\epsilon}(t)+\phi_{\sigma}^{\epsilon}(t)+C\int_0^t(\phi_{b}^{\epsilon}(s)+\phi_{\sigma}^{\epsilon}(s))e^{C(t-s)}\d s.
		\end{align*}
		Note that $t\to\phi_{b}^{\epsilon}(t)$ and $t\to\phi_{\sigma}^{\epsilon}(t)$ are continuous and non-decreasing on $[0,T]$ and $\phi_{b}^{\epsilon}(T)\vee\phi_{\sigma}^{\epsilon}(T)\to0$ as $\epsilon\to0$. This yields that $\left\|\frac{\Delta X_t}{\epsilon}-\Xi_t\right\|_{\infty}\to 0$ as $\epsilon\to0$ in $L^2(\Omega)$.
		
		The same result for $\gamma,\zeta$ can be established in a similar way. Lastly, the equality
		$J(\alpha^\epsilon)=\E\left[Y^\epsilon_0\right]$ yields the last claim $\lim\limits_{\epsilon\to0}\frac{J(\alpha^{\epsilon})-J(\alpha)}{\epsilon}=\E[\gamma_0]$.
	\end{proof}
	
	\begin{proof}[Proof of Lemma~\ref{lem:control-stability}]
		Since the proof is standard, we only give a sketch of the proof.
		To ease the notation,  we write $\eta_t^{i}:=(t,X_t^{i},\alpha_t^i)$, $f_t^{i}:=f(\eta_t^{i},Y_t^{i},Z_t^{i})$, $\nabla_xf_t^{i}:=\nabla_xf(\eta_t^{i},Y_t^{i},Z_t^{i})$, $\nabla_af_t^{i}:=\nabla_af(\eta_t^{i},Y_t^{i},Z_t^{i})$, $\partial_yf_t^{i}:=\partial_yf(\eta_t^{i},Y_t^{i},Z_t^{i})$ and $\nabla_zf_t^{i}:=\nabla_zf(\eta_t^{i},Y_t^{i},Z_t^{i})$ for $i=1,2$. It follows from Assumption~\ref{ass1}-(A2) that, for any $t\in[0,T]$, a.s.
		\begin{align}\label{eq:control-stability-prelim}
			\left|f_t^{1}-f_t^{2}\right|&\leq M(1+|X_t^{1}|+|X_t^{2}|+|\alpha_t^1|+|\alpha_t^2|)(|\Delta X_t|+|\delta_t|)+M(|\Delta Y_t|+|\Delta Z_t|).
		\end{align}
		By constructions of $X^{i}=(X_t^{i})_{t\in[0,T]}$ for $i=1,2$, we deduce $\Delta X_t=\int_0^t[b(\eta_s^{1})-b(\eta_s^{2})]\d s+\int_0^t[\sigma(\eta_s^{1})-\sigma(\eta_s^{2})]\d W_s$. Using Assumption~\ref{ass1}-(A1), we have $|b(\eta_s^{1})-b(\eta_s^{2})|\leq M(|\Delta X_s|+|\delta_s|)$ and $|\sigma(\eta_s^{1})-\sigma(\eta_s^{2})|\leq M(|\Delta X_s|+|\delta_s|)$. The BDG's inequality and Gronwall's lemma give that
		\begin{align}\label{eq:control-stability-X4}
			\E\left[\sup_{t\in[0,T]}\left|\Delta X_t\right|^4\right]\leq C\E\left[\int_0^T|\delta_t|^4\d t\right]= C\|\delta\|_{L^4}^4.
		\end{align}
		By construction of $Y^{i}=(Y_t^{i})_{t\in[0,T]}$ for $i=1,2$, one has that $(\Delta Y,\Delta Z)=(\Delta Y_t,\Delta Z_t)_{t\in[0,T]}$ solves the following BSDE given by
		\begin{align}\label{eq:control-stability-dBSDE}
			\d\Delta Y_t=-(f_t^{1}-f_t^{2})\d t+\Delta Z_t^{\top}\d W_t,\quad \Delta Y_T=g(X_T^{1})-g(X_T^{2}).
		\end{align}
		The standard $L^2$-stability estimate for Lipschitz BSDEs (cf. \cite{pardouxpeng90}), together with Gronwall's inequality absorbing the $\Delta Y,\Delta Z$ terms on the right-hand side of \eqref{eq:control-stability-prelim}, yields that
		\begin{align}\label{eq:control-stability-Y}
			\E\left[\sup_{t\in[0,T]}|\Delta Y_t|^2+\int_0^T|\Delta Z_t|^2\d t\right]
			&\quad\le C\E\left[|\Delta Y_T|^2+\int_0^T\left(1+|X_t^{1}|+|X_t^{2}|+|\alpha_t^1|+|\alpha_t^2|\right)^2\right.\nonumber\\
			&\qquad\qquad\left.\times\left(|\Delta X_t|+|\delta_t|\right)^2\d t\right].
		\end{align}
		Since $g:\R^d\to\R$ is Lipschitz in the sense of Assumption \ref{ass1}-\textup{(A2)}, it holds that $|\Delta Y_T|\leq M(1+|X_T^{1}|+|X_T^{2}|)|\Delta X_T|$, a.s.. From Cauchy-Schwarz's inequality, Lemma~\ref{lem:X_moment_4} and the estimate \eqref{eq:control-stability-X4}, we arrive at
		\begin{align}\label{eq:control-stability-YT}
			\E\left[|\Delta Y_T|^2\right]&\leq M^2\left\{\E\left[\left(1+|X_T^{1}|+|X_T^{2}|\right)^4\right]\right\}^{1/2}\|\Delta X_T\|_{L^4}^2\leq C\|\delta\|_{L^4}^2 .
		\end{align}
		Similarly, using Cauchy-Schwarz's inequality, Lemma~\ref{lem:X_moment_4} and \eqref{eq:control-stability-X4}, it holds that
		\begin{align}\label{eq:control-stability-R2}
			&\E\left[\int_0^T\left(1+|X_t^{1}|+|X_t^{2}|+|\alpha_t^1|+|\alpha_t^2|\right)^2\left(|\Delta X_t|+|\delta_t|\right)^2\d t\right]\nonumber\\
			&\quad\leq C\left\{\E\left[\int_0^T\big(1+|X_t^{1}|+|X_t^{2}|+|\alpha_t^1|+|\alpha_t^2|\big)^4\d t\right]\E\left[\int_0^T\big(|\Delta X_t|+|\delta_t|\big)^4\d t\right]\right\}^{1/2}\leq C\|\delta\|_{L^4}^2.
		\end{align}
		Combining \eqref{eq:control-stability-Y}-\eqref{eq:control-stability-R2} proves the 2nd term in \eqref{eq:control-stability}. 
		Now, we turn to the deflator processes. Note that $\d\Delta\Lambda_t=[K_t^{1}\Delta\Lambda_t+\Lambda_t^{2}\Delta K_t]\d t
		+[\Delta\Lambda_t(L_t^{1})^{\top}+\Lambda_t^{2}(\Delta L_t)^{\top}]\d W_t$. Here, we used notations $K_t^{i}:=\partial_yf_t^{i}$, $L_t^{i}:=\nabla_zf_t^{i}$,  $\Delta K_t:=K_t^{1}-K_t^{2}$ and $\Delta L_t:=L_t^{1}-L_t^{2}$. Since $\partial_yf$ and $\nabla_zf$ are Lipschitz in $(x,a,y,z)\in\R^d\times\R^l\times\R\times\R^r$ with Lipschitz-coefficient $M$, one has, a.s.
		\begin{align}\label{eq:control-stability-Dmu}
			|\Delta K_t|+|\Delta L_t|\leq M(|\Delta X_t|+|\delta_t|+|\Delta Y_t|+|\Delta Z_t|),\quad \forall t\in[0,T].
		\end{align}
		The $L^2$-estimate for linear SDEs with bounded coefficients, BDG's inequality and Gronwall's inequality jointly yield that
		\begin{align}\label{eq:control-stability-Lambda}
			\E\left[\sup_{t\in[0,T]}|\Delta\Lambda_t|^2\right]
			\leq C\E\left[\int_0^T|\Lambda_t^{2}|^2(|\Delta K_t|^2+|\Delta L_t|^2)\d t\right] \leq C\|\delta\|_{L^4}^2.
		\end{align}
		
		Lastly, for the adjoint processes, we have $\d\Delta P_t=-[\nabla_xb(\eta_t^{1})\Delta P_t+(\nabla_x\sigma(\eta_t^{1}))^{\top}\Delta Q_t+F_t]\d t+\Delta Q_t\d W_t$ with terminal data $\Delta P_T=\Delta\Lambda_T\nabla_x g(X_T^{1})+\Lambda_T^{2}(\nabla_x g(X_T^{1})-\nabla_x g(X_T^{2}))$. The inhomogeneous term is given by
		\begin{align*}
			F_t&:=(\nabla_xb(\eta_t^{1})-\nabla_xb(\eta_t^{2}))P_t^{2}
			+(\nabla_x\sigma(\eta_t^{1})-\nabla_x\sigma(\eta_t^{2}))^{\top}Q_t^{2}+\Lambda_t^{1}\nabla_xf_t^{1}-\Lambda_t^{2}\nabla_xf_t^{2}.
		\end{align*}
		By Assumption~\ref{ass1}, the first two terms are bounded by $M(|\Delta X_t|+|\delta_t|)(|P_t^{2}|+|Q_t^{2}|)$. On the other hand, note that $\Lambda_t^{1}\nabla_xf_t^{1}-\Lambda_t^{2}\nabla_xf_t^{2}=\Delta\Lambda_t\,\nabla_xf_t^{1}+\Lambda_t^{2}(\nabla_xf_t^{1}-\nabla_xf_t^{2})$ with $|\nabla_xf_t^{1}|\leq C(1+M_1(t))(1+|X_t^{\alpha^1}|)$. Using the Lipschitz property of $\nabla_xf$ in $(x,a,y,z)$,  we have $|\nabla_xf_t^{1}-\nabla_xf_t^{2}|\leq M(|\Delta X_t|+|\delta_t|+|\Delta Y_t|+|\Delta Z_t|)$, a.s.. Similarly, it holds that $|\Delta P_T|\leq C(1+|X_T^{1}|)|\Delta\Lambda_T|+C|\Lambda_T^{2}||\Delta X_T|$, a.s.. Then, the $L^2$-stability estimate for linear BSDEs with bounded coefficients gives that
		\begin{align}\label{eq:control-stability-P}
			\E\left[\sup_{t\in[0,T]}|\Delta P_t|^2+\int_0^T|\Delta Q_t|^2\d t\right]\leq C\E\left[|\Delta P_T|^2+\int_0^T|F_t|^2\d t\right].
		\end{align}
		Each term on RHS of \eqref{eq:control-stability-P} is bounded by $C\|\delta\|_{L^4}^2$ by using Cauchy-Schwarz's inequality, \eqref{eq:control-stability-X4}, \eqref{eq:control-stability-Y} and \eqref{eq:control-stability-Lambda}. Combining \eqref{eq:control-stability-P} with these bounds proves the last term in \eqref{eq:control-stability}. The four estimates \eqref{eq:control-stability-X4}, \eqref{eq:control-stability-Y}--\eqref{eq:control-stability-R2}, \eqref{eq:control-stability-Lambda} and \eqref{eq:control-stability-P} jointly conclude the desired stability result \eqref{eq:control-stability}.
	\end{proof}
	
	\begin{proof}[Proof of Lemma~\ref{lem:decoupling_PQ}]
		Simple calculations yield that $(\hat P^{\alpha^{\psi}},\hat{Q}^{\alpha^{\psi}})=(\hat P_t^{\alpha^{\psi}},\hat{Q}_t^{\alpha^{\psi}})_{t\in[0,T]}$ solve the normalized adjoint BSDE \eqref{eq:dec-PQ}.  The rest of the claims then follow exactly as in the proof of Lemma~\ref{lem:decoupling_YZ} and the decoupling-field lemma for the adjoint BSDE in Lemma 3.2 of \cite{bohuangwang26}. 
	\end{proof}
	
	\begin{proof}[Proof of Lemma~\ref{lem:argmax}] Fix $(\mu,\nu)\in\mathrm{int}\,\mathrm{dom}(f^\dagger)$. Since $\mathrm{int}\,\mathrm{dom}(f^\dagger)$ is open, there is $\epsilon>0$ with $B_\epsilon(\mu,\nu)\subset\mathrm{dom}(f^\dagger)$.  Let $e\in\mathbb{R}^{1+r}$ with $|e|=1$. The finiteness of $f^\dagger(t,x,a,(\mu,\nu)+\epsilon e)$ at the point $(\mu,\nu)+\epsilon e$ yields that, for any $(t,x,a,y,z)\in [0,T]\times\R^d\times\R^l\times\R\times\R^r$, 
		\begin{align}\label{eq:f_lower_bound}
			f(t,x,a,y,z)-\mu y-\nu^{\top}z\le f^\dagger\big(t,x,a,(\mu,\nu)+\epsilon e\big)+\epsilon\,e^{\top}(y,z).
		\end{align}
		We first prove the coercivity, i.e., $f(t,x,a,y,z)-\mu y-\nu^{\top}z\to-\infty$ as $(y,z)\to\infty$. We argue by contradiction. Assume that $(y_n,z_n)$ is a sequence with $|(y_n,z_n)|\to\infty$ as $n\to\infty$ along which $f-\mu y-\nu^{\top}z$ stays bounded below. Let $-e$ be a limiting point of $\{(y_n,z_n)/|(y_n,z_n)|\}_{n\geq1}$, i.e., for an arbitrary subsequence $\{(y_{k_n},z_{k_n})/|(y_{k_n},z_{k_n})|\}_{n\geq1}$, it holds that $(y_{k_n},z_{k_n})/|(y_{k_n},z_{k_n})|\to -e$ as $n\to\infty$. Hence, $|e|=1$ and $\epsilon\,e^{\top}(y_{k_n},z_{k_n})\to-\infty$; the preceding display \eqref{eq:f_lower_bound} then gives $f-\mu y-\nu^{\top}z\to-\infty$ as $(y,z)\to\infty$, which results in a contradiction. As a result, $f-\mu y-\nu^{\top}z$ is coercive in $(y,z)$ and attains its maximum.
		
		The first-order condition at an interior maximizer is $\nabla_{(y,z)}f(t,x,a,y^*,z^*)=(\mu,\nu)$, and the equality \eqref{eq:munu_characterization} then follows by substituting. The upper hemicontinuity of the argmax correspondence in $(x,a,\mu,\nu)$ follows from Berge's maximum theorem in \cite{Berge1963}, and the proof is therefore complete.
	\end{proof}
	
	\begin{proof}[Proof of Lemma~\ref{lem:Y0characterize}]
		We define a process $F=(F_t)_{t\in [0,T]}$ by $F_t=f(t,X_t^\alpha,\alpha_t,Y_t^\alpha,Z_t^\alpha)-K_t Y_t^\alpha-L_t^{\top}Z_t^\alpha$ for $t\in [0,T]$. Let $(\bar Y,\bar Z)=(\bar Y_t,\bar Z_t)_{t\in [0,T]}$ be the unique $\R\times\R^r$-valued solution to the following linear BSDE given by 
		\begin{align*}
			\d \bar Y_t=-(K_t\bar Y_t+L_t^{\top}\bar Z_t+F_t)\d t+\bar Z_t^{\top}\d W_t,\quad\bar Y_T=g(X_T^\alpha).
		\end{align*}
		One can easily verify that $(Y^{\alpha},Z^{\alpha})$ solves the above BSDE, and hence $(\bar Y,\bar Z)=(Y^{\alpha},Z^{\alpha})$ by the uniqueness of the linear BSDE. By applying It\^{o}'s formula to $\Lambda_t^{K,L}\bar Y_t$, we derive
		\begin{align*}
			\E\left[\Lambda_T^{K,L}g(X_T^\alpha)-\bar Y_0\right]&=-\E\left[\int_0^T\Lambda_t^{K,L} F_t\d t\right]\nonumber\\
			&=-\E\left[\int_0^T\Lambda_t^{K,L}\left(f(t,X_t^\alpha,\alpha_t,Y_t^\alpha,Z_t^\alpha)-K_t Y_t^\alpha-L_t^{\top}Z_t^\alpha\right)\d t\right].
		\end{align*}
		This concludes the desired result by noting $\bar{Y}_0=Y_0^{\alpha}$.
	\end{proof}
	
	\begin{lemma}\label{lem:lip-grad}
		Let Assumptions~\ref{ass1} and \ref{ass_w} hold.  Fix $\psi\in\R^p$ and $\lambda>0$. Then, the mapping $w\mapsto\na_w\Lc_1^\lambda(w;\psi)$ is Lipschitz on $\R^q$. That is, there exists a constant $C_{\lambda}>0$ depending on $(T,M)$ and $\lambda$ only such that
		\begin{align}\label{eq:lip}
			\left|\na_w\Lc_1^\lambda(w;\psi)-\na_w\Lc_1^\lambda(w';\psi)\right|\le  C_{\lambda}|w-w'|,\quad\forall w,w'\in\R^q.
		\end{align}
	\end{lemma}
	
	\begin{proof} Throughout the proof, let $C>0$ be a generic constant depending on $(T,M)$ only, which may be different from line to line. To ease the notation, write 
		$K^{w}_t:=h_1^{w_1}(t,X^{\alpha^\psi}_t)$, $L^{w}_t:=h_2^{w_2}(t,X^{\alpha^\psi}_t)$, $\eta^{\alpha^\psi}_t=(t,X_t^{\alpha^\psi},\alpha_t^\psi)$,  $Y^{w}_t:=y_\lambda^*(\eta_t^{\alpha^\psi},K^{w}_t,L^{w}_t)$ and $Z_t^{w}:=z_\lambda^*(\eta_t^{\alpha^\psi},K^{w}_t,L^{w}_t)$ for $t\in[0,T]$. We have from Assumption~\ref{ass_w} that, for any $t\in[0,T]$ and $w,w'\in\R^q$,
		\begin{align}\label{eq:conv-pi-lip}
			\left|K^{w}_t-K^{w'}_t\right|+\left|L^{w}_t-L^{w'}_t\right|\leq C\left(1+|X^{\alpha^\psi}_t|^2\right)\left|w-w'\right| .
		\end{align}
		Applying BDG's inequality and Gronwall's lemma to the difference of the linear SDE \eqref{eq:gradLambdaSDE} at $w,w'$  and using $|K^w_t|+|L^w_t|\leq M$ for all $t\in[0,T]$, \eqref{eq:conv-pi-lip} and  $\sup_{(t,w)\in[0,T]\times\R^q}\E[|\Lambda^w_t|^q]<\infty$ for any $q\geq1$, we obtain
		\begin{align}\label{eq:conv-D}
			\E\left[\sup_{t\in[0,T]}\left|\na_w\Lambda^w_t-\na_w\Lambda^{w'}_t\right|^2\right]\leq C|w-w'|^2.
		\end{align}
		The same $L^2$-estimate applied to the linear SDE \eqref{eq:gradLambdaSDE}, whose coefficients and inhomogeneous terms are uniformly bounded in $w$ by Assumption~\ref{ass_w}, also yields the uniform bound
		\begin{equation}\label{eq:gradLambda-uniform}
			\sup_{w\in\R^q}\E\left[\int_0^T\left|\na_w\Lambda_t^w\right|^2\d t\right]\leq C.
		\end{equation}
		On the other hand, in light of \eqref{eq:yzstar-gradient}, \eqref{eq:Hessian-inverse-lower}, we have \begin{align}\label{eq:yzstar-Lipschitz}
			\left|(Y_t^w,Z_t^w)-(Y_t^{w'},Z_t^{w'})\right|\leq \lambda^{-1}\left[\left|K^{w}_t-K^{w'}_t\right|+\left|L^{w}_t-L^{w'}_t\right|\right].
		\end{align}		
		Combining \eqref{eq:yzstar-Lipschitz} with \eqref{eq:conv-pi-lip} and Lemma~\ref{lem:X_moment_4} yields that
		\begin{align}\label{eq:conv-YZ}
			\E\left[\int_0^T\left(\left|Y^w_t-Y^{w'}_t\right|^2+\left|Z^w_t-Z^{w'}_t\right|^2\right)\mathrm{d} t\right]\leq \frac{C}{\lambda^2}|w-w'|^2.
		\end{align}
		It also follows from Assumption~\ref{ass_w} and Lemma~\ref{lem:X_moment_4} that
		\begin{align}\label{eq:conv-h-lip}
			\E\left[\int_0^T\left|\na_w(h_1^{w_1},h_2^{w_2})(t,X^{\alpha^\psi}_t)-\na_w(h_1^{w'_1},h_2^{w'_2})(t,X^{\alpha^\psi}_t)\right|^2\mathrm{d} t\right]\leq C|w-w'|^2.
		\end{align}
Note that, the penalized conjugate and its dual gradient satisfy $\sup_{(t,x,a,\mu,\nu)\in{\cal C}_M}|f^\dagger_\lambda(t,x,a,\mu,\nu)|\leq C(1+\lambda^{-1})$ and
$\sup_{(t,x,a,\mu,\nu)\in{\cal C}_M}|\na_{(\mu,\nu)}f^\dagger_\lambda(t,x,a,\mu,\nu)|\leq2M\lambda^{-1}$ using \eqref{eq:f-dagger-lambda} and \eqref{eq:maximizer-bound}. The mean value theorem along the segment joining $(K^w_t,L^w_t)$ and $(K^{w'}_t,L^{w'}_t)$, combined with \eqref{eq:conv-pi-lip}, \eqref{eq:yzstar-Lipschitz}, the estimate $|(Y^{w'}_t,Z^{w'}_t)|\leq2M\lambda^{-1}$ for all $t\in[0,T]$ and Lemma~\ref{lem:X_moment_4} jointly yield that
		\begin{align}\label{eq:conv-fdagger-lip}
			&\E\left[\int_0^T\left|f^\dagger_\lambda(\eta_t^{\alpha^\psi},K^w_t,L^w_t)-f^\dagger_\lambda(\eta_t^{\alpha^\psi},K^{w'}_t,L^{w'}_t)\right|^2\d t\right]\leq\frac{C}{\lambda^2}|w-w'|^2,\nonumber\\
			&\E\left[\int_0^T\left|Y_t^w\na_{w_1}h_1^{w_1}(t,X_t^{\alpha^\psi})-Y_t^{w'}\na_{w_1}h_1^{w'_1}(t,X_t^{\alpha^\psi})\right|^2\d t\right]\leq\frac{C}{\lambda^2}|w-w'|^2,\nonumber\\
			&\E\left[\int_0^T\left|(\na_{w_2}h_2^{w_2}(t,X_t^{\alpha^\psi}))^{\top}Z_t^w-(\na_{w_2}h_2^{w'_2}(t,X_t^{\alpha^\psi}))^{\top}Z_t^{w'}\right|^2\d t\right]\leq\frac{C}{\lambda^2}|w-w'|^2.
		\end{align}
		Let $w,w'\in\R^q$. For the 1st summand of \eqref{eq:gradL1}, the Cauchy-Schwarz's inequality and \eqref{eq:conv-D} imply that
		\begin{align}\label{eq:lip-cs}
			&\left|\E\left[\na_w\Lambda_T^wg(X_T^{\alpha^\psi})-\na_w\Lambda_T^{w'}g(X_T^{\alpha^\psi})\right]\right|
			\leq\E\left[\left|\na_w\Lambda_T^w-\na_w\Lambda_T^{w'}\right|\left|g(X_T^{\alpha^\psi})\right|\right]\nonumber\\
			&\quad\leq\left\{\E\left[\left|\na_w\Lambda_T^w-\na_w\Lambda_T^{w'}\right|^2\right]\right\}^{\frac12}\left\{\E\left[\left|g(X_T^{\alpha^\psi})\right|^2\right]\right\}^{\frac12}\leq C|w-w'|\left\{\E\left[\left|g(X_T^{\alpha^\psi})\right|^2\right]\right\}^{\frac12}.
		\end{align}
		Using the Cauchy-Schwarz inequality to the 2nd summand, it follows that
		\begin{align}\label{eq:lip-cs2}
			&\left|\E\left[\int_0^T\left(\na_w\Lambda_t^w f^\dagger_\lambda(\eta_t^{\alpha^\psi},K^w_t,L^w_t)-\na_w\Lambda_t^{w'}f^\dagger_\lambda(\eta_t^{\alpha^\psi},K^{w'}_t,L^{w'}_t)\right)\d t\right]\right|\nonumber\\
			&\quad\leq\left\{\E\left[\int_0^T\left|\na_w\Lambda_t^w-\na_w\Lambda_t^{w'}\right|^2\d t\right]\right\}^{\frac12}\left\{\E\left[\int_0^T\left|f^\dagger_\lambda(\eta_t^{\alpha^\psi},K^w_t,L^w_t)\right|^2\d t\right]\right\}^{\frac12}\nonumber\\
			&\qquad+\left\{\E\left[\int_0^T\left|\na_w\Lambda_t^{w'}\right|^2\d t\right]\right\}^{\frac12}\left\{\E\left[\int_0^T\left|f^\dagger_\lambda(\eta_t^{\alpha^\psi},K^w_t,L^w_t)-f^\dagger_\lambda(\eta_t^{\alpha^\psi},K^{w'}_t,L^{w'}_t)\right|^2\d t\right]\right\}^{\frac12}\nonumber\\
			&\quad\leq C(1+\lambda^{-1})|w-w'|,
		\end{align}
where the last inequality uses the estimate $\sup_{(t,x,a,\mu,\nu)\in{\cal C}_M}|f^\dagger_\lambda(t,x,a,\mu,\nu)|\leq C(1+\lambda^{-1})$, \eqref{eq:conv-D} and \eqref{eq:conv-fdagger-lip}. The 3rd summand is dealt in the same way:	
\begin{align}\label{eq:lip-cs3}	&\left|\E\left[\int_0^T\left(\Lambda_t^w\na_wf^\dagger_\lambda(\eta_t^{\alpha^\psi},K^w_t,L^w_t)-\Lambda_t^{w'}\na_wf^\dagger_\lambda(\eta_t^{\alpha^\psi},K^{w'}_t,L^{w'}_t)\right)\d t\right]\right|\leq C\lambda^{-1}|w-w'|.
\end{align}
Here, we used Cauchy-Schwarz's inequality, \eqref{eq:conv-fdagger-lip} and the growth condition $|\na_w(h_1^{w_1},h_2^{w_2})(t,x)|\leq C(1+|x|^2)$ in Assumption~\ref{ass_w}. Combining \eqref{eq:lip-cs}-\eqref{eq:lip-cs3}, we finally conclude that
\begin{align}\label{eq:lip-final}
\left|\na_w\Lc_1^\lambda(w;\psi)-\na_w\Lc_1^\lambda(w';\psi)\right|\leq C_\lambda|w-w'|,
\quad C_\lambda=C(1+\lambda^{-1}),
\end{align}
which proves \eqref{eq:lip}. 
\end{proof}
	
	\begin{lemma}\label{lem:lip-grad-J}
		Let Assumptions~\ref{ass1} hold. Then, there exists a constant $C=C(T,M)>0$ depending only on $(T,M)$ only such that
		\begin{align}\label{eq:lip-J}
			\left|\na_\psi{\cal J}(\psi^1)-\na_\psi{\cal J}(\psi^2)\right|\leq C\left|\psi^1-\psi^2\right|,\quad\forall\,\psi^1,\psi^2\in\R^p,
		\end{align}
		where the gradient $\na_\psi\mathcal{J}(\psi)$ is defined in \eqref{eq:pg}. Furthermore, it also holds that
		\begin{align}\label{eq:G-bound-4}
			\sup_{\psi\in\R^p}\E\left[\int_0^T\left|G^{\psi}(t)\right|^4\d t\right]\leq C.
		\end{align}
	\end{lemma}
	
	\begin{proof}
		To ease the notation, write $X_t^i:=X_t^{\alpha^{\psi^i}}$, $\alpha^i_t:=u^{\psi^i}(t,X^i_t)$, $\na_\psi\alpha^i_t:=\na_\psi u^{\psi^i}(t,X^i_t)+\na_\psi X_t^{\alpha^{\psi^i}}\na_xu^{\psi^i}(t,X^i_t)$ and $\na_aH(t,\alpha^i_t)$ for the Hamiltonian gradient evaluated along $\alpha_t^i$ for $i=1,2$. Let $C=C(T,M)>0$ be a generic constant depending only on $(T,M)$, which may be different from line to line. By Lemma~A.3 of \cite{bohuangwang26} and the moment estimate (76) derived in its proof (with Lemma~2.1 of \cite{bohuangwang26}), the state sensitivity process $\na_\psi X^{\alpha^\psi}=(\na_\psi X^{\alpha^\psi}_t)_{t\in [0,T]}$ satisfies that
		\begin{align}\label{eq:Xi-moment}
			\sup_{\psi\in\R^p}\E\left[\sup_{t\in[0,T]}\left|\na_\psi X_t^{\alpha^\psi}\right|^2\right]+\sup_{\psi\in\R^p}\E\left[\sup_{t\in[0,T]}\left|\na_\psi X_t^{\alpha^\psi}\right|^4\right]\leq C.
		\end{align}
By Assumption~\ref{ass1}-(A3), $|\na_\psi u^\psi(t,x)|\leq M(1+|x|)$ and $|\na_xu^\psi(t,x)|\leq M_1(t)$. From $G^{\psi}(t)=\na_\psi u^\psi(t,X_t^{\alpha^\psi})+\na_xu^\psi(t,X_t^{\alpha^\psi})\,\na_\psi X_t^{\alpha^\psi}$, $|a+b|^4\le 8(|a|^4+|b|^4)$, \eqref{eq:Xi-moment} and $\int_0^TM_1(t)^4\d t<\infty$, we obtain
\begin{align*}
&\E\left[\int_0^T\left|G^\psi(t)\right|^4\d t\right]
\leq 8\E\left[\int_0^T\left|\na_\psi u^\psi(t,X_t^{\alpha^\psi})\right|^4\d t\right]+8\E\left[\int_0^T\left|\na_xu^\psi(t,X_t^{\alpha^\psi})\right|^4\left|\na_\psi X_t^{\alpha^\psi}\right|^4\d t\right]\\
&\qquad\quad\leq 8M^4\E\left[\int_0^T(1+|X_t^{\alpha^\psi}|)^4\d t\right]
+8\left(\int_0^TM_1(t)^4\d t\right)\E\left[\sup_{t\in[0,T]}\left|\na_\psi X_t^{\alpha^\psi}\right|^4\right]\leq C,
\end{align*}
where the last inequality follows from Lemma~\ref{lem:X_moment_4}. On the other hand, we have
		\begin{align}\label{eq:Xi-lip}
			\E\left[\sup_{t\in[0,T]}\left|\na_\psi X_t^{1}-\na_\psi X_t^{2}\right|^2\right]\leq C\left|\psi^1-\psi^2\right|^2.
		\end{align}
		Combining \eqref{eq:Xi-lip} with Assumption~\ref{ass1}, we deduce
		\begin{align*}
			\E\left[\int_0^T\left|\na_\psi\alpha^1_t-\na_\psi\alpha^2_t\right|^2\d t\right]\leq C\left|\psi^1-\psi^2\right|^2,\quad
			\E\left[\int_0^T\left|\alpha^1_t-\alpha^2_t\right|^4\d t\right]\leq C\left|\psi^1-\psi^2\right|^4.
		\end{align*}
		Using Lemma~\ref{lem:control-stability} and the Lipschitz continuity of $\na_a(b,\sigma,f)$ in $(x,a,y,z)$, we have
		\begin{align}\label{eq:nablaH-lip-param}
			\E\left[\int_0^T\left|\na_aH(t,\alpha^1_t)-\na_aH(t,\alpha^2_t)\right|^2\d t\right]\leq C\left|\psi^1-\psi^2\right|^2.
		\end{align}
		Then, the estimates \eqref{eq:Y_Z_moment}, \eqref{eq:dec-PQ-bound}, \eqref{eq:lambda-moment}  and \eqref{eq:Xi-moment} jointly give that
		\begin{align*}
			\sup_{\psi\in\R^p}\E\left[\int_0^T\left|\na_aH(t,\alpha^{\psi}_t)\right|^2\d t\right]+\sup_{\psi\in\R^p}\E\left[\int_0^T\left|\na_\psi\alpha^{\psi}_t\right|^2\d t\right]\leq C.
		\end{align*}
		Hence, from Cauchy-Schwarz inequality and \eqref{eq:Xi-lip}-\eqref{eq:nablaH-lip-param}, it follows that
		\begin{align*}
			&\left|\na_\psi{\cal J}(\psi^1)-\na_\psi{\cal J}(\psi^2)\right|\leq\E\left[\int_0^T\left|\na_aH(t,\alpha^1_t)\right|\left|\na_\psi\alpha^1_t-\na_\psi\alpha^2_t\right|\d t\right]\\
			&\qquad+\E\left[\int_0^T\left|\na_aH(t,\alpha^1_t)-\na_aH(t,\alpha^2_t)\right|\left|\na_\psi\alpha^2_t\right|\d t\right]\leq C\left|\psi^1-\psi^2\right|,
		\end{align*}
		which proves \eqref{eq:lip-J}. The proof is therefore complete.
	\end{proof}

\end{document}